\documentclass{amsart}

\usepackage[all,hyperref]{bi-discrete}
\usepackage[backend=biber,maxbibnames=5,maxalphanames=5,style=alphabetic,bibencoding=utf8,giveninits,url=false,isbn=false]{biblatex}
\AtBeginBibliography{\small}

\usepackage{esint}
\usepackage{xcolor}

\RequirePackage{pgfplots}
\usepgfplotslibrary{groupplots}
\pgfplotsset{compat=1.18}
\usepackage{placeins}
\usepackage{pgfplotstable}
\usepackage{graphicx}

\makeatletter
\newcommand{\HidePlotKeys}{%
  \@ifpackageloaded{showkeys}{\let\SK@\@gobbletwo}{}%
}
\makeatother

\providecommand{\TauPlotWidth}{0.50\linewidth}
\providecommand{\TauPlotHeight}{0.35\linewidth}

\definecolor{TauBlue}{RGB}{34,92,160}
\definecolor{TauRed}{RGB}{178,52,49}
\definecolor{TauOrange}{RGB}{202,119,20}
\definecolor{TauGreen}{RGB}{39,130,82}

\pgfplotsset{
  tau/axis/.style={
    width=\TauPlotWidth,
    height=\TauPlotHeight,
    xmin=0,xmax=1,
    ymin=0,ymax=0.54,
    xlabel={$\theta=\frac{1}{p}$},
    xlabel style={
      at={(axis description cs:1,0)},
      anchor=base west,
      xshift=0.6em,
      yshift=-1.3em
    },
    ylabel={$\tau$},
    xtick={0,0.5,1},
    ytick={0,0.1,0.2,0.3,0.4,0.5},
    tick label style={font=\small},
    label style={font=\small},
    title style={font=\normalsize,yshift=2pt},
    grid=major,
    grid style={draw=black!12,line width=0.2pt},
    axis line style={draw=black!65},
    tick style={draw=black!65},
    legend style={
      at={(0.5,-0.22)},anchor=north,
      font=\small,
      draw=none,fill=none,
      /tikz/every even column/.append style={column sep=1.2em}
    },
    legend columns=2,
    legend cell align=left,
    legend image post style={xscale=1.4},
    no markers
  },
  tau/dc/.style={color=TauBlue,line width=1.0pt},
  tau/C1/.style={color=black,dotted,line width=0.5pt},
  tau/V/.style={color=black,dashed,line width=0.5pt},
  tau/IM/.style={color=red,line width=0.8pt}
}

\pgfplotsset{
  tau/profile axis/.style={
    tau/axis,
    every axis plot post/.style={},
    width=.46\linewidth,
    height=.33\linewidth,
    xtick={0,.25,.5,.75,1},
    xlabel style={at={(axis description cs:.5,-.16)},anchor=north,xshift=0pt,yshift=0pt},
    tick label style={font=\footnotesize},
    title style={font=\small},
    legend columns=2,
    legend style={font=\footnotesize,draw=none,fill=none,
      /tikz/every even column/.append style={column sep=1em}},
    unbounded coords=jump,
    declare function={
      Kscalar(\th,\nn)=(1-2*\th)^2/(1+4*min(\th^2,(1-\th)^2/(\nn-1)));
      Kuniv(\th)=(1-2*\th)^2;
      sigel(\kk,\nn)=max(0,(1-(\nn-1)*\kk)/(1+sqrt(max(0,\kk*(\nn-(\nn-1)*\kk)))));
      tauel(\th,\kk,\nn)=2*\th*(1-\th)*sigel(\kk,\nn);
    },
  },
  tau/elementary/.style={TauBlue!45!black!60,line width=.65pt,solid,mark=none},
  tau/certified/.style={TauGreen,line width=1.6pt,solid,mark=none},
  tau/full/.style={TauBlue,line width=1.0pt,solid,mark=none},
  tau/restricted/.style={TauOrange,line width=1.0pt,dashed,mark=none}
}

\newcommand{\TauCOneRange}[2]{%
  \draw[black!55,densely dashed,line width=0.7pt]
    (axis cs:#1,0) -- (axis cs:#1,0.54);
  \draw[black!55,densely dashed,line width=0.7pt]
    (axis cs:#2,0) -- (axis cs:#2,0.54);
}
\newcommand{\VerticalLine}[1]{%
  \draw[black!55,densely dashed,line width=0.7pt]
    (axis cs:#1,0) -- (axis cs:#1,0.54);
}

\newcommand{\RRnN}{\RR^{n\times N}}
\newcommand{\Sphere}{\mathbb S^{n-1}}

\newcommand{\taudc}{\tau_{\mathrm{dc}}}

\newif\ifaicolors
\aicolorstrue

\title[Gradient regularity of p-harmonic functions]{On gradient regularity of $p$-harmonic functions and the $C^{p'}$-conjecture}
\date{}

\author{Linus Behn}
\address{%
	Fakult\"{a}t  f\"{u}r Mathematik,
	University of Bielefeld,
	Universit\"{a}tsstrasse~25, 33615 Bielefeld, Germany}
\email{linus.behn@math.uni-bielefeld.de}

\author{Lars Diening}
\email{lars.diening@uni-bielefeld.de}

\author{Simon Nowak}
\email{simon.nowak@uni-bielefeld.de}


\begin{document}

\begin{abstract}
  We study quantitative regularity of the gradient, the stress, and the energetic gradient of $p$-harmonic functions. Our main focus is the $C^1$-threshold conjecture, which predicts $C^1$-regularity of the gradient in the subquadratic case and of the stress in the superquadratic case. For $p>2$, a uniform interior $C^{1,\alpha}$ estimate for $p$-harmonic maps with $\alpha>1/(p-1)$ implies the $C^{p'}$-conjecture.  The $C^1$-threshold conjecture was verified in the scalar case in the plane by Iwaniec and Manfredi using complex analysis. We verify the $C^1$-threshold conjecture for scalar equations in three dimensions for $4/3\le p\le23/4$, in four dimensions for $200/101\le p\le12/5$, and for planar systems with arbitrary target dimension for $7/6\le p\le7$.

\end{abstract}

\thanks{This work was partially funded by the Deutsche Forschungsgemeinschaft (DFG, German Research Foundation) - SFB 1283/2 2021 - 317210226 (project A7)}

\maketitle
\tableofcontents


\section{Introduction}
\label{sec:introduction}

In this paper we investigate the regularity of $p$-harmonic maps. In particular, for a domain $\Omega\subset\RRn$, $n\geq2$, and $p\in(1,\infty)$ we consider weak solutions $u\in W^{1,p}_{\loc}(\Omega;\RRN)$ of
\begin{align}
  \label{eq:p-Laplace}
  -\Delta_p u\coloneqq-\divergence\bigl(\abs{\nabla u}^{p-2}\nabla u\bigr)=0.
\end{align}
We are interested both in the scalar case $N=1$, where~\eqref{eq:p-Laplace} is known as the \emph{$p$-Laplace equation}, and in the vectorial case $N\geq2$ of the \emph{$p$-Laplace system}. We use the convention $(\nabla u)_{j\alpha}=\partial_j u^\alpha$, interpret $\abs{\nabla u}$ as the Frobenius norm of $\nabla u\in\RRnN$, and take the divergence column-wise.  For a ball $B$, we set $\mean{f}_B:=\fint_B f\,dx$.

Based on our results on $p$-harmonic maps, we also study the regularity of solutions of the $p$-Poisson problem
\begin{align}
  \label{eq:Poisson}
  \begin{aligned}
    -\Delta_p w &= f, &\qquad&\text{in $\Omega$},\\
    w&=0 &\qquad&\text{on $\partial\Omega$}.
  \end{aligned}
\end{align}
Other types of boundary conditions are possible, and sometimes we use $f=\divergence F$ as the data. Our regularity results concern the interior of $\Omega$ and do not require a particular boundary condition.

\subsection{Nonlinear gradients and critical-point decay}

A central role throughout this paper is played by various powers of the gradient. For $s>0$ we introduce the homogeneous maps
\begin{align}
  \label{eq:nonlinear-fields}
  Z_s(P)&\coloneqq\abs P^{s-1}P,
  \qquad P\in\RRnN,
\end{align}
with $Z_s(0)=0$. For a function $u\in W^{1,1}_\loc (\RRn,\RRN)$, we refer to the functions $Z_s(\nabla u)$ as \emph{nonlinear gradients}. Besides the gradient $\nabla u=Z_1(\nabla u)$ itself, two nonlinear gradients play a particular role in the regularity theory of $p$-harmonic maps, namely the \emph{stress}
\begin{align}
  \label{eq:stress}
  A(\nabla u)&\coloneqq Z_{p-1}(\nabla u)=\abs{\nabla u}^{p-2}\nabla u,
\end{align}
and the \emph{energetic gradient} 
\begin{align*}
	V(\nabla u)\coloneqq Z_{p/2}(\nabla u)=\abs{\nabla u}^{(p-2)/2}\nabla u.	
\end{align*}
These fields point in the same direction as $\nabla u$, and the terminology for $V$ reflects the relation
\begin{align}
  \label{eq:energetic-gradient}
  \abs{V(\nabla u)}^2=A(\nabla u):\nabla u=\abs{\nabla u}^p,
\end{align}
where $:$ denotes the Frobenius pairing. 
It parallels the notion of the energetic stress tensor in~\cite{BehnCianchiDieningPeng2026}. In many situations, it is possible to transfer regularity results from one nonlinear gradient to another. In this paper for instance, we prove weighted estimates only for the energetic gradient $V(\nabla u)$ and subsequently transfer this regularity to $Z_s(\nabla u)$ for arbitrary $s>0$.

Classical regularity theory ensures that the gradient of every weakly $p$-harmonic map belongs to $C^{0,\alpha_0}_{\loc}(\Omega;\RRnN)$ for some $\alpha_0=\alpha_0(n,N;p)\in(0,1)$. The scalar case goes back to Ural'tseva~\cite{Uraltseva1968}, with subsequent extensions in~\cite{Evans1982,DiBenedetto1983,Lewis1983}. For the vectorial system, Uhlenbeck~\cite{Uhlenbeck1977} established gradient H\"older regularity in the range $p\ge2$. The singular range $1<p<2$ was treated by Acerbi and Fusco~\cite{AcerbiFusco1989}. Hamburger~\cite{Hamburger1992} established regularity for the full range $1<p<\infty$ in the framework of differential forms, using a duality argument to deduce the subquadratic case from the superquadratic one. A unified approach to both regimes including quantitative excess-decay estimates, was developed in~\cite{DieningStroffoliniVerde2009}. In all these results, $\alpha_0$ is a small (unspecified) number. 

Since $p$-harmonic maps are smooth wherever their gradient does not vanish, the possible loss of regularity is confined to the \emph{critical set} $\mathcal C(u):=\set{x\in\Omega\colon\nabla u(x)=0}$. We describe their behaviour near critical points by estimates of the form
\begin{align}
  \label{eq:critical-point-decay-intro}
  \abs{\nabla u(x)}
  \leq C\abs{x-x_0}^{a}
  \qquad\text{for $x$ sufficiently close to $x_0\in\mathcal C(u)$}.
\end{align}
We call $a>0$ an admissible critical-point decay exponent if every $p$-harmonic map satisfies \eqref{eq:critical-point-decay-intro} at each of its critical points, with a constant and a neighbourhood that may depend on the solution and the point. We denote the supremum of these exponents by $\alpha=\alpha(n,N;p)$. This definition does not imply an estimate at the limiting exponent $\alpha$. Our aim is to obtain explicit admissible exponents together with quantitative, scale-invariant estimates. Combined with regularity estimates away from the critical set, these yield the regularity results for the gradient $\nabla u$ and the associated nonlinear gradients $Z_s(\nabla u)$. For ease of presentation, we also refer to $\alpha$ as a smoothness parameter for $\nabla u$, keeping in mind the possible loss at the limiting exponent.

The critical point decay \eqref{eq:critical-point-decay-intro} of $\nabla u$ can directly be transferred to other nonlinear gradients: By homogeneity, the optimal critical-point decay exponent of $Z_s(\nabla u)$ equals $s\alpha$. In particular, the corresponding exponents for the quantities $A(\nabla u)$ and $V(\nabla u)$ are $\beta=(p-1)\alpha$ and $\gamma=p\alpha/2=\beta p'/2$, respectively, where $p'=\frac{p}{p-1}$. It is convenient to use the coordinates
\begin{align*}
  \theta&\coloneqq\frac1p,\qquad \tau\coloneqq\frac{\alpha}{p'}=(1-\theta)\alpha.
\end{align*}
We write $\tau(n,N;\theta)$ to emphasize the dependence on the spatial and target dimensions, or simply $\tau(\theta)$ if these dimensions are fixed. In these coordinates the three relevant exponents are related by
\begin{align}
  \label{eq:tau-alpha-beta-gamma}
  \begin{aligned}
  	\tau&=\frac{\alpha}{p'}=\frac{\beta}{p}=\frac{2\gamma}{pp'},\qquad\text{i.e.},
  	\\
  	\tau&=(1-\theta)\alpha=\theta\beta=2\theta(1-\theta)\gamma.
  \end{aligned}
\end{align}
Thus, the curve $\theta \mapsto \tau(\theta)$ completely describes the critical-point decay of these three quantities. In particular, $\tau(\theta)$ gives us criteria for the $C^1$-regularity of different nonlinear gradients:

If $Z_s(\nabla u)$ is locally Lipschitz for every $p$-harmonic map, then at each critical point $\abs{\nabla u(x)}^s\lesssim\abs{x-x_0}$, which gives the necessary condition $\tau\geq(1-\theta)/s$. Conversely, Remark~\ref{rem:uniform-critical-decay} and Theorem~\ref{thm:homogeneity-transfer} give $Z_s(\nabla u)\in C^1_{\loc}$ whenever $\tau>(1-\theta)/s$. In particular, we have the three strict thresholds
\begin{align}
  \label{eq:intro-general-thresholds}
  \begin{aligned}
    \tau>1-\theta &\quad\Longrightarrow\quad \nabla u\in C^1_{\loc},\\
    \tau>2\theta(1-\theta)&\quad\Longrightarrow\quad V(\nabla u)\in C^1_{\loc},\\
    \tau>\theta&\quad\Longrightarrow\quad A(\nabla u)\in C^1_{\loc}.
  \end{aligned}
\end{align}
Theorem~\ref{thm:thresholds} gives the corresponding sufficient conditions in terms of the weighted estimates proved below.

\subsection{Previous results in the scalar planar case}

The optimal critical-point exponent is known explicitly in the planar scalar case $(n,N)=(2,1)$.  Explicit homogeneous solutions with the optimal regularity were introduced in~\cite{Dobrowolski1985,Aronsson1986}. The matching regularity theorem was established by Iwaniec and Manfredi~\cite{IwaniecManfredi1989,Aronsson1989}. In particular, they showed
\begin{align}
  \label{eq:alpha-plane}
  \alpha(2,1;p)
  &= \frac16\bigg(
       1+\frac1{p\!-\!1}
       +\sqrt{1+\frac{14}{p\!-\!1}+\frac1{(p\!-\!1)^2}}
     \bigg)
   = \frac{p+\sqrt{p^2+12p-12}}{6(p-1)}.
\end{align}
At $p=2$, the value $\alpha(2,1;2)=1$ reflects the linear vanishing of gradients at nondegenerate critical points, although harmonic functions are smooth. Thus $\alpha$ measures critical-point decay rather than the full classical smoothness of the gradient.

The qualitative regularity theorem of Iwaniec and Manfredi for $(n,N)=(2,1)$ does not by itself provide uniform estimates controlled by the size of the solution. Building on~\cite{BaernsteinKovalev2005}, Ara\'ujo, Teixeira, and Urbano~\cite{AraujoTeixeiraUrbano2017} obtained quantitative gradient estimates with a suboptimal exponent, which nevertheless sufficed to prove the $C^{p'}$-conjecture in the plane, discussed below. These estimates were subsequently used in~\cite{BalciDieningWeimar2020} to establish decay of the mean oscillations of $\nabla u$ for $1<p<2$ and of $A(\nabla u)$ for $p>2$, with every decay exponent strictly below one.  Recently, Sobral, Teixeira, and Urbano~\cite{SobralTeixeiraUrbano2026} obtained uniform gradient H\"older estimates for $p>2$ at every exponent strictly below the optimal qualitative exponent. In the complementary range $1<p<2$, Manfredi, Sobral, Teixeira, and Urbano~\cite{ManfrediSobralTeixeiraUrbano2026} established uniform higher-order estimates at every order strictly below the optimal Iwaniec--Manfredi regularity. By planar $p$--$p'$ duality, their result also gives higher-order estimates for the stress when $p>2$. In particular, it yields uniform local Lipschitz estimates for $\nabla u$ when $1<p<2$ and for $A(\nabla u)$ when $p>2$.

\begin{figure}[ht!]
	\centering
	\begin{tikzpicture}[scale=0.6]
		\begin{axis}[
			axis lines = middle,
			xmin=0,
			xmax=1,
			ymin=0,
			ymax=5,
			xtick={0.001,1/2,1},
			xticklabels={$\frac{1}{\infty}$,$\frac{1}{2}$,$\frac{1}{1}$},
			ytick={0.01,1/3,1,2,3,4},
			yticklabels={0,$\frac{1}{3}$,1,2,3,4},
			x label style = {at={(axis description cs: 1.05,0)}},
			xlabel = {\(\theta=\frac{1}{p}\)}
			]
			\node[left] at (axis cs:0,0) {0};
			\node[below right] at (axis cs:0,0) {$\frac{1}{\infty}$};
			\node[rotate=90, left] at (axis cs: 0.05,4) {Regularity/Homogeneity};
			\addplot [domain=0:0.95,samples=100,color=blue,thick]
			{((1+12*x-12*x^2)^(0.5)+1)/(6-6*x)};
			\addlegendentry{\(\alpha\)}
		\end{axis}
	\end{tikzpicture}
	\hspace{2em}
  \begin{tikzpicture}[scale=0.7]
		\begin{axis}[
			axis lines = middle,
			axis equal image,
			xmin=-0.15,
			xmax=1.15,
			ymin=-0.2,
			ymax=0.7,
			xtick={0.0,1/2,1},
			xticklabels={$\frac{1}{\infty}$,$\frac{1}{2}$,$\frac{1}{1}$},
			ytick={0,1/3,0.5},
			yticklabels={0,$\frac{1}{3}$,$\frac{1}{2}$},
			x label style = {at={(axis description cs: 1.05,0)}},
			xlabel = {\(\theta=\frac{1}{p}\)}
			]
			\node[below right] at (axis cs:0,0) {$\frac{1}{\infty}$};
			\draw[blue,dotted] (axis cs: .5,1/6) ellipse ({sqrt(3)/3} and 1/2-1/6);
			\draw[black,dashed] (axis cs: 1,0) -- (axis cs: 1,0.55);
			\addplot [domain=0:1,samples=100,color=blue]
			{1/6*(1+sqrt(1+12*x-12*x*x))};
			\addlegendentry{\(\tau(2,1;\theta) = \frac 16 (1\!+\!\sqrt{1\!+\!12\theta \!-\!12\theta ^2})\)}
		\end{axis}
	\end{tikzpicture}
	\caption{Smoothness of~$\nabla u$ for scalar $p$-harmonic functions in the plane~\cite{IwaniecManfredi1989}, i.e. $(n,N)=(2,1)$, expressed in $\alpha(p)$ on the left and $\tau(\theta)$ on the right. The curve $\tau(\theta)$ is part of the dotted ellipse.}
	\label{fig:thetaalpha}
\end{figure}
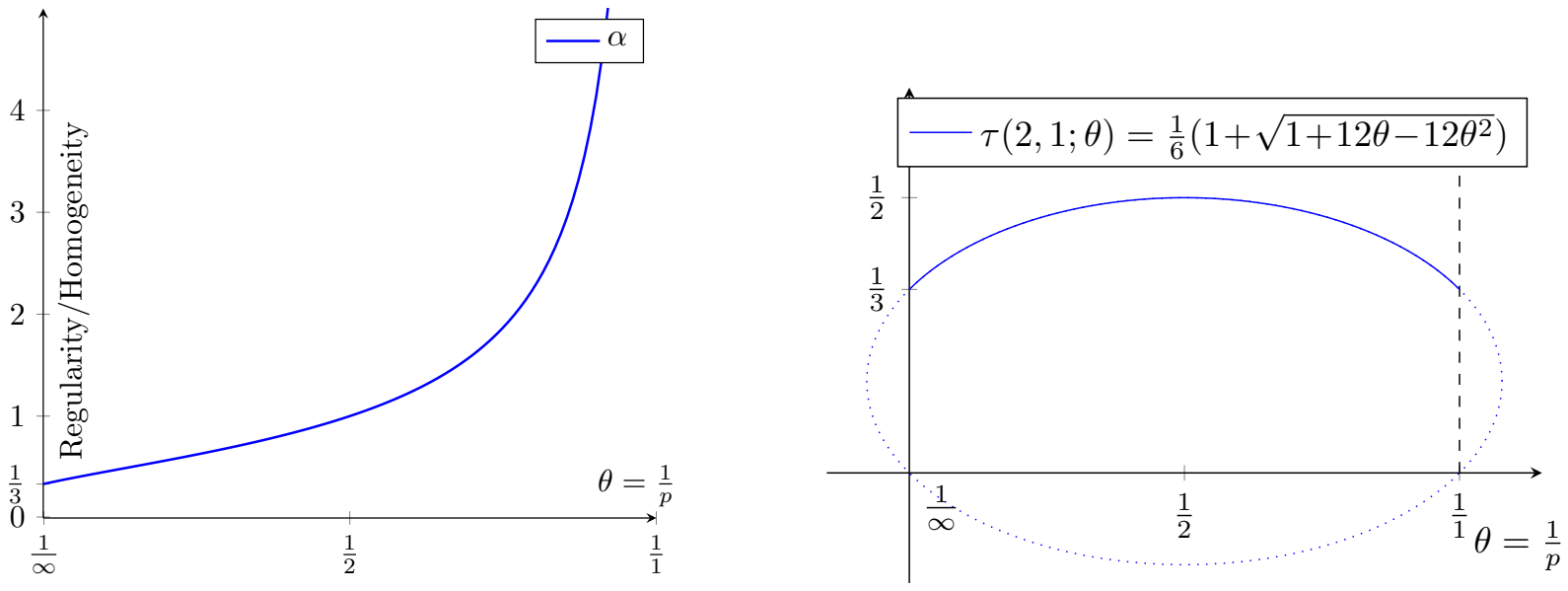

In terms of $\theta$ and $\tau$, the complicated formula~\eqref{eq:alpha-plane} reduces to
\begin{align}
  \label{eq:plane-ellipse}
  3\left(\tau-\frac16\right)^2
  +\left(\theta-\frac12\right)^2
  =\frac13
  \qquad \text{and} \qquad
  \tau=\frac{1+\sqrt{1+12\theta(1-\theta)}}6.
\end{align}
The advantage of this representation can be seen in Figure~\ref{fig:thetaalpha}. The curve $\tau(\theta)$ is part of the ellipse described in~\eqref{eq:plane-ellipse}. The limiting value $\lim_{\theta\downarrow0}\tau(2,1;\theta)=\frac13$ agrees with the optimal gradient H\"older exponent recently proved for planar $\Delta_\infty$-harmonic functions~\cite{Xu2026}. The limit $\lim_{\theta\uparrow1}\tau(2,1;\theta)=\frac13$ shows that $\alpha\sim p'/3$ as $p\downarrow1$. This is easily seen in the right picture of Figure~\ref{fig:thetaalpha} but difficult to see in the left picture.

Planar $p$--$p'$ duality identifies $A_p(\nabla u)$, up to rotation, with the gradient of a $p'$-harmonic conjugate function~\cite{AronssonLindqvist1988}. Since this correspondence is reversible, the optimal growth exponents satisfy
\begin{align*}
  \beta(2,1;p)=\alpha(2,1;p')=(p-1)\alpha(2,1;p),
\end{align*}
which explains the symmetry $\tau(2,1;\theta)=\tau(2,1;1-\theta)$, see Figure~\ref{fig:thetaalpha}. For $n\geq3$, the corresponding duality involves differential forms~\cite{Hamburger1992} and no longer implies this symmetry for scalar $p$-harmonic functions.

\subsection{Main results for \texorpdfstring{$p$}{p}-harmonic maps}

Motivated by the planar scalar theory and the examples of $p$-harmonic maps in~\cite{BalciDieningWeimar2020,BalciBehnDieningStorn2026}, we formulate the following conjecture, which we call the $C^1$-threshold conjecture for the gradient and stress:
\begin{conjecture}[$C^1$-threshold conjecture]
  \label{con:C1-threshold}
  For every $n\geq2$, $N\geq1$ and every $p$-harmonic map $u:\Omega\to\RRN$ we have
  \begin{enumerate}
  \item $\nabla u \in C^1(\Omega)$ for $p \in (1,2]$.
  \item $A(\nabla u) \in C^1(\Omega)$ for $p \in [2, \infty)$.
  \end{enumerate}
\end{conjecture}
A necessary condition for this conjecture, in terms of the critical-point decay parameter $\tau$, is
\begin{align}
  \label{eq:C1-threshold-tau-theta}
  \tau(n,N;\theta)\geq \min\set{\theta,1-\theta}.
\end{align}
A uniform quantitative critical-point decay estimate with exponent strictly above this threshold yields the corresponding $C^1$-regularity by Theorem~\ref{thm:homogeneity-transfer}. Equality alone does not settle the endpoint. The conjecture holds in the planar scalar case by the theory of Iwaniec and Manfredi. It is also consistent with the explicit vectorial examples in Figure~\ref{fig:BBDS26}, discussed below.

In the scalar case, the recent estimates of Lee and Lee~\cite{LeeLee2026} imply the $C^1$-threshold conjecture in every dimension for $p>2$ sufficiently close to~$2$. In terms of $\theta$ and $\tau$, their estimates yield $\tau(n,1;\theta)\geq \theta+c(\tfrac12-\theta)$ for every fixed $c\in(0,1)$ and $\theta<\frac12$ sufficiently close to $\frac12$, with the neighbourhood depending on $n$ and $c$.

In the complementary regime of large $p$, the recent preprint of Ma, Wang, and Zhu~\cite[Corollary~8.2]{MaWangZhu2026} establishes uniform gradient H\"older estimates in the scalar case for every $n\geq3$ with exponent $B/(p-1)$, for any fixed $B>0$ and all sufficiently large $p$ depending on $n$ and $B$. In our coordinates, this gives $\tau(n,1;\theta)\geq B\theta$ for sufficiently small $\theta>0$. Taking $B=4$ and applying Theorem~\ref{thm:homogeneity-transfer} yields $A(\nabla u),V(\nabla u)\in C^{1,\delta}_{\loc}$ for every $0<\delta<1$ when $p$ is sufficiently large. Thus, their homogeneous estimates also imply the scalar $C^1$-threshold conjecture in this regime.

Our main result establishes the conjecture, together with uniform quantitative estimates, on the following intervals.

\begin{theorem}[Main result for $p$-harmonic maps]
  \label{thm:intro-main}
  Let $u\in W^{1,p}_{\loc}(\Omega;\RRN)$ be $p$-harmonic and suppose that one of the following conditions holds:
  \begin{align*}
    n=2,\quad N\geq1:&\qquad \frac76\leq p\leq7,\\
    n=3,\quad N=1:&\qquad \frac43\leq p\leq\frac{23}4,\\
    n=4,\quad N=1:&\qquad \frac{200}{101}\leq p\leq\frac{12}5.
  \end{align*}
  Then there exists $\delta>0$ depending only on $n,N,p$ such that $A(\nabla u)\in C^{1,\delta}_{\loc}(\Omega;\RRnN)$ for $p>2$ and $\nabla u \in C^{1,\delta}_{\loc}(\Omega;\RRnN)$ for $p<2$. In particular, Conjecture~\ref{con:C1-threshold} holds in the stated ranges. Moreover, for every $q>1$ and every ball $B_{2R}\Subset\Omega$, we have 
  \begin{align}
    \label{eq:intro-relative-derivativege}
    R\norm{\nabla A(\nabla u)}_{L^\infty(B_R)}&\leq C\bigg(\fint_{B_{2R}}\abs{A(\nabla u)-\mean{A(\nabla u)}_{B_{2R}}}^q\,dx\bigg)^{1/q}
  \end{align}
  for $p>2$ and 
  \begin{align}
  	\label{eq:intro-relative-derivativele}
  	R\norm{\nabla^2 u}_{L^\infty(B_R)}&\leq C\bigg(\fint_{B_{2R}}\abs{\nabla u-\mean{\nabla u}_{B_{2R}}}^q\,dx\bigg)^{1/q}
  \end{align}
  for $p<2$, with $C$ depending only on $n,N,p,q$. Moreover, the derivative of $A(\nabla u)$ for $p>2$ and of $\nabla u$ for $p<2$ vanishes on the critical set of $u$.
\end{theorem}

In fact, we obtain an absolute $C^{1,\delta}$ estimate; see Theorem~\ref{thm:thresholds} and Corollary~\ref{cor:connected-current-ranges}. The first assertion gives a common proof for planar equations and systems, in particular for $(n,N)=(2,2)$. In the scalar planar case, the stronger qualitative result for the full range $1<p<\infty$ is already known from the theory of Iwaniec and Manfredi. At $p=2$, all the regularity and oscillation estimates in Theorem~\ref{thm:intro-main} follow from classical harmonic estimates; only the additional assertion that the derivative vanishes on the critical set must be omitted, as the harmonic polynomial $u(x)=x_1^2-x_2^2$ shows. The estimates in terms of oscillation will be particularly useful for the inhomogeneous equation.

\begin{figure}[htbp]
  \centering
  \begin{tikzpicture}
    \HidePlotKeys
    \begin{groupplot}[
      tau/profile axis,
      group style={group name=tau-main,group size=2 by 2,horizontal sep=.7cm,vertical sep=.85cm,
        xlabels at=edge bottom,xticklabels at=edge bottom,
        ylabels at=edge left,yticklabels at=edge left},
    ]
      \nextgroupplot[title={$(n,N)=(2,1)$},legend to name=tau-main-legend]
        \addplot[tau/C1,domain=0:1,samples=201]{min(x,1-x)};
        \addlegendentry{Gradient/stress threshold}
        \addplot[tau/V,domain=0:1,samples=201]{2*x*(1-x)};
        \addlegendentry{Energetic-gradient threshold}
        \addplot[tau/elementary,domain=0:1,samples=401]{tauel(x,Kscalar(x,2),2)};
        \addlegendentry{Elementary absorption}
        \addplot[tau/IM,domain=0:1,samples=201]{(1+sqrt(1+12*x*(1-x)))/6};
        \addlegendentry{Planar scalar upper bound}
        \addplot[tau/certified] table[col sep=comma,x=theta,y=tau_certified]{csv/tau_flux_certified_n2_N1.csv};
        \addlegendentry{Certified lower bounds}
        \addplot[tau/full] table[col sep=comma,x=theta,y=tau_full]{csv/tau_flux_full_n2_N1.csv};
        \addlegendentry{Full numerical search}
      \nextgroupplot[title={$(n,N)=(2,2)$}]
        \addplot[tau/C1,domain=0:1,samples=201]{min(x,1-x)};
        \addplot[tau/V,domain=0:1,samples=201]{2*x*(1-x)};
        \addplot[tau/elementary,domain=0:1,samples=401]{tauel(x,Kuniv(x),2)};
        \addplot[tau/IM,domain=0:1,samples=201]{(1+sqrt(1+12*x*(1-x)))/6};
        \addplot[tau/certified] table[col sep=comma,x=theta,y=tau_certified]{csv/tau_flux_certified_n2_N2.csv};
        \addplot[tau/full] table[col sep=comma,x=theta,y=tau_full]{csv/tau_flux_full_n2_N2.csv};
      \nextgroupplot[title={$(n,N)=(3,1)$}]
        \addplot[tau/C1,domain=0:1,samples=201]{min(x,1-x)};
        \addplot[tau/V,domain=0:1,samples=201]{2*x*(1-x)};
        \addplot[tau/elementary,domain=0:1,samples=401]{tauel(x,Kscalar(x,3),3)};
        \addplot[tau/IM,domain=0:1,samples=201]{(1+sqrt(1+12*x*(1-x)))/6};
        \addplot[tau/certified] table[col sep=comma,x=theta,y=tau_certified]{csv/tau_flux_certified_n3_N1.csv};
        \addplot[tau/full] table[col sep=comma,x=theta,y=tau_full]{csv/tau_flux_full_n3_N1.csv};
      \nextgroupplot[title={$(n,N)=(4,1)$}]
        \addplot[tau/C1,domain=0:1,samples=201]{min(x,1-x)};
        \addplot[tau/V,domain=0:1,samples=201]{2*x*(1-x)};
        \addplot[tau/elementary,domain=0:1,samples=401]{tauel(x,Kscalar(x,4),4)};
        \addplot[tau/IM,domain=0:1,samples=201]{(1+sqrt(1+12*x*(1-x)))/6};
        \addplot[tau/certified] table[col sep=comma,x=theta,y=tau_certified]{csv/tau_flux_certified_n4_N1.csv};
        \addplot[tau/full] table[col sep=comma,x=theta,y=tau_full]{csv/tau_flux_full_n4_N1.csv};
    \end{groupplot}
  \end{tikzpicture}
  \par\smallskip
  \pgfplotslegendfromname{tau-main-legend}
  \caption{Bounds and numerical estimates for the critical-point decay parameter $\tau$. The thin curves are the elementary absorption profiles, the thick green segments show the lower bounds proved on the indicated intervals, and the solid blue curves show the best sampled candidate found by either the full or the restricted search. A gap in a blue curve means that neither search found an improvement over the elementary estimate there. The sampled candidates are not certified lower bounds. The dotted and dashed black curves give the two $C^1$ thresholds, and the red curve is the planar scalar upper bound. The harmonic value at $\theta=1/2$ follows from classical regularity. Here $\theta=1/p$ and $\tau=(1-\theta)\alpha$.}
  \label{fig:geometric-numerical-tau-theta}
  \label{fig:main-results}
\end{figure}
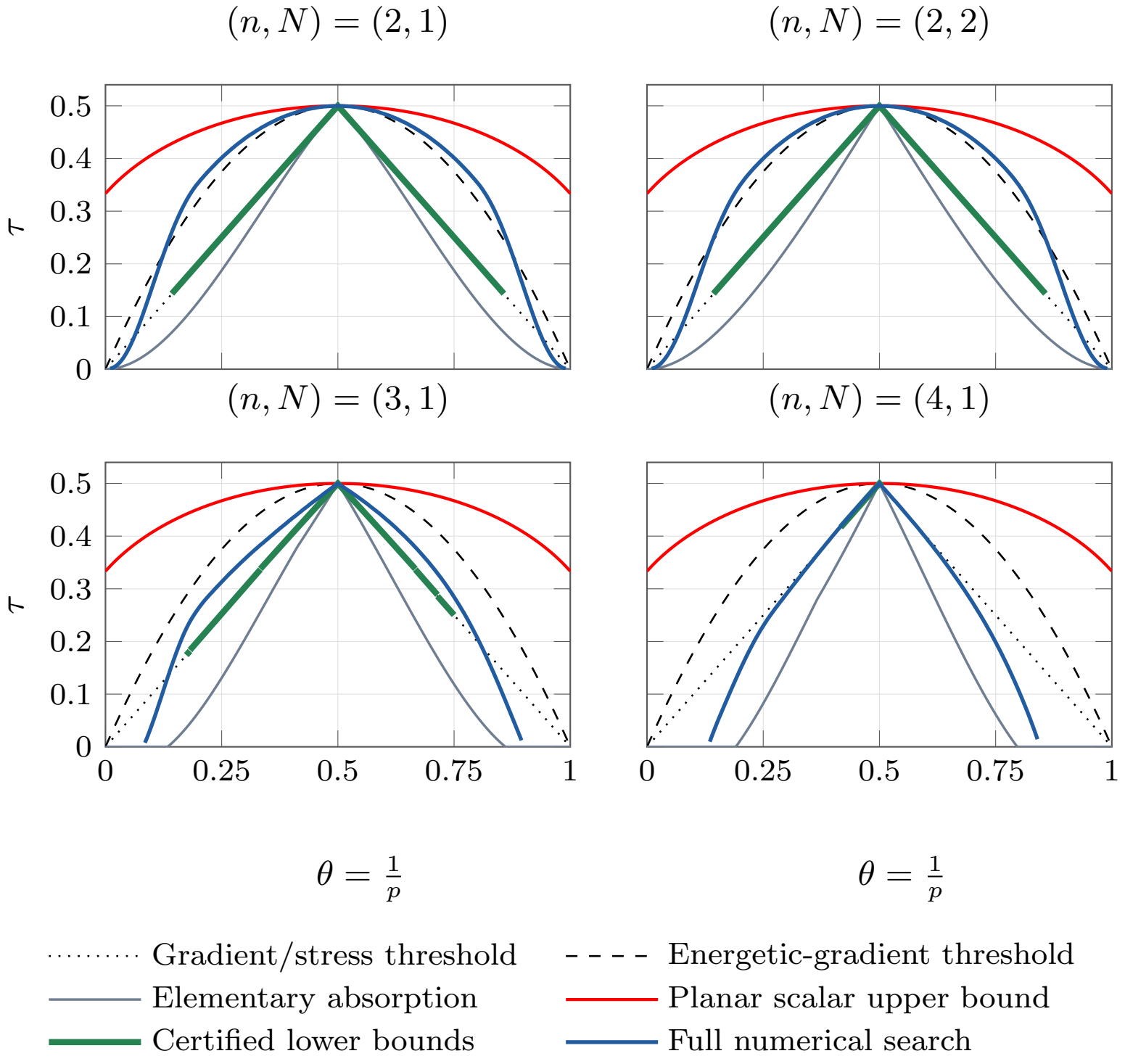

Our weighted method provides a lower bound $\taudc$ for the critical-point decay parameter~$\tau$, defined precisely in~\eqref{eq:admissible-curve}. In Figure~\ref{fig:main-results} we display explicit certified lower bounds for $\taudc$ together with the elementary absorption profiles and the two relevant thresholds, namely $\min\{\theta,1-\theta\}$ for the gradient/stress and $2\theta(1-\theta)$ for the energetic gradient. The figure also includes the planar scalar Iwaniec--Manfredi exponent, which is an upper bound for $\tau$ in all the cases considered here by extending planar scalar solutions in the remaining spatial and target directions. The figure also shows the best numerical profiles found by the two searches described in Section~\ref{subsec:geometric-numerical-profiles}. Both vary the radial coefficients $\mu_1,\mu_2$, and the restricted search sets $\lambda_6=\lambda_7=0$ in the spherical comparison $\mathcal D(W;\lambda)$. These profiles are exploratory: positivity is tested at finitely many angles and weights, and the sampled values are not asserted to be rigorous lower bounds. The certified curves give sufficient bounds, not optimal exponents. In addition to Theorem~\ref{thm:intro-main}, the method yields quantitative estimates for arbitrary homogeneities $s>0$ whenever the corresponding strict threshold is reached, and H\"older estimates below that threshold; see Theorem~\ref{thm:thresholds}.

\subsection{Further conjectures and limitations of regularity}

\begin{figure}
  \begin{tikzpicture}
    \def\BBDSkey#1#2{%
      \tikz[baseline=-0.5ex]{\draw[#1,thick] (0,0)--(0.5,0);}%
      \,$n=#2$%
    }

    \begin{axis}[
      tau/axis,
      width=0.90\linewidth,
      height=0.40\linewidth,
      ymax=0.65,
      ytick={0,0.25,0.5},
      legend columns=2,
      legend style={
        name=thresholdlegend,
        at={(0.5,-0.32)},
        anchor=north,
        draw=none,
        fill=none,
        font=\small,
        /tikz/every even column/.append style={column sep=1em}
      },
      ]
      \TauCOneRange{0}{1}

      \addplot[tau/C1,black,dotted,domain=0:1,samples=201]
      {min(x,1-x)};
      \addlegendentry{$C^1$-threshold}

      \addplot[tau/V,black,dashed,domain=0:1,samples=201]
      {2*x*(1-x)};
      \addlegendentry{$V(\nabla u)\in C^1$}

      \addplot[blue,thick,domain=0:1,samples=201,mark=none,forget plot]
      {(sqrt(1+12*x-12*x^2)-1)/2};

      \addplot[green!60!black,thick,domain=0:1,samples=201,mark=none,forget plot]
      {(sqrt(1+18*x-15*x^2)-1-x)/2};

      \addplot[orange,thick,domain=0:1,samples=201,mark=none,forget plot]
      {(sqrt(1+24*x-16*x^2)-1-2*x)/2};

      \addplot[red,thick,domain=0:1,samples=201,mark=none,forget plot]
      {(sqrt(1+48*x)-1-6*x)/2};

      \addplot[violet,thick,domain=0:1,samples=201,mark=none,forget plot]
      {(sqrt(1+96*x+128*x^2)-1-14*x)/2};
    \end{axis}

    \node[anchor=north,inner sep=0pt,font=\small]
    at ([yshift=-3pt]thresholdlegend.south) {%
      \BBDSkey{blue}{2}\quad
      \BBDSkey{green!60!black}{3}\quad
      \BBDSkey{orange}{4}\quad
      \BBDSkey{red}{8}\quad
      \BBDSkey{violet}{16}%
    };
  \end{tikzpicture}
  \caption{Smoothness~$\tau$ of the constructed vectorial $p$-harmonic functions for $n \geq 2$ from \cite{BalciBehnDieningStorn2026} for certain $N=N(n)$.}
  \label{fig:BBDS26}
\end{figure}
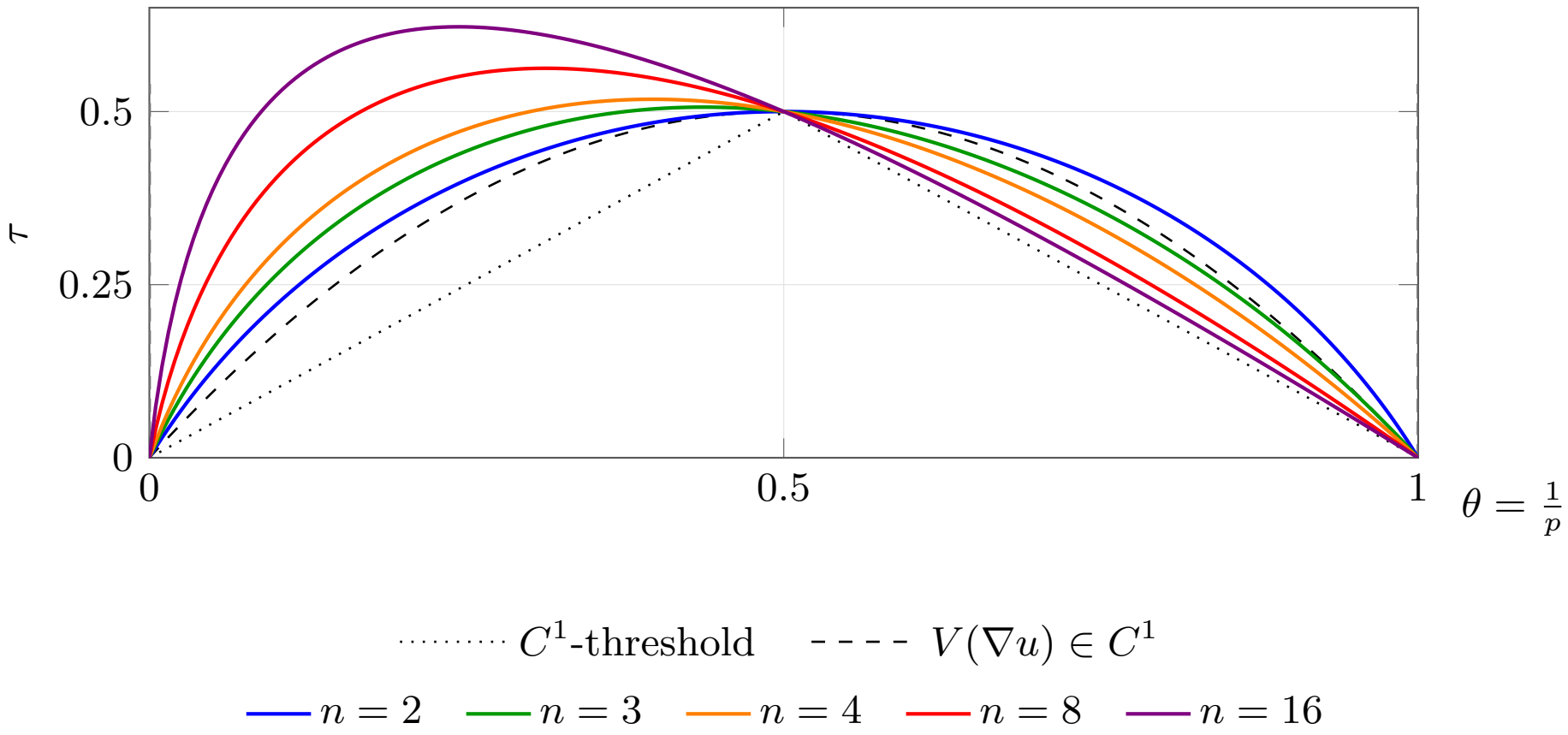

In the recent paper~\cite{BalciBehnDieningStorn2026} we constructed explicit examples of $p$-harmonic maps for $n,N\geq2$ and certain target dimensions $N=N(n)$. Their critical-point decay exponents, expressed in terms of~$\tau$, are presented in Figure~\ref{fig:BBDS26}. These examples do not violate the $C^1$-threshold conjecture, but they show the limitations of a stronger conjecture concerning the energetic gradient.

Motivated by the planar scalar theory, Balci, Diening, and Weimar conjectured in~\cite[Conjecture~2.28]{BalciDieningWeimar2020} that every $p$-harmonic map satisfies $V(\nabla u)\in C^1$, independently of the dimensions $n$ and $N$. In terms of the critical-point decay parameter, a necessary condition for this regularity is
\begin{align}
  \label{eq:V-in-C1}
  \tau(n,N;\theta)\geq 2\theta(1-\theta).
\end{align}
As above, quantitative decay strictly above this threshold yields the corresponding $C^1$-regularity, whereas equality alone does not settle the endpoint.

The conjecture in its full generality fails in dimensions $n\geq3$. For every such $n$ and suitable target dimensions $N=N(n)$, the examples in~\cite{BalciBehnDieningStorn2026} satisfy $V(\nabla u)\notin C^1$ throughout the range $1<p<2$. In Figure~\ref{fig:BBDS26}, the corresponding curves lie below the threshold~\eqref{eq:V-in-C1} for $\theta>\frac12$. More recently, Kauranen and Siltakoski~\cite{KauranenSiltakoski2026} established failure of this regularity also in the scalar case, for every $n\geq3$ and $p<2$ sufficiently close to~$2$. These counterexamples do not address the superquadratic range $p>2$.

\begin{figure}
  \begin{tikzpicture}
    \begin{axis}[tau/axis,title={$n=2,3,4$, $N=1$},
      width=0.85\linewidth,
      height=0.40\linewidth,
      xtick={0,0.5,1},
      xticklabels={$0$,$0.5$,$1$},
      extra x ticks={0.618448819,0.779529675},
      extra x tick labels={$0.62$,$0.78$},
      extra x tick style={
        grid=none,
        tick label style={yshift=-0.7em},
      },
      legend columns=3]
      \addplot[tau/C1,domain=0:1,samples=201]
      {min(x,1-x)};
      \addlegendentry{$C^1$-threshold}
      \addplot[tau/V,domain=0:1,samples=201]
      {2*x*(1-x)};
      \addlegendentry{$V(\nabla u) \in C^1$}
      \addplot[blue,domain=0:1,samples=201,mark=none]
      {(1+sqrt(1+12*x*(1-x)))/6};
      \addlegendentry{Planar, $n=2$}
      \addplot[color=green!60!black] table[col sep=comma,x=theta,y=tau_axial]{csv/tau_axial_n3_N1.csv};
      \addlegendentry{Axial, $n=3$}
      \addplot[color=orange] table[col sep=comma,x=theta,y=tau_axial]{csv/tau_axial_n4_N1.csv};
      \addlegendentry{Axial, $n=4$}
      \addplot[color=red] table[col sep=comma,x=theta,y=tau_O2xO2]{csv/tau_O2xO2_n4_N1.csv};
      \addlegendentry{$O(2)\!\times\! O(2)$, $n=4$}
      \VerticalLine{0.618448819}
      \VerticalLine{0.779529675}
    \end{axis}
  \end{tikzpicture}%
  \caption{Critical-point decay parameters of the planar scalar example and numerically computed homogeneous scalar examples in dimensions three and four (numerical evidence, not rigorous upper bounds). The vertical lines mark the nontrivial intersections of the three-dimensional axial curve and the four-dimensional $O(2)\times O(2)$ curve with the threshold~\eqref{eq:V-in-C1}.}
  \label{fig:3d4d}
\end{figure}
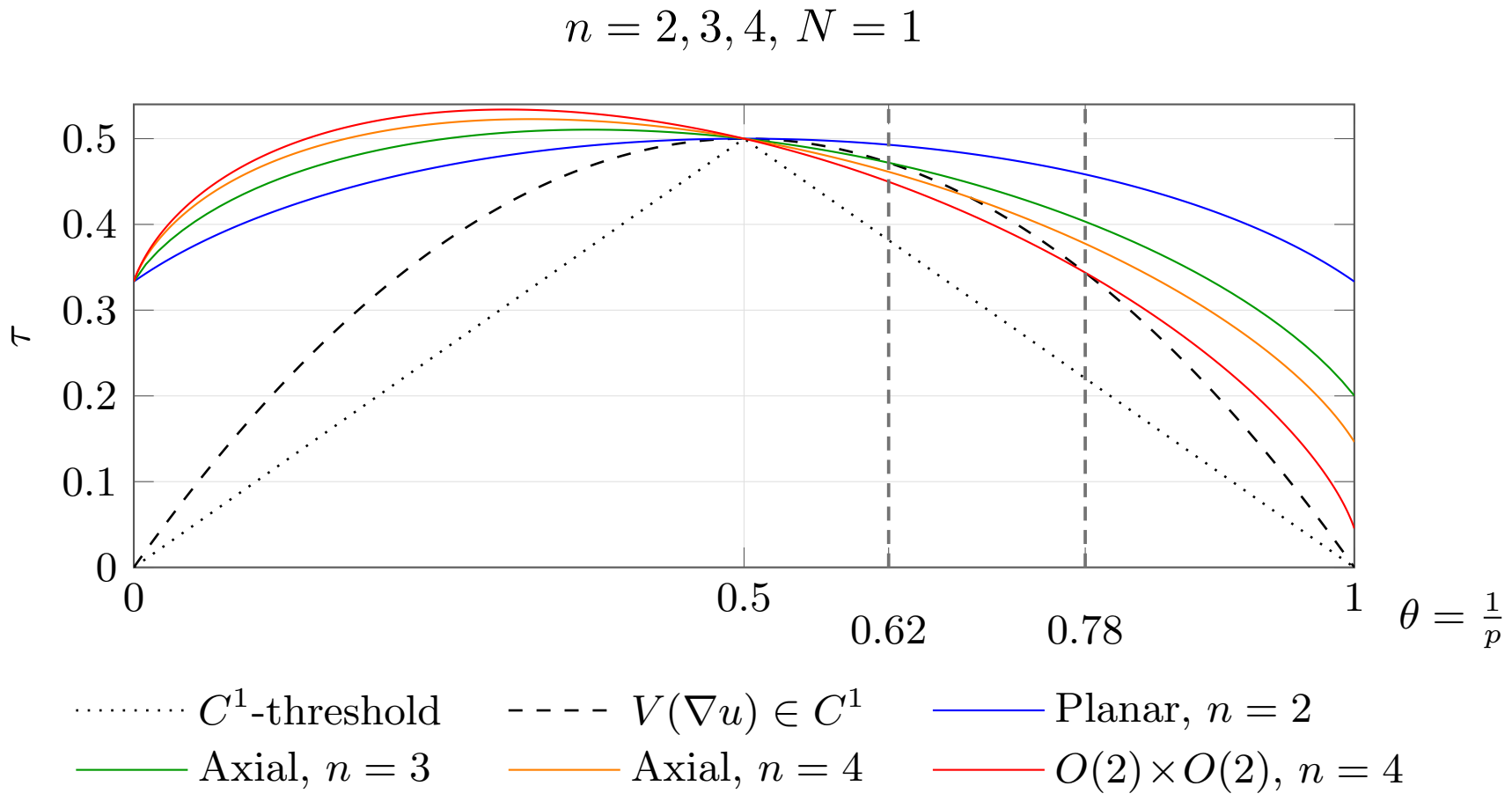

Figure~\ref{fig:3d4d} illustrates this phenomenon through numerically computed critical-point decay exponents of homogeneous scalar $p$-harmonic functions, which suggest upper bounds for $\tau(n,1;\theta)$; the curves computed by shooting are numerical evidence, not certified bounds. For $n=3,4$, the axial families continue the harmonic polynomials $x_n^2-\frac{1}{n-1}\sum_{j=1}^{n-1}x_j^2$ from $p=2$. In dimension four, we also consider the $O(2)\times O(2)$-invariant family continuing $(x_1^2+x_2^2)-(x_3^2+x_4^2)$. The homogeneity exponents are computed by numerical shooting for the corresponding angular ordinary differential equations with the prescribed symmetries. The computations indicate failure of $V(\nabla u)\in C^1$ for $p_{*,3}<p<2$ in dimension three and $p_{*,4}<p<2$ in dimension four, where $p_{*,3}\approx1.61695$ and $p_{*,4}\approx1.28282$; the latter range is obtained from the $O(2)\times O(2)$-invariant family.

In the plane, i.e. $n=2$ and $N\geq2$, the explicit examples from~\cite{BalciBehnDieningStorn2026} remain above the threshold~\eqref{eq:V-in-C1} for $p\neq2$; at $p=2$ they meet it.  The planar examples motivate the following conjecture, which goes beyond the gradient/stress threshold considered in the present article.
\begin{conjecture}[Planar $V(\nabla u) \in C^1$-conjecture]
  \label{con:planar-V-C1}
  Let $n=2$ and $N\geq 1$. Every $p$-harmonic map $u : \Omega \to \RRN$ satisfies $V(\nabla u) \in C^1(\Omega)$ for $p \in (1,\infty)$.
\end{conjecture}
The case $n=2$ and $N=1$ follows from the planar scalar theory. Thus, the case $N\geq 2$ is the interesting one.

The example curves in Figures~\ref{fig:BBDS26} and~\ref{fig:3d4d} motivate two further questions. First, does $\lim_{\theta\downarrow0}\tau(n,1;\theta)=\frac13$ hold for every $n\geq2$? For the limiting infinity-Laplace equation, the recent preprint~\cite{OpenAI2026infty} establishes uniform $C^{1,\alpha_n}$ estimates with some $\alpha_n>0$ in every dimension $n\geq3$, which, together with the planar theory, gives a positive gradient H\"older exponent for the limiting equation in every dimension. This does not by itself establish the positivity or existence of the limit of the finite-$p$ exponents as $\theta\downarrow0$. The finite-$p$ estimates of Ma, Wang, and Zhu~\cite[Corollary~8.2]{MaWangZhu2026} give $\lim_{\theta\downarrow0}\tau(n,1;\theta)/\theta=\infty$ for $n\geq3$, but this likewise does not establish a positive lower bound for $\liminf_{\theta\downarrow0}\tau(n,1;\theta)$.

Second, is $\theta\mapsto\tau(n,N;\theta)$ concave on $(0,1)$ for every $n\geq2$ and $N\geq1$? Since $\tau(n,N;\frac12)=\frac12$ and $\tau(n,N;\theta)>0$, concavity would imply $\tau(n,N;\theta)\geq\min\{\theta,1-\theta\}$, the non-strict $C^1$-threshold inequality. Additional information is needed to obtain the endpoint regularity when equality holds.

\subsection{Regularity of solutions of the \texorpdfstring{$p$}{p}-Poisson problem}

Let us now turn to the regularity of solutions~$w$ of the $p$-Poisson problem~\eqref{eq:Poisson} for $N\geq1$. The right-hand side may also be given in the form $f=\divergence F$. Many regularity estimates for $\nabla w$ or $A(\nabla w)$ in terms of~$f$ or~$F$ are obtained by comparing~$w$ locally with a $p$-harmonic map having the same boundary values. Such comparison arguments transfer quantitative regularity estimates for $p$-harmonic maps to solutions of the inhomogeneous problem. Quantitative estimates for $p$-harmonic maps therefore play a central role in this theory.

An important example is the $C^{p'}$-conjecture, which appears under this name in the work of Ara\'ujo, Teixeira, and Urbano~\cite{AraujoTeixeiraUrbano2017,AraujoTeixeiraUrbano2018}. We extend its formulation to the vectorial case.
\begin{conjecture}[$C^{p'}$-conjecture]
  \label{con:pprime}
  Let $p>2$ and $N\geq1$. Let $w:\Omega\to\RRN$ be a weak solution of $-\Delta_p w=f$ with $f\in L^\infty(\Omega;\RRN)$. Then $w$ is locally of class $C^{p'}=C^{1,\frac{1}{p-1}}$.
\end{conjecture}

Earlier work of Lindgren and Lindqvist~\cite{LindgrenLindqvist2017} established the predicted planar scalar regularity up to an arbitrarily small loss in the exponent. The scalar planar conjecture was subsequently proved by Ara\'ujo, Teixeira, and Urbano~\cite{AraujoTeixeiraUrbano2017}. Guarnotta and Mosconi~\cite[Corollary~4.5]{GuarnottaMosconi2023} established $C^{2-\alpha_p}_{\loc}$-regularity for general scalar solutions with bounded right-hand side when $\abs{p-2}$ is sufficiently small, with $\alpha_p\leq C(n)\abs{p-2}$. For cylindrically symmetric scalar solutions (including radial solutions), they also obtained $C^{p'-\varepsilon}_{\loc}$-regularity for every $p>2$ and every $\varepsilon>0$, and the endpoint $C^{p'}_{\loc}$ under the additional assumption of Dini continuity of the right-hand side~\cite[Corollary~4.8]{GuarnottaMosconi2023}. More recently, Lee and Lee~\cite{LeeLee2026} proved the full scalar $C^{p'}$-conjecture for $p>2$ sufficiently close to $2$ in every spatial dimension. In the complementary regime, Ma, Wang, and Zhu~\cite[Theorem~1.2]{MaWangZhu2026} established the scalar $C^{p'}$-conjecture for $n\geq3$ and $p\geq p_0(n)$, with no explicit numerical value of the threshold $p_0(n)$ given in their preprint.
For $p>2$, Section~\ref{sec:homogeneity-transfer} shows that the stress threshold $\tau>\theta$ gives a uniform H\"older estimate for the gradients of $p$-harmonic maps with some exponent greater than $1/(p-1)$. In the scalar case, Ara\'ujo, Teixeira, and Urbano~\cite[Theorem~2]{AraujoTeixeiraUrbano2018} used this homogeneous estimate to obtain $C^{p'}_{\loc}$ regularity for the $p$-Poisson equation with bounded right-hand side. Proposition~\ref{thm:pprime-application} gives the corresponding implication for systems.

Combining this implication with the homogeneous estimates of the present article yields the following result.

\begin{theorem}[Main result for the $p$-Poisson equation]
  \label{thm:intro-pprime}
  Let $p>2$, and let $w\in W^{1,p}_{\loc}(\Omega;\RRN)$ be a weak solution of $-\Delta_p w=f$ with $f\in L^\infty_{\loc}(\Omega;\RRN)$. Then $w\in C^{1,1/(p-1)}_{\loc}(\Omega;\RRN)$, with the quantitative estimate~\eqref{eq:pprime-estimate}, in the following ranges:
  \begin{align}
    \label{eq:pprime-ranges-intro}
    \begin{aligned}
      n=2,\quad N\geq1:&\qquad 2<p\leq7,\\
      n=3,\quad N=1:&\qquad 2<p\leq\frac{23}4,\\
      n=4,\quad N=1:&\qquad 2<p\leq\frac{12}5.
    \end{aligned}
  \end{align}
  The constant in~\eqref{eq:pprime-estimate} depends only on $n,N,p$.
\end{theorem}

For the proof see Theorems~\ref{cor:n3-pprime} and~\ref{cor:planar-system-pprime}. For $(n,N)=(2,1)$ the conclusion is already known for all $p>2$ by~\cite{AraujoTeixeiraUrbano2017}. For planar systems, we apply Proposition~\ref{thm:pprime-application} to the gradient estimates for $p$-harmonic maps obtained by the weighted div--curl argument. The case $p=2$ is not included: bounded right-hand sides need not give Lipschitz continuous gradients for the linear Poisson equation.
The $C^{p'}$-conjecture is one application of homogeneous regularity estimates within a broader theory. Of particular interest are maximal regularity estimates, which match the regularity of the data with that of the stress. For divergence-form data, their schematic form is
\begin{align*}
  \norm{A(\nabla w)}_X\lesssim\norm{F}_X.
\end{align*}
Since $-A(\nabla w)$ itself represents the same forcing, this matching is understood modulo divergence-free fields. Local versions of these estimates include a lower-order term, while global versions require suitable boundary assumptions. The choice $X=L^{p'}$ gives the standard energy estimate. Estimates for $X=L^q$, $p'\leq q<\infty$, go back to Iwaniec~\cite{Iwaniec1983}; see also Caffarelli and Peral~\cite{CaffarelliPeral1998}. The corresponding $\setBMO$ estimate was established by DiBenedetto and Manfredi~\cite{DiBenedettoManfredi1993} for $p\geq2$ and by Diening, Kaplick\'y, and Schwarzacher~\cite{DieningKaplickySchwarzacher2012} for all $p>1$.

First-order estimates for the stress provide another instance of maximal regularity:
\begin{align*}
  \norm{\nabla A(\nabla w)}_2\lesssim\norm{f}_2.
\end{align*}
Cianchi and Maz'ya~\cite{CianchiMazya2018} proved such estimates in the scalar case for all $p>1$, both locally and globally under suitable boundary assumptions, including arbitrary bounded convex domains. The vectorial theory was developed in~\cite{CianchiMazya2019} and refined in~\cite{BalciCianchiDieningMazya2022}, where the admissible range is $p>2(2-\sqrt2)\approx1.171573$. Related estimates for systems involving symmetric gradients are studied in~\cite{BehnCianchiDieningPeng2026}.

A complementary theory concerns pointwise gradient estimates in terms of nonlinear Wolff potentials and linear Riesz potentials; see Duzaar and Mingione~\cite{DuzaarMingione2011}, Kuusi and Mingione~\cite{KuusiMingione2013}, and the vectorial theory in~\cite{KuusiMingione2018}. These estimates yield sharp integrability results and criteria for gradient boundedness and continuity. In particular, the nonlinear Stein theorem of Kuusi and Mingione~\cite{KuusiMingione2014} shows that $f\in L^{n,1}$ implies $\nabla w\in C^0$ for all $p>1$ and $N\geq1$. For $n\geq3$, Cianchi and Maz'ya~\cite{CianchiMazya2014} obtained global gradient boundedness under the same Lorentz condition and suitable boundary assumptions, including arbitrary bounded convex domains.

Almost first-order differentiability of the stress for integrable, and even measure-valued, data was established by Avelin, Kuusi, and Mingione~\cite{AvelinKuusiMingione2018}. In the scalar case with $p>2-1/n$, the stress of suitable solutions belongs locally to $W^{s,1}$ for every $0<s<1$. Thus the loss relative to one full derivative can be made arbitrarily small, while the strong $W^{1,1}_{\loc}$ endpoint for general integrable data fails already for the linear Poisson equation. Recently, De Filippis, Kuusi, and Mingione~\cite{DeFilippisKuusiMingione2026} established first-order differentiability estimates for the stress in the scalar case for all $p>1$: for $f\in L^q_{\loc}$ its distributional gradient belongs to $L^q_{\loc}$ when $1<q<2+\sigma_0$, where $\sigma_0>0$ depends only on $n$ and $p$. They also proved local integrability of the distributional gradient of the stress for $f\in L\log L_{\loc}$ and weak-$L^1_{\loc}$ regularity of its approximate gradient for locally finite Radon measure data, in the measure-data solution setting.

We conclude with a further application of our homogeneous estimates to fractional maximal regularity. In the scalar planar case with $p\geq2$, Balci, Diening, and Weimar~\cite{BalciDieningWeimar2020} proved that Besov and Triebel--Lizorkin regularity of $F$ transfers to $A(\nabla w)$ for every differentiability order $0<s<1$, subject to the appropriate restrictions on the integrability and fine indices. Their argument extends to higher dimensions and systems, with the admissible differentiability governed by the decay of the mean oscillations of the stress of $p$-harmonic maps.  Global fractional estimates with boundary-distance weights were subsequently obtained in~\cite{TranNguyen2022}.

Our estimates yield linear decay of these oscillations for $p\ge2$ in the ranges of Corollary~\ref{cor:connected-current-ranges}; see Proposition~\ref{prop:relative-derivative}. Consequently, the same fractional regularity transfer holds throughout these latter ranges for every $0<s<1$. See Corollary~\ref{cor:fractional-stress} and its proof. In the scalar planar case, linear oscillation decay can also be deduced from the recent uniform higher-order estimates of Manfredi, Sobral, Teixeira, and Urbano~\cite{ManfrediSobralTeixeiraUrbano2026}.
\subsection{Strategy of the proof}
\label{subsec:strategy-of-the-proof}

To establish the desired decay, we aim to derive a weighted Caccioppoli estimate in terms of the energetic gradient $V(\nabla u)$. We write $V$ for the field $x\mapsto V(\nabla u(x))$. The starting point is a polarized div--curl identity (Lemma~\ref{lem:symmetrized-polarized-div-curl}), which for two vector fields $F$ and $G$ has the form
\begin{align*}
	\nabla F:\nabla G= \divergence F\cdot\divergence G
	+\curl F\cdot\curl G -\divergence\Phi(F,G).
\end{align*}
If we formally apply this identity to the vector fields $F=\nabla u$ and $G=A(\nabla u)$, then the div and curl terms vanish and only the divergence of the Hodge flux $\Phi$ remains on the right-hand side.
The left-hand side can be expressed in terms of the energetic field $V$ by using the identity
\begin{align*}
	\nabla(\nabla u):\nabla(A(\nabla u))=\abs{\nabla V}^2-\bigl(1-\tfrac 2p\bigr)^2\abs{\nabla\abs V}^2.
\end{align*}

We use the resulting div--curl identity to derive the weighted Caccioppoli estimate
\begin{align*}
  \int_\Omega r^{2-n-2\sigma}\eta^2
    \left(\abs{\nabla V}^2+\frac{\abs V^2}{r^2}\right)\,dx
  &\le C\int_\Omega r^{2-n-2\sigma}\abs{\nabla\eta}^2\abs V^2\,dx,
\end{align*}
where $x_0\in\Omega$, $r=\abs{x-x_0}$ and $\eta\in C_c^\infty(\Omega\setminus\{x_0\})$ is a radial cutoff.

The decay rate we obtain for $V$ depends on how large we can take $\sigma>0$. In Section~\ref{subsec:geometric-elementary-absorption} we combine an estimate for the Hodge flux on spheres with the radial Hardy inequality. This elementary argument yields the thin curves in Figure~\ref{fig:main-results}. To reach larger values of $\sigma$, we use radial integration by parts, the divergence-free stress tensor and spherical harmonics to reduce the problem to a pointwise inequality. Verifying this inequality is a purely algebraic problem, which we address in Section~\ref{sec:geometric-ranges}.

To obtain decay, we take $x_0$ to be a critical point of $u$, so that $\nabla u(x_0)=0$. Since $V(\nabla u(x_0))=0$ and $V$ is H\"older continuous by classical regularity results, $\abs V^2r^{-n-2\sigma}$ is integrable near $x_0$ for small $\sigma>0$. This allows us to remove the inner cutoff and iterate the Caccioppoli estimate to increase $\sigma$ in steps. For each exponent reached in this way, a local supremum estimate gives
\begin{align*}
  \sup_{B_\rho(x_0)}\abs V=O(\rho^\sigma)\qquad\text{as }\rho\downarrow0,
\end{align*}
locally uniformly in $x_0$. In the ranges of our main results, the formulas for $\nabla u$ and $A(\nabla u)$ in the first paragraph then give superlinear decay for the gradient when $p<2$ and for the flux when $p>2$. Combining this decay at critical points with classical estimates in the noncritical regime, where $\nabla u\ne0$, yields the asserted $C^1$ regularity throughout the entire domain.
\subsection{Organization of the paper}

Section~\ref{sec:Morrey} gives a pointwise criterion for the weighted Caccioppoli estimate. We verify it for explicit ranges of $p$ and $\sigma$ in Section~\ref{sec:geometric-ranges}. In Section~\ref{sec:regularity} we derive regularity estimates for the nonlinear gradients $Z_s$, which we apply to the $p$-Poisson equation in Section~\ref{sec:applications}. The supplement contains the certificate data and numerical search programs.


\subsection{AI disclosure} We made extensive use of ChatGPT Astra 6 and 6.2 throughout this research project. The mathematical results and methods emerged from an iterative process in which the authors contributed mathematical ideas, guided the exploration of proof strategies, and substantially refined and extended the arguments. The authors have carefully verified the mathematical arguments presented in this paper and take full responsibility for its content.

On December 11, 2026, we obtained an apparently complete proof of the scalar $C^{p^\prime}$ conjecture for all $p>2$ and all $n\geq 3$ using the newly released ChatGPT Astra 6.3. We have since been contacted by colleagues who independently obtained proofs of the same conjecture using this model. Irrespective of these recent developments, we believe that the div–curl approach developed in this paper is of independent mathematical interest, in particular because of its applicability to the vectorial setting and its potential for further generalizations. Due to these rapid developments, we decided to put out this note in its current form.

\clearpage


\section{Weighted Caccioppoli estimates}
\label{sec:Morrey}

In this section we are concerned with \emph{weighted Caccioppoli estimates}, which are crucial for our quantitative regularity results. Recall that the energetic gradient of a $p$-harmonic function is given by
\[
  V=V(\nabla u)=\abs{\nabla u}^{(p-2)/2}\nabla u.
\]

\begin{definition}[Admissible exponents]
  \label{def:admissible-exponent}
  Fix $n\ge2$ and $N\ge1$. We call a pair $(p,\sigma)\in(1,\infty)\times(0,\infty)$ \emph{admissible} if there exists $C=C(n,N,p,\sigma)>0$ such that for every open set $\Omega\subset\RR^n$, every $p$-harmonic map $u\in W^{1,p}_{\loc}(\Omega;\RR^N)$, every $x_0\in\Omega$, and every radial $\eta\in C_c^\infty(\Omega\setminus\{x_0\})$ we have
  \begin{align}
    \label{eq:admissible-weighted-cacc}
    \int_\Omega \zeta_\sigma\eta^2\left(\abs{\nabla V}^2+\frac{\abs V^2}{\abs{x-x_0}^2}\right)\,dx
    &\le C\int_\Omega \zeta_\sigma\abs{\nabla\eta}^2\abs V^2\,dx,
  \end{align}
  where $V=V(\nabla u)$ and $\zeta_\sigma(x)=\abs{x-x_0}^{2-n-2\sigma}$. Recall that $V\in W^{1,2}_{\loc}$ by~\cite{DieningStroffoliniVerde2009}.
\end{definition}

The goal of this section is to reduce the proof of admissibility for a given pair $(p,\sigma)$ to a pointwise differential estimate. Determining for which pairs this estimate holds is an algebraic question that we address in Section~\ref{sec:geometric-ranges}.

\subsection{The polarized div-curl identity}
\label{subsec:polarized-div-curl}

For a harmonic function $u$, the gradient is both curl-free and divergence-free. Because of this, the classical div-curl identity
\[
  \abs{\nabla F}^2=\abs{\divergence F}^2+\abs{\curl F}^2
    -\divergence\bigl(F\,\divergence F-(F\cdot\nabla)F\bigr)
\]
gives a Caccioppoli estimate for $F=\nabla u$ after localization. For a $p$-harmonic map these two properties belong to different fields: $\nabla u$ is curl-free, while $A(\nabla u)$ is divergence-free. This motivates using a polarized version of the div-curl identity.

For a matrix field $F\colon\Omega\to\RRnN$, we write $F^\alpha\colon\Omega\to\RR^n$ for its $\alpha$-th column and set
\begin{align*}
  \divergence F^\alpha&\coloneqq\sum_{i=1}^n\partial_iF_i^\alpha,
  \qquad
  \curl_{ij}F^\alpha\coloneqq\partial_iF_j^\alpha-\partial_jF_i^\alpha
  \quad(i<j).
\end{align*}
The products involving the divergence and curl of matrix fields are understood as sums over their columns. In particular,
\begin{align*}
  \curl F\cdot\curl G
  &\coloneqq\sum_{\alpha=1}^N\sum_{i<j}
    \curl_{ij}F^\alpha\,\curl_{ij}G^\alpha.
\end{align*}

\begin{lemma}[Symmetrized polarized div-curl identity]
  \label{lem:symmetrized-polarized-div-curl}
  Let $F,G\in W^{1,2}_{\loc}(\Omega;\RRnN)$. Then, in the sense of distributions,
  \begin{equation}
    \label{eq:symmetrized-polarized-div-curl}
    \nabla F:\nabla G=\divergence F\cdot\divergence G
      +\curl F\cdot\curl G-\divergence\Phi(F,G),
  \end{equation}
  where the \emph{symmetrized Hodge flux} is given by
  \begin{align}
    \label{eq:symmetrized-hodge-flux}
    \Phi(F,G)
    &\coloneqq\frac12\sum_{\alpha=1}^N
    \Big(
      F^\alpha\divergence G^\alpha
      +G^\alpha\divergence F^\alpha
      -(F^\alpha\cdot\nabla)G^\alpha
      -(G^\alpha\cdot\nabla)F^\alpha
    \Big).
  \end{align}
  We have $\Phi(F,G)\in L^1_{\loc}(\Omega;\RR^n)$ and $\Phi(F,G)=\Phi(G,F)$.
\end{lemma}

\begin{proof}
  We first consider smooth fields. For each pair of columns $F^\alpha,G^\alpha$, the product rule gives
  \begin{align*}
    \divergence\bigl(
      F^\alpha\divergence G^\alpha
      -(F^\alpha\cdot\nabla)G^\alpha
    \bigr)
    &=\divergence F^\alpha\,\divergence G^\alpha
      -\sum_{i,j=1}^n\partial_iF_j^\alpha\,\partial_jG_i^\alpha.
  \end{align*}
  Moreover,
  \begin{align*}
    \sum_{i,j=1}^n\partial_iF_j^\alpha\,\partial_jG_i^\alpha
    &=\nabla F^\alpha:\nabla G^\alpha
      -\curl F^\alpha\cdot\curl G^\alpha.
  \end{align*}
  The right-hand side is symmetric in $F^\alpha$ and $G^\alpha$. Taking the average of the identity with its counterpart with $F^\alpha$ and $G^\alpha$ interchanged, and summing over $\alpha$, proves \eqref{eq:symmetrized-polarized-div-curl} for smooth fields.

  For general $F,G\in W^{1,2}_{\loc}$, approximate them locally by smooth fields in $W^{1,2}$. The corresponding vector fields converge in $L^1_{\loc}$ by H\"older's inequality, and all products of first derivatives in \eqref{eq:symmetrized-polarized-div-curl} converge in $L^1_{\loc}$. This proves the distributional identity.
\end{proof}

For parallel fields, the expression for $\Phi(F,G)$ simplifies as follows.

\begin{lemma}[Parallel fields]
  \label{lem:parallel-hodge-flux}
  Let $H\in W^{1,2}_{\loc}(\Omega;\RRnN)$ and $a,b\in W^{1,\infty}_{\loc}(\Omega)$. Then
  \begin{align}
    \label{eq:parallel-hodge-flux}
    \Phi(aH,bH)=ab\,\Phi(H,H)
  \end{align}
  almost everywhere in $\Omega$.
\end{lemma}

\begin{proof}
  It suffices to consider one column $H^\alpha$. By the product rule,
  \begin{align*}
    aH^\alpha\divergence(bH^\alpha)
     -(aH^\alpha\cdot\nabla)(bH^\alpha)
    =ab\bigl(
      H^\alpha\divergence H^\alpha
      -(H^\alpha\cdot\nabla)H^\alpha
    \bigr).
  \end{align*}
  Indeed, the terms containing $\nabla b$ cancel. Interchanging $a$ and $b$ gives the same expression. Taking the average and summing over $\alpha$ proves the claim.
\end{proof}

\subsubsection*{\textbf{A div--curl identity for the energetic gradient}}

For a $p$-harmonic map $u$, our aim is to apply the polarized div--curl identity~\eqref{eq:symmetrized-polarized-div-curl} with $F=A(\nabla u)$ and $G=\nabla u$. Since $F$ is divergence-free and $G$ is curl-free, the first two terms on the right-hand side vanish. On $\{\nabla u\ne0\}$ the left-hand side becomes
\begin{align}
  \label{eq:polarized-energy-limit}
  \nabla(A(\nabla u)):\nabla(\nabla u)=\abs{\nabla V}^2-\bigl(1-\tfrac{2}{p}\bigr)^2\abs{\nabla\abs V}^2,
\end{align}
where $V=V(\nabla u)$. The identity~\eqref{eq:polarized-energy-limit} follows from the chain rule. In fact, the entire polarized div--curl identity with $F=A(\nabla u)$ and $G=\nabla u$ can be expressed elegantly in terms of $V$:

\begin{lemma}
  \label{lem:polarized-localization}
  For a $p$-harmonic map we have
  \begin{align}
    \label{eq:polarized-unlocalized-bochner}
    \abs{\nabla V}^2-\bigl(1-\tfrac{2}{p}\bigr)^2\abs{\nabla\abs V}^2&=-\divergence\Phi(V,V),
  \end{align}
  in the sense of distributions.
\end{lemma}

\begin{proof}
  On $\{V\ne0\}$, the stress $A(\nabla u)$ and the gradient $\nabla u$ are smooth. Since $\divergence A(\nabla u)=0$ and $\curl\nabla u=0$, \eqref{eq:symmetrized-polarized-div-curl} gives
  \begin{align*}
    \nabla(A(\nabla u)):\nabla(\nabla u)&=-\divergence\Phi(A(\nabla u),\nabla u).
  \end{align*}
  To express both sides in terms of $V$, we use
  \begin{align}
    \label{eq:polarized-constitutive-pair}
    \nabla u=\abs V^{\tfrac{2}{p}-1}V,\qquad A(\nabla u)=\abs V^{1-\tfrac{2}{p}}V.
  \end{align}
  Differentiating these formulas gives~\eqref{eq:polarized-energy-limit}. The two scalar factors in~\eqref{eq:polarized-constitutive-pair} have product one, so~\eqref{eq:parallel-hodge-flux} gives $\Phi(A(\nabla u),\nabla u)=\Phi(V,V)$. This proves~\eqref{eq:polarized-unlocalized-bochner} on $\{V\ne0\}$.

  To extend the identity across $\{V=0\}$, we recall from~\cite[Corollary~3.7 and Theorem~1.1]{DieningStroffoliniVerde2009} that
  \begin{align*}
    V\in W^{1,2}_{\loc}(\Omega;\RRnN)\cap C^{0,\varepsilon_0}_{\loc}(\Omega;\RRnN)
  \end{align*}
  for some $\varepsilon_0>0$. By~\eqref{eq:symmetrized-polarized-div-curl} applied to $F=G=V$, the distribution $\divergence\Phi(V,V)$ is represented by an $L^1_{\loc}(\Omega)$ function that is quadratic in $\nabla V$. Since $\nabla V=0$ almost everywhere on $\{V=0\}$, both sides of~\eqref{eq:polarized-unlocalized-bochner} vanish almost everywhere on this set.
\end{proof}

Recall that the weight centered at $x_0$ is $\zeta_\sigma(x)=\abs{x-x_0}^{2-n-2\sigma}$. For any radial cutoff $\eta\in C_c^\infty(\Omega\setminus\{x_0\})$, testing~\eqref{eq:polarized-unlocalized-bochner} with $\zeta_\sigma\eta^2$ gives
\begin{align}
  \label{eq:polarized-localized-identity}
  \int_\Omega \zeta_\sigma\eta^2\Bigl(\abs{\nabla V}^2-\bigl(1-\tfrac{2}{p}\bigr)^2\abs{\nabla\abs V}^2\Bigr)\,dx
  &=\int_\Omega\eta^2\nabla \zeta_\sigma\cdot\Phi(V,V)\,dx\notag\\
  &\quad+2\int_\Omega \zeta_\sigma\eta\nabla\eta\cdot\Phi(V,V)\,dx.
\end{align}
Since $\abs{\Phi(V,V)}\lesssim\abs V\abs{\nabla V}$, Young's inequality controls the cutoff error in the last integral. The first integral contains the derivative of the singular weight $\zeta_\sigma$, which cannot be made small by a choice of cutoff. Controlling this term is the main task below.

\subsubsection*{\textbf{Radial decomposition of the Hodge flux}}

Notice that only the radial component of the Hodge flux $\Phi(V,V)$ appears in~\eqref{eq:polarized-localized-identity}, so we now compute it. Fix $x_0\in\Omega$ and, for the calculations below, abbreviate $r=\abs{x-x_0}$. We write $\omega=(x-x_0)/r$ and $\Pi_T=I-\omega\otimes\omega$. For a matrix field $W\colon\Omega\to\RRnN$ we define its radial and tangential components by
\begin{align*}
  W_r\coloneqq W^\mathsf T\omega,\qquad W_T\coloneqq\Pi_TW,\qquad W=\omega\otimes W_r+W_T.
\end{align*}
Thus $W_r$ is $\RR^N$-valued and the columns of $W_T$ are tangent to the sphere. For the radial component of the Hodge flux we write
\begin{align*}
  \Phi_r(W)\coloneqq\omega\cdot\Phi(W,W).
\end{align*}
On the unit sphere, we denote the gradient of scalar functions by $\nabla_T$ and the covariant derivative of tangent vector fields by $D_T$. For a tangent vector field $X$ and a tangent vector $\xi$, we have
\[
  D_\xi X=\Pi_T\partial_\xi X,
\]
where $\partial_\xi X$ is computed componentwise in $\RR^n$. Similarly, $\divergence_T$ and $\curl_T$ denote the intrinsic divergence and curl. None of these operators contains the factor $1/r$.

\begin{lemma}[Radial component of the Hodge flux]
  \label{lem:geometric-radial-flux}
  For every $W\in W^{1,2}_{\loc}(\Omega;\RRnN)$, the symmetrized Hodge flux $\Phi(W,W)$ defined in~\eqref{eq:symmetrized-hodge-flux} satisfies, almost everywhere away from $x_0$,
  \begin{align}
    \label{eq:geometric-radial-flux}
    r\Phi_r(W)
    &=(n-1)\abs{W_r}^2+\abs{W_T}^2+W_r\cdot\divergence_TW_T-\nabla_TW_r:W_T.
  \end{align}
\end{lemma}

\begin{proof}
  It suffices to consider one column of a smooth field and then use approximation. Write $W^\alpha=W_r^\alpha\omega+W_T^\alpha$. The radial--tangential product rules give
  \begin{align*}
    \divergence W^\alpha
    &=\partial_r W_r^\alpha+\frac{n-1}{r}W_r^\alpha+\frac1r\divergence_TW_T^\alpha,\\
    \omega\cdot\bigl((W^\alpha\cdot\nabla)W^\alpha\bigr)
    &=W_r^\alpha\partial_r W_r^\alpha+\frac1r\nabla_TW_r^\alpha\cdot W_T^\alpha-\frac1r\abs{W_T^\alpha}^2.
  \end{align*}
  Since $\Phi(W,W)=\sum_\alpha\bigl(W^\alpha\divergence W^\alpha-(W^\alpha\cdot\nabla)W^\alpha\bigr)$, subtracting these two expressions and summing over $\alpha$ proves~\eqref{eq:geometric-radial-flux}. The identity extends to $W^{1,2}_{\loc}$ because all terms are in $L^1_{\loc}$ on annuli and smooth approximation preserves their limits.
\end{proof}

In particular, $r\Phi_r(V)$ depends only on the restrictions of $V_r,V_T$ and their first tangential derivatives to a sphere. For fields $W$ given only on the unit sphere, we define $\Phi_r(W)$ by the right-hand side of~\eqref{eq:geometric-radial-flux} with $r=1$. Thus, if $W(\omega)=V(x_0+r\omega)$ for a fixed radius $r>0$, then $\Phi_r(W)(\omega)=r\Phi_r(V)(x_0+r\omega)$.

We put the weight into the integration measure, writing $d\mu_\sigma\coloneqq r^{-n-2\sigma}\,dx=r^{-1-2\sigma}\,dr\,d\omega$ with the center $x_0$ suppressed. We define the polarized energy and the target energy, respectively, by
\begin{gather}
  \boxed{\mathcal E_p(V)\coloneqq r^2\Bigl(\abs{\nabla V}^2-\bigl(1-\tfrac{2}{p}\bigr)^2\abs{\nabla\abs V}^2\Bigr)}
  \label{eq:polarized-energy-density}\\
  \boxed{\mathcal N(V)\coloneqq\abs V^2+r^2\abs{\nabla V}^2}.
  \label{eq:target-energy-density}
\end{gather}
Recall that our aim is to control $\int\eta^2\mathcal N(V)\,d\mu_\sigma$, the left-hand side of~\eqref{eq:admissible-weighted-cacc}. Rewriting~\eqref{eq:polarized-localized-identity} in radial coordinates and applying Young's inequality to the cutoff term, we obtain for every $\delta>0$
\begin{equation}
  \label{eq:geometric-radial-flux-integral}
  \begin{aligned}
    &\int\eta^2\bigl(\mathcal E_p(V)+(n-2+2\sigma)r\Phi_r(V)\bigr)\,d\mu_\sigma\\
    &\quad=2\int\eta r^2\partial_r\eta\,\Phi_r(V)\,d\mu_\sigma\\
    &\quad\le\delta\int\eta^2r^2\abs{\nabla V}^2\,d\mu_\sigma
      +C_\delta\int r^2\abs{\nabla\eta}^2\abs V^2\,d\mu_\sigma.
  \end{aligned}
\end{equation}

Both terms in the last line of~\eqref{eq:geometric-radial-flux-integral} are favorable. The first can be absorbed into the left-hand side of~\eqref{eq:admissible-weighted-cacc}, while the second is precisely the right-hand side, up to a multiplicative constant. Thus, to prove that $(p,\sigma)$ is admissible, it suffices to bound the left-hand side of~\eqref{eq:geometric-radial-flux-integral} from below by a positive multiple of $\int\eta^2\mathcal N(V)\,d\mu_\sigma$.
In the next section we will show how to obtain a lower bound by combining a simple pointwise estimate for $\mathcal E_p(V)$ with a spherical estimate for $\Phi_r(V)$. This already gives the admissibility of some pairs $(p,\sigma)$. In the following section we will show how to reach a larger range of pairs by estimating the two terms together.

\subsection{An elementary absorption argument}
\label{subsec:geometric-elementary-absorption}

In this section we present a first approach to proving the weighted Caccioppoli estimate~\eqref{eq:admissible-weighted-cacc}. This yields an initial range of admissible weights. For $p>2$, these weights fall short of the threshold needed for our application to the $C^{p'}$-conjecture. In Section~\ref{subsec:geometric-refined-absorption} we refine the absorption argument to reach larger weights.

The main statement of this section is the following lemma.

\begin{lemma}[An initial interval of admissible weights]
  \label{lem:geometric-hodge-seed}
  Let $n\ge2$, $N\ge1$, $1<p<\infty$ and $0<\sigma<1$. Set
  \begin{equation}
    \label{eq:geometric-seed-constants}
    K_{n,N}(p)\coloneqq
    \begin{cases}
      \displaystyle\frac{(p-2)^2}{p^2+4\min\{1,(p-1)^2/(n-1)\}},&N=1,\\[3pt]
      \bigl(1-\tfrac{2}{p}\bigr)^2,&N>1.
    \end{cases}
  \end{equation}
  If
  \begin{equation}
    \label{eq:geometric-elementary-absorption}
    K_{n,N}(p)<\frac{(1-\sigma)^2}{n-1+\sigma^2},
  \end{equation}
  then $(p,\sigma)$ is admissible.
\end{lemma}

In view of the weighted identity~\eqref{eq:geometric-radial-flux-integral}, it would be sufficient to establish the pointwise estimate
\begin{align*}
  \mathcal E_p(V)+(n-2+2\sigma)r\Phi_r(V)&\ge\kappa\mathcal N(V),\qquad \kappa>0.
\end{align*}
This estimate fails even for a nonconstant affine map. Indeed, both terms on the left vanish, whereas $\mathcal N(V)=\abs V^2>0$. Thus we need to exploit information that is available only after integration.

\paragraph{\textbf{Pointwise energy.}}
By~\eqref{eq:polarized-energy-density}, every $p$-harmonic map satisfies
\[
  \mathcal E_p(V)\ge \Bigl(1-\bigl(1-\tfrac{2}{p}\bigr)^2\Bigr)r^2\abs{\nabla V}^2.
\]
In the scalar case the equation yields a stronger constant. At a noncritical point choose an orthonormal basis with first vector $\nabla u/\abs{\nabla u}$ and write the Hessian in block form
\begin{align*}
  H=\nabla^2u&=\begin{pmatrix}a&b^\mathsf T\\ b&C\end{pmatrix}.
\end{align*}
The blocks refer to the gradient direction and its orthogonal complement, not to the radial--tangential decomposition of the sphere. In this basis, the $p$-Laplace equation gives $\trace C=-(p-1)a$. Writing $C^\circ$ for its trace-free part, differentiation of $V$ gives
\begin{align*}
  \abs{\nabla V}^2&=\abs{\nabla u}^{p-2}\Bigl[\Bigl(\frac{p^2}{4}+\frac{(p-1)^2}{n-1}\Bigr)a^2+\Bigl(\frac{p^2}{4}+1\Bigr)\abs b^2+\abs{C^\circ}^2\Bigr],\\
  \abs{\nabla\abs V}^2&=\abs{\nabla u}^{p-2}\frac{p^2}{4}(a^2+\abs b^2).
\end{align*}
Taking the maximum of the two ratios corresponding to $a$ and $b$ gives the scalar constant $K_{n,1}(p)$ in~\eqref{eq:geometric-seed-constants}, which is sharp on the scalar Hessian constraint. Combining this with the bound for systems gives
\begin{equation}
  \label{eq:geometric-pointwise-energy-bound}
  \mathcal E_p(V)\ge \bigl(1-K_{n,N}(p)\bigr)r^2\abs{\nabla V}^2
\end{equation}
on $\{V\ne0\}$. Since $\nabla V=0$ almost everywhere on $\{V=0\}$, the bound holds almost everywhere in $\Omega$.

\paragraph{\textbf{Integrated Hodge flux.}}
We seek a lower bound for $\int r\Phi_r(W)\,d\mu_\sigma$. We first estimate the flux on the unit sphere. After integration in the radius, the radial Hardy inequality will control the mass term in this estimate.

Let $W\in W^{1,2}(\Sphere;\RRnN)$. By~\eqref{eq:geometric-radial-flux}, $\Phi_r(W)$ depends only on $W$ and its tangential derivatives on the sphere. This leaves us free to choose a convenient extension to the unit ball when applying the divergence theorem. To make the Dirichlet energy easy to compute, we keep the Cartesian mean $\mean{W}_{\Sphere}\coloneqq\fint_{\Sphere}W\,d\omega$ fixed and extend the oscillation linearly in the radius, setting
\[
  \widetilde W(s\omega)=\mean{W}_{\Sphere}+s\bigl(W(\omega)-\mean{W}_{\Sphere}\bigr),
  \qquad 0<s<1.
\]
For this extension we have
\[
  \abs{\nabla\widetilde W(s\omega)}^2
  =\abs{W(\omega)-\mean{W}_{\Sphere}}^2+\abs{D_T^{\mathrm{amb}}W(\omega)}^2,
\]
where $D_T^{\mathrm{amb}}$ denotes differentiation of the Cartesian components on the unit sphere. The div--curl identity on $B_1$ and the divergence theorem give
\begin{align*}
  \int_{\Sphere}\Phi_r(W)\,d\omega
  &=\int_{B_1}\bigl(\abs{\divergence\widetilde W}^2+\abs{\curl\widetilde W}^2-\abs{\nabla\widetilde W}^2\bigr)\,dx\\
  &\ge-\frac1n\int_{\Sphere}\bigl(\abs{W-\mean{W}_{\Sphere}}^2+\abs{D_T^{\mathrm{amb}}W}^2\bigr)\,d\omega.
\end{align*}
For smooth $W$, one may integrate first on a punctured ball and let its inner radius tend to zero; the inner boundary term tends to zero. The result extends to $W^{1,2}$ data by approximation. By the sharp spherical Poincar\'e inequality, $(n-1)\int_{\Sphere}\abs{W-\mean{W}_{\Sphere}}^2\,d\omega\le\int_{\Sphere}\abs{D_T^{\mathrm{amb}}W}^2\,d\omega$. Therefore, for $0<\sigma\le1$,
\begin{align}
  \label{eq:geometric-elementary-spherical-flux}
  \int_{\Sphere}\Phi_r(W)\,d\omega
  &\ge-\frac{1}{n-1+\sigma^2}\int_{\Sphere}\bigl(\abs{D_T^{\mathrm{amb}}W}^2+\sigma^2\abs W^2\bigr)\,d\omega.
\end{align}
Indeed, after multiplication by $n-1+\sigma^2$, both sides of~\eqref{eq:geometric-elementary-spherical-flux} are affine in $\sigma^2$, so it suffices to check the two endpoints. For $\sigma=0$, the estimate follows from the spherical Poincar\'e inequality above. For $\sigma=1$, it follows from $\int_{\Sphere}\abs{W-\mean{W}_{\Sphere}}^2\,d\omega\le\int_{\Sphere}\abs W^2\,d\omega$. The bound~\eqref{eq:geometric-elementary-spherical-flux} is sharp, as seen by $W(\omega)=M\omega$ for a symmetric trace-free matrix $M$ in one column and zero in the others.

Now let $W\in W^{1,2}(\RR^n;\RRnN)$ have compact support away from $x_0$. For almost every $r>0$, apply~\eqref{eq:geometric-elementary-spherical-flux} to the field $\omega\mapsto W(x_0+r\omega)$ on the unit sphere. By~\eqref{eq:geometric-radial-flux}, its radial flux at $\omega$ is $r\Phi_r(W)(x_0+r\omega)$. We integrate against $r^{-1-2\sigma}\,dr$ and control the resulting mass term by the radial Hardy inequality
\begin{align}
  \label{eq:geometric-elementary-hardy}
  \sigma^2\int\abs W^2\,d\mu_\sigma\le\int\abs{r\partial_rW}^2\,d\mu_\sigma.
\end{align}
This inequality follows by expanding the nonnegative integral of $\abs{r\partial_rW-\sigma W}^2$ and integrating its mixed term by parts. The squared angular derivative in~\eqref{eq:geometric-elementary-spherical-flux} and the radial term $\abs{r\partial_rW}^2$ in~\eqref{eq:geometric-elementary-hardy} sum to $r^2\abs{\nabla W}^2$. We obtain
\begin{align}
  \label{eq:geometric-elementary-integrated-flux}
  \int r\Phi_r(W)\,d\mu_\sigma
  &\ge-\frac{1}{n-1+\sigma^2}\int r^2\abs{\nabla W}^2\,d\mu_\sigma.
\end{align}
Unlike the estimate of the polarized energy, this is an integrated estimate, valid for arbitrary fields.

\pagebreak[3]
We now combine the lower bounds in~\eqref{eq:geometric-pointwise-energy-bound} and~\eqref{eq:geometric-elementary-integrated-flux}.

\begin{proof}[Proof of Lemma~\ref{lem:geometric-hodge-seed}]
  Take a radial cutoff $\eta$ as in Definition~\ref{def:admissible-exponent} and let $W=\eta V$. By~\eqref{eq:parallel-hodge-flux}, $\Phi_r(\eta V)=\eta^2\Phi_r(V)$. Young's inequality gives, for every $\delta>0$,
  \[
    \abs{\nabla(\eta V)}^2
    \le (1+\delta)\eta^2\abs{\nabla V}^2+C_\delta\abs{\nabla\eta}^2\abs V^2.
  \]
  We apply~\eqref{eq:geometric-elementary-integrated-flux} to $W$ and use the pointwise bound~\eqref{eq:geometric-pointwise-energy-bound} for $\mathcal E_p(V)$ in the weighted identity~\eqref{eq:geometric-radial-flux-integral}. Writing $K=K_{n,N}(p)$ and relabeling the small parameter $\delta$, we obtain from the preceding estimate
  \begin{align*}
    &\left(1-K-\frac{n-2+2\sigma}{n-1+\sigma^2}-\delta\right)
      \int\eta^2r^2\abs{\nabla V}^2\,d\mu_\sigma\\
    &\qquad\le C_\delta\int r^2\abs{\nabla\eta}^2\abs V^2\,d\mu_\sigma.
  \end{align*}
  By~\eqref{eq:geometric-elementary-absorption}, we have
  \[
    1-K-\frac{n-2+2\sigma}{n-1+\sigma^2}
    =\frac{(1-\sigma)^2}{n-1+\sigma^2}-K>0.
  \]
  Choosing $\delta>0$ sufficiently small therefore yields the desired estimate for the derivative term. Finally,~\eqref{eq:geometric-elementary-hardy} for $W=\eta V$ controls the mass term $\int\eta^2\abs V^2\,d\mu_\sigma$ by the derivative integral and the cutoff error. This proves admissibility.
\end{proof}

\begin{figure}[htbp]
  \centering
  \begin{tikzpicture}
    \begin{axis}[
      tau/axis,width=.84\linewidth,height=.48\linewidth,
      legend columns=2,legend style={at={(.5,-.25)},anchor=north,font=\small,draw=none,fill=none},
      declare function={
        Kscalar(\th,\nn)=(1-2*\th)^2/(1+4*min(\th^2,(1-\th)^2/(\nn-1)));
        Kuniv(\th)=(1-2*\th)^2;
        sigel(\kk,\nn)=max(0,(1-(\nn-1)*\kk)/(1+sqrt(max(0,\kk*(\nn-(\nn-1)*\kk)))));
        tauel(\th,\kk,\nn)=2*\th*(1-\th)*sigel(\kk,\nn);
      },
    ]
      \addplot[tau/C1,domain=0:1,samples=201]{min(x,1-x)};
      \addlegendentry{$C^1$ threshold}
      \addplot[tau/V,domain=0:1,samples=201]{2*x*(1-x)};
      \addlegendentry{$V\in C^1$ threshold}
      \addplot[tau/dc,domain=0:1,samples=401]{tauel(x,Kscalar(x,2),2)};
      \addlegendentry{$(2,1)$}
      \addplot[TauOrange,line width=1pt,domain=0:1,samples=401]{tauel(x,Kscalar(x,3),3)};
      \addlegendentry{$(3,1)$}
      \addplot[TauGreen,line width=1pt,domain=0:1,samples=401]{tauel(x,Kscalar(x,4),4)};
      \addlegendentry{$(4,1)$}
      \addplot[TauRed,line width=.9pt,densely dashed,domain=0:1,samples=401]{tauel(x,Kuniv(x),2)};
      \addlegendentry{$(2,2)$ (universal constant)}
    \end{axis}
  \end{tikzpicture}
  \caption{Lower bounds $\tau_{\rm elem}$ obtained from the elementary absorption argument, without corrections to the radial Hodge flux. The curves are given by~\eqref{eq:geometric-elementary-weight}--\eqref{eq:geometric-elementary-tau}. Zero denotes the absence of a positive weight from this argument, not the absence of regularity. At $\theta=0,1$ the profiles are understood by continuity.}
  \label{fig:geometric-elementary-tau}
\end{figure}
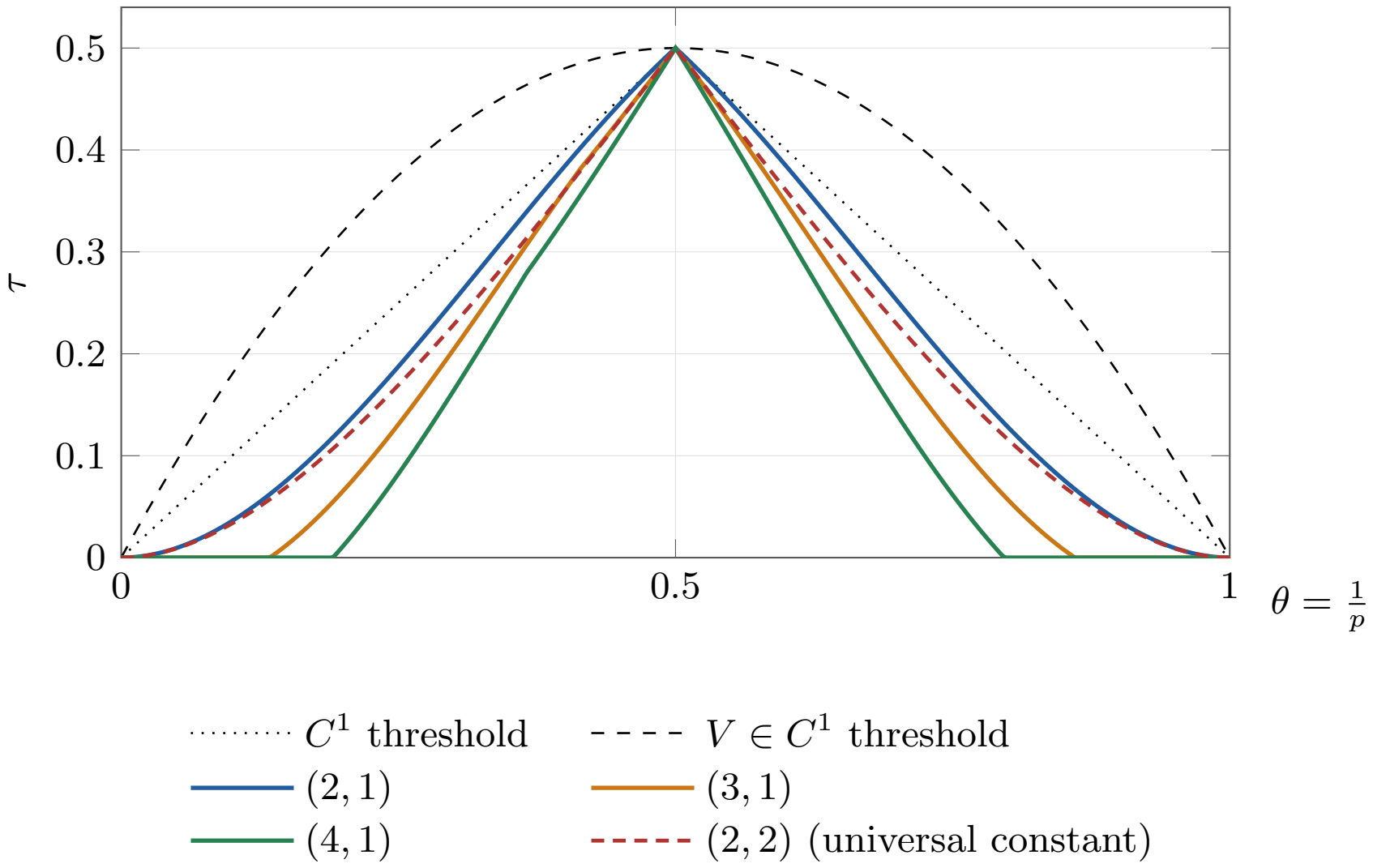

\paragraph{\textbf{Quantitative profile.}}
For $K=K_{n,N}(p)<1/(n-1)$ and $0<\sigma<1$, condition~\eqref{eq:geometric-elementary-absorption} is equivalent to
\begin{align}
  \label{eq:geometric-elementary-weight}
  \sigma<\sigma_{\rm elem}&\coloneqq\frac{1-(n-1)K}{1+\sqrt{K(n-(n-1)K)}}.
\end{align}
For $K\ge1/(n-1)$ we set $\sigma_{\rm elem}=0$. This gives a connected interval of admissible positive weights whenever $\sigma_{\rm elem}>0$. We now return to the notation $\theta=\tfrac{1}{p}$. By the critical-point continuation argument of the subsequent sections, the corresponding lower bound for $\tau(n,N;\theta)$ is
\begin{align}
  \label{eq:geometric-elementary-tau}
  \tau_{\rm elem}(n,N;\theta)\coloneqq2\theta(1-\theta)\sigma_{\rm elem}.
\end{align}
The profiles are shown in Figure~\ref{fig:geometric-elementary-tau}. At $p=2$ this simple argument reaches every weight below one, the optimal critical-point weight. For $p\ne2$ this criterion does not reach the $C^1$ threshold $\sigma=p/(2\max\{1,p-1\})$, even with the scalar constant: at this weight the right-hand side of~\eqref{eq:geometric-elementary-absorption} is at most $K_{n,1}(p)\le K_{n,N}(p)$. Thus it is natural to look for finer estimates, rather than merely to optimize the constant in Young's inequality.

\subsection{Refining the absorption}
\label{subsec:geometric-refined-absorption}

In Section~\ref{subsec:geometric-elementary-absorption} we estimated the polarized energy and the Hodge flux separately. The scalar bound~\eqref{eq:geometric-pointwise-energy-bound} and the spherical estimate~\eqref{eq:geometric-elementary-spherical-flux} are both sharp, but their cases of equality need not coincide. To reach larger weights, we now estimate the two terms on the left of~\eqref{eq:geometric-radial-flux-integral} together.

Recall that for a nonconstant affine map both terms vanish while $\mathcal N(V)>0$. To obtain a pointwise lower bound by a positive multiple of $\mathcal N(V)$, we first modify the integrand in~\eqref{eq:geometric-radial-flux-integral}.

\pagebreak[3]
We can use two types of terms. First, we may add a nonnegative term $D(V)$ to the desired lower bound $\kappa\mathcal N(V)$ and discard it after integration. Since the weight and the cutoff are radial, it suffices that $D(V)$ have nonnegative average over almost every sphere centered at $x_0$.

Second, we may add to the integrand in~\eqref{eq:geometric-radial-flux-integral} any term $R(V)$ that is absorbable up to a cutoff error in the following sense.

\begin{definition}
  \label{def:geometric-absorbable}
  Fix $1<p<\infty$ and $\sigma>0$. We say that $R(V)$ is \emph{absorbable up to a cutoff error} if for every $\delta>0$ there is a constant $C_\delta$ such that
  \begin{equation}
    \label{eq:geometric-absorbable}
    \left|\int\eta^2R(V)\,d\mu_\sigma\right|
    \le\delta\int\eta^2\mathcal N(V)\,d\mu_\sigma
    +C_\delta\int r^2\abs{\nabla\eta}^2\abs V^2\,d\mu_\sigma
  \end{equation}
  for every $p$-harmonic map $u$, center $x_0$ and radial cutoff $\eta$ as in Definition~\ref{def:admissible-exponent}.
\end{definition}

The following proposition combines these two ideas.

\begin{proposition}[An abstract criterion for admissibility]
  \label{prop:geometric-coercivity-criterion}
  Let $1<p<\infty$ and $\sigma>0$. Suppose that for every $p$-harmonic map $u$ and every center $x_0\in\Omega$, the terms $D(V)$ and $R(V)$ are locally integrable away from $x_0$ and satisfy the following conditions.
  \begin{enumerate}[label={\textup{(\roman*)}},ref=\roman*]
    \item\label{item:geometric-nonnegative-average} $D(V)$ has nonnegative integral over almost every sphere centered at $x_0$ and contained in $\Omega$.
    \item\label{item:geometric-absorbable} $R(V)$ is absorbable up to a cutoff error in the sense of Definition~\ref{def:geometric-absorbable}.
  \end{enumerate}
  If, in addition, there is a uniform constant $\kappa>0$ such that
  \begin{equation}
    \label{eq:geometric-refined-absorption-strategy}
    \mathcal E_p(V)+(n-2+2\sigma)r\Phi_r(V)+R(V)-D(V)\ge\kappa\mathcal N(V)
  \end{equation}
  holds almost everywhere in $\Omega$, then $(p,\sigma)$ is admissible.
\end{proposition}

\begin{proof}
  Let $\eta$ be as in Definition~\ref{def:admissible-exponent}. Since both the weight and the cutoff are radial, \textup{(\ref{item:geometric-nonnegative-average})} implies
  \[
    \int\eta^2D(V)\,d\mu_\sigma\ge0.
  \]
  Multiplying~\eqref{eq:geometric-refined-absorption-strategy} by $\eta^2$, integrating and applying~\eqref{eq:geometric-radial-flux-integral} and~\eqref{eq:geometric-absorbable}, we obtain for every $\delta>0$
  \[
    \kappa\int\eta^2\mathcal N(V)\,d\mu_\sigma
    \le 2\delta\int\eta^2\mathcal N(V)\,d\mu_\sigma
    +C_\delta\int r^2\abs{\nabla\eta}^2\abs V^2\,d\mu_\sigma.
  \]
  Choosing $\delta=\kappa/4$ and absorbing the first term on the right gives~\eqref{eq:admissible-weighted-cacc}.
\end{proof}

We first construct $R(V)$ by radial integration by parts. We then construct $D(V)$ by comparing the angular derivatives of $V$ on each sphere.

\subsubsection*{\textbf{Constructing $R(V)$}}

We start by constructing the absorbable terms $R(V)$ that we will use when applying Proposition~\ref{prop:geometric-coercivity-criterion}.

\begin{lemma}
  \label{lem:geometric-radial-corrections}
  Let $1<p<\infty$ and $\sigma>0$. The terms
  \begin{align*}
    R_1(V)&\coloneqq 2\bigl(\sigma\abs V^2-V:r\partial_rV\bigr),\\
    R_2(V)&\coloneqq (n+2\sigma)\abs{V_r}^2-\bigl(1+\tfrac{2\sigma}{p}\bigr)\abs V^2
  \end{align*}
  are both absorbable up to a cutoff error.
\end{lemma}

Before we proceed with the proof, let us explain where the terms $R_1$ and $R_2$ come from.

The affine example suggests that we should add a multiple of $\abs V^2$, but it is not clear a priori that this term is absorbable in the sense of Definition~\ref{def:geometric-absorbable}. However, a radial integration by parts gives
\begin{equation}
  \label{eq:geometric-mass-integration}
  2\sigma\int\eta^2\abs V^2\,d\mu_\sigma
  =2\int\eta^2 V:r\partial_rV\,d\mu_\sigma
  +2\int\eta r\partial_r\eta\,\abs V^2\,d\mu_\sigma,
\end{equation}
where the last integral can be absorbed up to a cutoff error by Young's inequality. Moving the first integral on the right-hand side of~\eqref{eq:geometric-mass-integration} to the left gives $\int\eta^2R_1(V)\,d\mu_\sigma$. Crucially, in the affine example the additional mixed term vanishes, which gives the desired correction $R_1(V)=2\sigma\abs V^2$.

We now explain the term $R_2$. The correction $R_1$ introduces a multiple of $\abs V^2=\abs{V_r}^2+\abs{V_T}^2$. However, the Hodge flux in~\eqref{eq:geometric-radial-flux} treats the radial and tangential components differently. We would therefore like to have the freedom to adjust their coefficients independently.

Since $\omega\cdot VV^\mathsf T\omega=\abs{V_r}^2$, we consider the stress tensor
\[
  \mathcal S\coloneqq VV^\mathsf T-\tfrac{1}{p}\abs V^2I.
\]
For $p$-harmonic maps, the inner-variation identity~\cite[Chapter~3, Section~1]{GiaquintaHildebrandt1996} gives $\divergence\mathcal S=0$ in the sense of distributions.

Testing this identity with the radial vector field $\xi(x)=\eta^2r^{-n-2\sigma}(x-x_0)$ gives
\begin{equation}
  \label{eq:geometric-stress-integration}
  \int\eta^2\underbrace{\bigl((n+2\sigma)\mathcal S_{rr}-\trace\mathcal S\bigr)}_{=R_2(V)}\,d\mu_\sigma
  =2\int\eta r\partial_r\eta\,\mathcal S_{rr}\,d\mu_\sigma,
\end{equation}
where $\mathcal S_{rr}=\omega\cdot\mathcal S\omega=\abs{V_r}^2-\tfrac{1}{p}\abs V^2$. As in~\eqref{eq:geometric-mass-integration}, the right-hand side can be absorbed up to a cutoff error.

\begin{proof}[Proof of Lemma~\ref{lem:geometric-radial-corrections}]
  Let $u$, $x_0$ and $\eta$ be as in Definition~\ref{def:admissible-exponent}. Since $\abs{\mathcal S_{rr}}\le\abs V^2$, the identities~\eqref{eq:geometric-mass-integration} and~\eqref{eq:geometric-stress-integration} give
  \[
    \left|\int\eta^2R_i(V)\,d\mu_\sigma\right|
    \le 2\int\abs\eta r\abs{\nabla\eta}\abs V^2\,d\mu_\sigma,\qquad i=1,2.
  \]
  Young's inequality gives~\eqref{eq:geometric-absorbable} for both terms.
\end{proof}

Thus, for $R(V)$ in~\eqref{eq:geometric-refined-absorption-strategy} we may take any linear combination
\begin{equation}
  \label{eq:geometric-radial-correction}
  R_\mu(V)\coloneqq\mu_1R_1(V)+\mu_2R_2(V),\qquad \mu=(\mu_1,\mu_2)\in\RR^2.
\end{equation}

\subsubsection*{\textbf{Constructing $D(V)$}}

We now construct terms $D(V)$ with nonnegative spherical integral, as required by Proposition~\ref{prop:geometric-coercivity-criterion}.

Recall from~\eqref{eq:geometric-radial-flux} that
\[
  r\Phi_r(V)=(n-1)\abs{V_r}^2+\abs{V_T}^2+V_r\cdot\divergence_TV_T-\nabla_TV_r:V_T.
\]
Only the two mixed terms can make $r\Phi_r(V)$ negative. We would like to cancel them, at least in part, by subtracting $D(V)$ in~\eqref{eq:geometric-refined-absorption-strategy}. Proposition~\ref{prop:geometric-coercivity-criterion} allows $D(V)$ to be negative where the flux is negative, provided its integral over almost every sphere centered at $x_0$ is nonnegative.

We work on the unit sphere with $W(\omega)=V(x_0+r\omega)$. To construct $\mathcal D_0(W)$, we combine the mixed part of the flux with the squares of the four factors in the two products. The following lemma characterizes the coefficients for which $\mathcal D_0(W)$ has nonnegative spherical integral.

\begin{lemma}[Spherical spectral test]
  \label{lem:geometric-flexible-spectral-test}
  Fix $\lambda_1,\ldots,\lambda_5\in\RR$ and set
  \begin{equation}
    \label{eq:geometric-basic-comparison}
    \begin{aligned}
      \mathcal D_0(W)&\coloneqq\lambda_1\abs{W_r}^2+\lambda_2\abs{W_T}^2
      +\lambda_3\abs{\nabla_TW_r}^2+\lambda_4\abs{\divergence_TW_T}^2\\
      &\quad+\lambda_5\bigl(W_r\cdot\divergence_TW_T-\nabla_TW_r:W_T\bigr).
    \end{aligned}
  \end{equation}
  The inequality
  \[
    \int_{\Sphere}\mathcal D_0(W)\,d\omega\ge0
  \]
  holds for every $W\in W^{1,2}(\Sphere;\RRnN)$ if and only if $\lambda_1,\lambda_2\ge0$ and
  \begin{align}
    \label{eq:geometric-flexible-spectral-test}
    \begin{pmatrix}\lambda_1+\lambda_3L&-\lambda_5\sqrt L\\-\lambda_5\sqrt L&\lambda_2+\lambda_4L\end{pmatrix}\succeq0
    \qquad\text{for all }L=j(j+n-2),\quad j\ge1.
  \end{align}
\end{lemma}

\begin{proof}
  It suffices to consider the scalar case, since the comparison splits into a sum over the target components. Integration by parts on the sphere gives
  \begin{align*}
    \int_{\Sphere}\bigl(W_r\divergence_TW_T-\nabla_TW_r\cdot W_T\bigr)\,d\omega&=2\int_{\Sphere}W_r\divergence_TW_T\,d\omega.
  \end{align*}
  Let $(Y_j)_{j\ge0}$ be a real orthonormal basis of scalar spherical harmonics with $-\Delta_TY_j=L_jY_j$, where the eigenvalues are counted with multiplicity and $L_0=0$. Expand the two scalar quantities
  \begin{align*}
    W_r&=\sum_{j\ge0}\xi_jY_j,& \divergence_TW_T&=\sum_{j\ge1}\delta_jY_j,\\
    \xi_j&=\int_{\Sphere}W_rY_j\,d\omega,& \delta_j&=\int_{\Sphere}(\divergence_TW_T)Y_j\,d\omega.
  \end{align*}
  The second expansion has no constant mode by the divergence theorem. By spherical integration by parts and orthonormality,
  \begin{align*}
    \int_{\Sphere}\nabla_TY_i\cdot\nabla_TY_j\,d\omega
    &=L_j\int_{\Sphere}Y_iY_j\,d\omega=L_j\delta_{ij}.
  \end{align*}
  Hence the tangential fields $\nabla_TY_j/\sqrt{L_j}$, $j\ge1$, form an orthonormal system in $L^2$. Bessel's inequality and integration by parts give
  \begin{align*}
    \int_{\Sphere}\abs{W_T}^2\,d\omega
    &\ge\sum_{j\ge1}\left|\int_{\Sphere}W_T\cdot\frac{\nabla_TY_j}{\sqrt{L_j}}\,d\omega\right|^2\\
    &=\sum_{j\ge1}\frac{1}{L_j}\left|\int_{\Sphere}(\divergence_TW_T)Y_j\,d\omega\right|^2
    =\sum_{j\ge1}\frac{\abs{\delta_j}^2}{L_j}.
  \end{align*}
  Thus, provided $\lambda_2\ge0$, Parseval's identity yields
  \begin{align*}
    \int\limits_{\Sphere}\mathcal D_0(W)\,d\omega
    &\ge\lambda_1\abs{\xi_0}^2
    +\sum_{j\ge1}\biggl[(\lambda_1+\lambda_3L_j)\abs{\xi_j}^2
    +\left(\lambda_4+\frac{\lambda_2}{L_j}\right)\abs{\delta_j}^2+2\lambda_5\xi_j\delta_j\biggr].
  \end{align*}
  Substituting $\delta_j=-\sqrt{L_j}\chi_j$ gives precisely the matrices in~\eqref{eq:geometric-flexible-spectral-test}. This proves sufficiency without a decomposition into vector spherical harmonics.

  Conversely, testing with a constant $W_r$ and $W_T=0$ gives $\lambda_1\ge0$. Testing with $W_r=0$ and a nonzero divergence-free tangential field gives $\lambda_2\ge0$ (for example take $W_T=M\omega$ for a nonzero skew-symmetric constant matrix $M$). Testing with $W_r=\xi Y_j$ and $W_T=\chi\nabla_TY_j/\sqrt{L_j}$ proves necessity of each matrix inequality.
\end{proof}

We can still adjust $\mathcal D_0(W)$ pointwise without changing its spherical integral. Indeed, as we saw in the preceding proof, $W_r\cdot\divergence_TW_T$ and $-\nabla_TW_r:W_T$ have the same spherical integral. We can therefore adjust their relative weights. The following lemma records this observation and gives a second identity involving the tangential derivatives of $W_T$.

\begin{lemma}[Terms with vanishing spherical integral]
  \label{lem:geometric-vanishing-spherical-integrals}
  Let $W_r$ and $W_T$ be the radial and tangential components of $W\in W^{1,2}(\Sphere;\RRnN)$. Set
  \begin{equation}
    \label{eq:geometric-current-primitives}
    \begin{aligned}
      \mathcal P(W)&\coloneqq\nabla_TW_r:W_T+W_r\cdot\divergence_TW_T,\\
      \mathcal R(W)&\coloneqq\abs{\divergence_TW_T}^2+\abs{\curl_TW_T}^2-\abs{D_TW_T}^2-(n-2)\abs{W_T}^2.
    \end{aligned}
  \end{equation}
  Then
  \[
    \int_{\Sphere}\mathcal P(W)\,d\omega=\int_{\Sphere}\mathcal R(W)\,d\omega=0.
  \]
\end{lemma}

\begin{proof}
  For smooth $W$, the product rule and the Bochner--Ricci identity give
  \begin{align*}
    \mathcal P(W)&=\divergence_T(W_TW_r),\\
    \mathcal R(W)&=\sum_{\alpha=1}^N\divergence_T\bigl(W_T^\alpha\divergence_TW_T^\alpha-D_{W_T^\alpha}W_T^\alpha\bigr).
  \end{align*}
  Both integrals vanish by the divergence theorem. The result follows for $W^{1,2}$ fields by approximation.
\end{proof}

For $\lambda\in\RR^7$, we set
\begin{equation}
  \label{eq:geometric-flexible-comparison}
  \mathcal D(W;\lambda)\coloneqq\mathcal D_0(W)+\lambda_6\mathcal P(W)+\lambda_7\mathcal R(W).
\end{equation}
By Lemmas~\ref{lem:geometric-flexible-spectral-test} and~\ref{lem:geometric-vanishing-spherical-integrals}, the spherical integral of $\mathcal D(W;\lambda)$ is nonnegative provided $\lambda_1,\lambda_2\ge0$ and~\eqref{eq:geometric-flexible-spectral-test} holds. The coefficients $\lambda_6$ and $\lambda_7$ can be chosen freely.

\subsubsection*{\textbf{Combining the corrections}}

We can now apply Proposition~\ref{prop:geometric-coercivity-criterion} with $R(V)=R_\mu(V)$ from~\eqref{eq:geometric-radial-correction} and $D(V)=\mathcal D(V;\lambda)$ from~\eqref{eq:geometric-flexible-comparison}.

\begin{samepage}
\begin{proposition}[Pointwise criterion for admissibility]
  \label{prop:geometric-pointwise-criterion}
  Let $1<p<\infty$ and ${\sigma>0}$. Suppose that the first five components of $\lambda\in\RR^7$ satisfy the spectral conditions of Lemma~\ref{lem:geometric-flexible-spectral-test}. If there are $\mu\in\RR^2$ and $\kappa>0$ such that
  \begin{equation}
    \label{eq:geometric-physical-coercivity}
    \mathcal E_p(V)+(n-2+2\sigma)r\Phi_r(V)+R_\mu(V)-\mathcal D(V;\lambda)\ge\kappa\mathcal N(V)
  \end{equation}
  holds almost everywhere on the noncritical set of every $p$-harmonic map $u$ for every center $x_0\in\Omega$, then $(p,\sigma)$ is admissible.
\end{proposition}
\end{samepage}

\begin{proof}
  Lemmas~\ref{lem:geometric-flexible-spectral-test} and~\ref{lem:geometric-vanishing-spherical-integrals} give condition~\textup{(\ref{item:geometric-nonnegative-average})} of Proposition~\ref{prop:geometric-coercivity-criterion}, while Lemma~\ref{lem:geometric-radial-corrections} gives~\textup{(\ref{item:geometric-absorbable})}. Since $\nabla V=0$ almost everywhere on $\{V=0\}$, both sides of~\eqref{eq:geometric-physical-coercivity} vanish there almost everywhere. The claim follows from Proposition~\ref{prop:geometric-coercivity-criterion}.
\end{proof}

\subsection{Removing the inner cutoff}
\label{subsec:geometric-removing-puncture}

Definition~\ref{def:admissible-exponent} only requires radial cutoffs supported away from the center, so the singular weight is smooth on their support. At a critical point, weighted integrability allows us to use cutoffs that do not vanish near the center. We need this extension for the growth estimates in Section~\ref{sec:regularity}.

\begin{lemma}[Removing the inner cutoff]
  \label{lem:critical-cutoff-removal}
  Let $(p,\sigma)$ be admissible, let $u$ be $p$-harmonic, and let $x_0\in\Omega$ be a critical point. Suppose that $B_R(x_0)\Subset\Omega$ and
  \begin{align}
    \label{eq:critical-cutoff-integrability}
    \int_{B_R(x_0)}\frac{\abs V^2}{\abs{x-x_0}^{n+2\sigma}}\,dx<\infty.
  \end{align}
  Then~\eqref{eq:admissible-weighted-cacc} also holds for every radial $\eta\in C_c^\infty(\Omega)$, with the same constant.
\end{lemma}

\begin{proof}
  Fix a radial cutoff $\eta$ and abbreviate $r=\abs{x-x_0}$. Choose a smooth radial function $0\le\chi_\varepsilon\le1$ which vanishes on $B_\varepsilon(x_0)$, equals one outside $B_{2\varepsilon}(x_0)$, and satisfies $\abs{\nabla\chi_\varepsilon}\le C/\varepsilon$. Apply~\eqref{eq:admissible-weighted-cacc} to $\eta\chi_\varepsilon$. Since $r\simeq\varepsilon$ on the support of $\nabla\chi_\varepsilon$, the additional right-hand side is bounded by
  \begin{align*}
    C\norm{\eta}_{L^\infty}^2\int_{B_{2\varepsilon}(x_0)\setminus B_\varepsilon(x_0)}\frac{\abs V^2}{r^{n+2\sigma}}\,dx\longrightarrow0.
  \end{align*}
  The term containing $\chi_\varepsilon\nabla\eta$ converges by dominated convergence, and the cross term tends to zero by Cauchy--Schwarz and the preceding annular estimate. Fatou's lemma on the left therefore gives the desired inequality. No continuity of $\nabla V$ at the critical point is needed.
\end{proof}



\section{Admissible ranges and quantitative profiles}
\label{sec:geometric-ranges}

In Section~\ref{sec:Morrey} we reduced the proof of the weighted Caccioppoli estimate~\eqref{eq:admissible-weighted-cacc} to pointwise estimates (see Proposition~\ref{prop:geometric-pointwise-criterion}). We now address the purely algebraic problem of finding pairs $(p,\sigma)$ for which these estimates hold. In Section~\ref{sec:regularity} we use the resulting estimates to deduce regularity of the nonlinear gradients. Since that argument increases $\sigma$ in steps at each critical point, we need admissibility for every positive weight up to the one we wish to reach.

Recall from Section~\ref{subsec:strategy-of-the-proof} that a decay estimate of the form $\abs V=O(r^\sigma)$ at a critical point $x_0$, where $r=\abs{x-x_0}$, implies
\[
  \abs{\nabla u}=O(r^{2\sigma/p}),\qquad
  \abs{A(\nabla u)}=O(r^{2(p-1)\sigma/p}).
\]
To obtain superlinear decay of the gradient for $p<2$ and of the stress for $p>2$, we therefore aim to reach values of $\sigma$ such that
\begin{equation}
  \label{eq:range-normalized-weight}
  z\coloneqq\frac{2\max\{1,p-1\}}{p}\sigma>1.
\end{equation}

\begin{theorem}[Admissible weights and the $C^1$ threshold]
  \label{thm:connected-current-weights}
  For every $p\ne2$ in the following ranges there exists $z_*(p)>1$ such that $(p,\sigma)$ is admissible for every $0<z\le z_*(p)$:
  \begin{align}
    \label{eq:flux-certified-ranges}
    n=2,\quad N\ge1:&\qquad \frac{7}{6}\le p\le7,\notag\\
    n=3,\quad N=1:&\qquad \frac{4}{3}\le p\le\frac{23}{4},\\
    n=4,\quad N=1:&\qquad \frac{200}{101}\le p\le\frac{12}{5}.\notag
  \end{align}
  The quantitative choices of $z_*$ are given by Propositions~\ref{prop:planar-corrected-flux}, \ref{prop:scalar-canonical-flux} and Table~\ref{tab:geometric-certified-weights}.
\end{theorem}

We complete the proof in Section~\ref{subsec:geometric-fixed-certificates}. Lemma~\ref{lem:geometric-hodge-seed} supplies the small weights. For larger weights, we use Proposition~\ref{prop:geometric-pointwise-criterion}. It remains to find coefficients $\mu$ and $\lambda$ satisfying both the spectral conditions of Lemma~\ref{lem:geometric-flexible-spectral-test} and the pointwise inequality~\eqref{eq:geometric-physical-coercivity}.

\subsection{Pointwise constraints on the gradient and Hessian}
\label{subsec:geometric-physical-jets}

We now reformulate the pointwise estimate~\eqref{eq:geometric-physical-coercivity} as a finite-dimensional algebraic inequality. At any noncritical point $x\ne x_0$, each term is determined by $r$, $\omega$, $\nabla u$ and $\nabla^2u$. By homogeneity, we can eliminate $r$ and the magnitude of $\nabla u$.

To this end, we set
\[
  e\coloneqq\frac{\nabla u}{\abs{\nabla u}},\qquad
  H\coloneqq\frac{r\nabla^2u}{\abs{\nabla u}},\qquad
  J\coloneqq\frac{r\nabla V}{\abs V}.
\]
We write $e^\alpha$ for the columns of $e$ and $H^\alpha$ for the normalized Hessians of the components $u^\alpha$. Then $\abs e=1$, and the $p$-Laplace system $\divergence A(\nabla u)=0$ yields the $N$ linear constraints
\begin{equation}
  \label{eq:geometric-system-jet-constraints}
  \trace H^\alpha+(p-2)\sum_{\beta=1}^N e^\alpha\cdot H^\beta e^\beta=0,
  \qquad 1\le\alpha\le N.
\end{equation}
For $\xi\in\RR^n$, let $H\xi$ be the matrix with columns $H^\alpha\xi$. Differentiating $V=\abs{\nabla u}^{(p-2)/2}\nabla u$ gives
\[
  J\xi=H\xi+\frac{p-2}{2}(e:H\xi)e.
\]
Thus $J$ is determined by $e$ and $H$.

Every term in~\eqref{eq:geometric-physical-coercivity} is homogeneous of degree two in $V$ and $r\nabla V$. By definition,
\begin{equation}
  \label{eq:geometric-jet-realization}
  V=\abs{\nabla u}^{p/2}e,\qquad r\partial_\xi V=\abs{\nabla u}^{p/2}J\xi.
\end{equation}
Thus, after dividing~\eqref{eq:geometric-physical-coercivity} by $\abs V^2=\abs{\nabla u}^p$, we can express every term in the finitely many variables $e$, $\omega$ and $H$. For instance,
\[
  \frac{\mathcal N(V)}{\abs V^2}=1+\abs J^2,\qquad
  \frac{R_1(V)}{\abs V^2}=2\bigl(\sigma-e:J\omega\bigr).
\]

\begin{lemma}[Finite-dimensional criterion]
  \label{lem:geometric-jet-criterion}
  Fix $1<p<\infty$, $\sigma>0$, $\mu\in\RR^2$ and $\lambda\in\RR^7$. Suppose that $\lambda_1,\ldots,\lambda_5$ satisfy the spectral conditions of Lemma~\ref{lem:geometric-flexible-spectral-test}. If there exists $\kappa>0$ such that
  \begin{equation}
    \label{eq:geometric-algebraic-jet-test}
    \mathcal E_p(V)+(n-2+2\sigma)r\Phi_r(V)+R_\mu(V)-\mathcal D(V;\lambda)\ge\kappa\bigl(1+\abs J^2\bigr)
  \end{equation}
  holds for every $\omega\in\Sphere$, every $e\in\RRnN$ with $\abs e=1$ and every tuple $H=(H^1,\ldots,H^N)$ of symmetric matrices satisfying~\eqref{eq:geometric-system-jet-constraints}, then $(p,\sigma)$ is admissible. Here, after taking all derivatives, we substitute $V=e$ and $r\nabla V=J$ on the left-hand side of~\eqref{eq:geometric-algebraic-jet-test}.
\end{lemma}

\begin{proof}
  At a noncritical point of a $p$-harmonic map $u$, the normalized Hessian satisfies~\eqref{eq:geometric-system-jet-constraints}. By~\eqref{eq:geometric-jet-realization}, multiplying~\eqref{eq:geometric-algebraic-jet-test} by $\abs{\nabla u}^p$ gives~\eqref{eq:geometric-physical-coercivity}. Proposition~\ref{prop:geometric-pointwise-criterion} now applies.
\end{proof}

For scalar equations ($N=1$), $H$ is a symmetric matrix and~\eqref{eq:geometric-system-jet-constraints} becomes
\[
  \trace H+(p-2)e\cdot He=0.
\]
By rotational invariance we may take $e=e_1$ and $\omega=(t,\sqrt{1-t^2},0,\ldots,0)$, with $-1\le t\le1$. The constraint then reads
\begin{equation}
  \label{eq:geometric-scalar-jet-diagonal}
  (p-1)H_{11}+\sum_{j=2}^nH_{jj}=0.
\end{equation}
This leaves $n(n+1)/2-1$ independent Hessian entries, five in dimension three and nine in dimension four.

For vectorial systems ($N>1$) with $p\ne2$, the $N$ equations in~\eqref{eq:geometric-system-jet-constraints} couple the Hessians $H^\alpha$ through the common vector $\sum_{\beta=1}^N H^\beta e^\beta$.

In both cases, positive tests at isolated parameter values do not establish admissibility on an entire interval.

\subsection{Verification of the coercivity conditions}
\label{subsec:geometric-certificates}

We now explain how to verify the two conditions of Lemma~\ref{lem:geometric-jet-criterion} for given coefficients $\mu$ and $\lambda$.

\paragraph{\textbf{The spherical condition.}}
For $\lambda_1,\ldots,\lambda_4>0$, the diagonal entries of the matrix in~\eqref{eq:geometric-flexible-spectral-test} are positive. Thus we only need to check that its determinant
\[
  P(L)\coloneqq(\lambda_1+\lambda_3L)(\lambda_2+\lambda_4L)-\lambda_5^2L
\]
is nonnegative at the spherical eigenvalues $L_j=j(j+n-2)$, $j\ge1$.

\begin{lemma}[A finite spherical test]
  \label{lem:geometric-finite-spherical-test}
  Let $\lambda_1,\ldots,\lambda_4>0$ and $\lambda_5\in\RR$. Suppose that
  \begin{equation}
    \label{eq:geometric-finite-spherical-test}
    P(n-1)\ge0,\qquad P(2n)\ge0,\qquad P'(2n)\ge0.
  \end{equation}
  Then the spherical condition~\eqref{eq:geometric-flexible-spectral-test} holds.
\end{lemma}

\begin{proof}
  Since $P''(L)=2\lambda_3\lambda_4>0$, the last condition in~\eqref{eq:geometric-finite-spherical-test} implies that $P$ is nondecreasing on $[2n,\infty)$. There are no spherical eigenvalues strictly between $L_1=n-1$ and $L_2=2n$. Thus $P(L_j)\ge0$ for every $j\ge1$.
\end{proof}

The finite test is only a sufficient condition. In Section~\ref{subsec:geometric-harmonic-calibration} we use the exact spectral condition to identify the equality cases for the canonical comparison.

\paragraph{\textbf{The pointwise coercivity condition.}}
Fix $p,\sigma,\mu,\lambda$ and the directions $e,\omega$. Since $J$ depends linearly on $H$, the left-hand side of~\eqref{eq:geometric-algebraic-jet-test} is a quadratic polynomial in the entries of $H$. To make it homogeneous, we introduce a scalar amplitude $a$. After taking all derivatives, we now set $V=ae$ while keeping $r\nabla V=J$. For instance,
\[
  R_1(V)=2\bigl(\sigma a^2-a\,e:J\omega\bigr).
\]
Let $Q(a,H)$ denote the full left-hand side of~\eqref{eq:geometric-algebraic-jet-test} after this substitution. For $a\ne0$, applying~\eqref{eq:geometric-algebraic-jet-test} to $H/a$ and multiplying by $a^2$ gives
\[
  Q(a,H)\ge\kappa\bigl(a^2+\abs J^2\bigr).
\]
The case $a=0$ follows by continuity, and $a=1$ recovers~\eqref{eq:geometric-algebraic-jet-test}.

After eliminating the constraints~\eqref{eq:geometric-system-jet-constraints}, it therefore suffices to check that the quadratic form $Q$ in $a$ and the independent Hessian entries is positive definite for every pair of directions $e,\omega$. The set defined by~\eqref{eq:geometric-system-jet-constraints}, $\abs e=\abs\omega=1$ and $a^2+\abs H^2=1$ is compact, so we can choose $\kappa>0$ uniformly.

For scalar equations, the matrix of $Q$ has size $6\times6$ in dimension three and $10\times10$ in dimension four. Since $(e,H)\mapsto(-e,-H)$ leaves~\eqref{eq:geometric-algebraic-jet-test} unchanged, we may restrict to $0\le t=e\cdot\omega\le1$. The substitution
\begin{equation}
  \label{eq:geometric-rational-angle}
  t=\frac{1-\xi^2}{1+\xi^2},\qquad \sqrt{1-t^2}=\frac{2\xi}{1+\xi^2},\qquad 0\le\xi\le1,
\end{equation}
makes the matrix entries rational functions of $\xi$.

After clearing positive denominators, we expand the polynomial matrix in the Bernstein basis on each subinterval of a finite subdivision of $[0,1]$. Since the basis functions are nonnegative and sum to one, the matrix at each point is a convex combination of the coefficient matrices. It therefore suffices to check positive definiteness of these finitely many matrices. The same argument applies to polynomial matrices on parameter boxes.

\begin{remark}
  If the conditions of Lemma~\ref{lem:geometric-jet-criterion} hold at $(p_0,\sigma_0)$, they also hold in a neighborhood of $(p_0,\sigma_0)$ with the same coefficients $\mu,\lambda$ and a possibly smaller constant $\kappa>0$.
\end{remark}

\subsection{The canonical comparison and the harmonic calibration}
\label{subsec:geometric-harmonic-calibration}

We now turn to the choice of the coefficients $\mu$ and $\lambda$. We begin with the harmonic case $p=2$, which will guide our choice for $p\ne2$ in Sections~\ref{subsec:planar-corrected-flux} and~\ref{subsec:scalar-canonical-flux}.

Recall from Section~\ref{subsec:geometric-elementary-absorption} that the endpoint $\sigma=0$ in the proof of~\eqref{eq:geometric-elementary-spherical-flux} gives
\[
  \int_{\Sphere}\bigl(\abs{D_T^{\mathrm{amb}}W}^2+(n-1)\Phi_r(W)\bigr)\,d\omega\ge0.
\]
Equality holds for the gradients of affine functions and of homogeneous harmonic quadratics. We will strengthen this inequality by subtracting $\abs{\curl_TW_T}^2$ from the integrand while preserving both equality cases.

To treat both cases at once, let $u(r\omega)=r^kY_k(\omega)$ be a homogeneous harmonic polynomial of degree $k\in\{1,2\}$. On the unit sphere its gradient $W=\nabla u$ satisfies
\[
  W_r=kY_k,\qquad W_T=\nabla_TY_k,\qquad -\Delta_TY_k=L_kY_k,\quad L_k=k(k+n-2).
\]
With the normalization $\nabla_TY_k/\sqrt{L_k}$ used in the proof of Lemma~\ref{lem:geometric-flexible-spectral-test}, the coefficient vector is $(k,\sqrt{L_k})^\mathsf T$. For equality to hold, this vector must lie in the kernel of the matrix in~\eqref{eq:geometric-flexible-spectral-test} at $L=L_k$. This gives
\begin{align*}
  \lambda_1+(n-1)\lambda_3&=(n-1)\lambda_5,& \lambda_2+(n-1)\lambda_4&=\lambda_5,\\
  \lambda_1+2n\lambda_3&=n\lambda_5,& \lambda_2+2n\lambda_4&=2\lambda_5.
\end{align*}
These equations determine the first five coefficients in~\eqref{eq:geometric-flexible-comparison} up to a common factor. We normalize $\lambda_3=\lambda_4=1$. By Lemma~\ref{lem:geometric-vanishing-spherical-integrals}, we can take $\lambda_6=0$ and $\lambda_7=-1$ to recover the ambient derivative $D_T^{\mathrm{amb}}W$ without changing the spherical integral.

\begin{corollary}[Canonical spherical comparison]
  \label{cor:geometric-spherical-comparison}
  Set
  \[
    \lambda^{(n)}\coloneqq(n(n-1),2,1,1,n+1,0,-1),\qquad
    \mathcal D_{\mathrm{can}}(W)\coloneqq\mathcal D(W;\lambda^{(n)}).
  \]
  Then $\lambda^{(n)}$ satisfies~\eqref{eq:geometric-flexible-spectral-test} and for every $W\in W^{1,2}(\Sphere;\RRnN)$ we have
  \begin{gather}
    \label{eq:geometric-canonical-ambient}
    \mathcal D_{\mathrm{can}}(W)=\abs{D_T^{\mathrm{amb}}W}^2+(n-1)\Phi_r(W)-\abs{\curl_TW_T}^2,\\
    \label{eq:geometric-canonical-positivity}
    \int_{\Sphere}\mathcal D_{\mathrm{can}}(W)\,d\omega\ge0.
  \end{gather}
  Equality holds in~\eqref{eq:geometric-canonical-positivity} if and only if each column of $W$ has the form $b+M\omega$ with $b$ a constant vector and $M$ a symmetric trace-free matrix.
\end{corollary}

\begin{proof}
  For $\lambda^{(n)}$ the matrix in~\eqref{eq:geometric-flexible-spectral-test} has positive diagonal entries and determinant
  \[
    P(L)=(n(n-1)+L)(2+L)-(n+1)^2L=(L-(n-1))(L-2n).
  \]
  Since $n-1$ and $2n$ are the first two positive spherical eigenvalues, $P(L_j)\ge0$ for every $j\ge1$. Thus~\eqref{eq:geometric-flexible-spectral-test} holds and Lemmas~\ref{lem:geometric-flexible-spectral-test} and~\ref{lem:geometric-vanishing-spherical-integrals} give~\eqref{eq:geometric-canonical-positivity}.

  By the proof of Lemma~\ref{lem:geometric-flexible-spectral-test}, equality holds precisely when $W_r$ has mean zero, Bessel's inequality is sharp for $W_T$ and each coefficient pair lies in the corresponding kernel. Only the modes $k=1,2$ can contribute. The two kernel vectors found above give exactly the fields $b+M\omega$ in each column.

  It remains to prove~\eqref{eq:geometric-canonical-ambient}. For the first five coefficients of $\lambda^{(n)}$, equations~\eqref{eq:geometric-basic-comparison} and~\eqref{eq:geometric-radial-flux} give
  \begin{equation}
    \label{eq:geometric-canonical-comparison}
    \mathcal D_0(W)=\abs{\nabla_TW_r}^2+\abs{\divergence_TW_T}^2-(n-1)\abs W^2+(n+1)\Phi_r(W).
  \end{equation}
  Since $\mathcal D_{\mathrm{can}}(W)=\mathcal D_0(W)-\mathcal R(W)$, the term $\abs{\divergence_TW_T}^2$ cancels and $\abs{D_TW_T}^2$ appears in its place. For a unit tangent vector $\xi$, the radial and tangential components of $\partial_\xi W^\alpha$ are $\partial_\xi W_r^\alpha-\xi\cdot W_T^\alpha$ and $D_\xi W_T^\alpha+W_r^\alpha\xi$, respectively. Thus
  \begin{equation}
    \label{eq:geometric-radial-tangential-energy}
    \abs{D_T^{\mathrm{amb}}W}^2
    =\abs{\nabla_TW_r-W_T}^2+\sum_{\alpha=1}^N\abs{D_TW_T^\alpha+W_r^\alpha\Pi_T}^2.
  \end{equation}
  The cross terms in~\eqref{eq:geometric-radial-tangential-energy} add up to twice the mixed part of $\Phi_r(W)$ in~\eqref{eq:geometric-radial-flux}. Expanding the squares and using~\eqref{eq:geometric-current-primitives} and~\eqref{eq:geometric-canonical-comparison} yields~\eqref{eq:geometric-canonical-ambient}.
\end{proof}

\paragraph{\textbf{Completing the radial square.}}
For $W(\omega)=V(x_0+r\omega)$ the flux $\Phi_r(W)$ in~\eqref{eq:geometric-canonical-ambient} equals $r\Phi_r(V)$ by~\eqref{eq:geometric-radial-flux}. For $p=2$ we have
\[
  \mathcal E_2(V)=\abs{r\partial_rV}^2+\abs{D_T^{\mathrm{amb}}V}^2,
\]
so the angular derivative term cancels when we subtract $\mathcal D_{\mathrm{can}}(V)$. Moreover, the columns of $V=\nabla u$ are curl-free and divergence-free, so $r\Phi_r(V)=-V:r\partial_rV$ and $\curl_TV_T=0$. Choosing $\mu=(1/2,0)$ in~\eqref{eq:geometric-physical-coercivity} gives
\begin{equation}
  \label{eq:geometric-harmonic-calibration}
  \begin{aligned}
    &\mathcal E_2(V)+(n-2+2\sigma)r\Phi_r(V)+\tfrac12 R_1(V)-\mathcal D_{\mathrm{can}}(V)\\
    &\qquad=\abs{r\partial_rV-\sigma V}^2+\sigma(1-\sigma)\abs V^2.
  \end{aligned}
\end{equation}
For a nonzero harmonic quadratic homogeneous about $x_0$, we have $r\partial_rV=V$. At $\sigma=1$ the right-hand side of~\eqref{eq:geometric-harmonic-calibration} therefore vanishes even though $\nabla V\ne0$. In the next two sections we treat $p\ne2$ by taking suitable positive multiples of $\mathcal D_{\mathrm{can}}$ and adjusting the coefficients of $R_1$ and $R_2$.

\subsection{Planar equations and systems}
\label{subsec:planar-corrected-flux}

On the circle $\mathcal R(V)$ and $\curl_TV_T$ vanish, so~\eqref{eq:geometric-canonical-ambient} reduces to $\mathcal D_{\mathrm{can}}(V)=\abs{\partial_\varphi V}^2+r\Phi_r(V)$, where the derivative acts on the Cartesian components. We use a positive multiple of this comparison, as permitted by Corollary~\ref{cor:geometric-spherical-comparison}. The radial corrections come from the identities in Section~\ref{sec:Morrey}. The particular rational coefficients below were suggested by numerical experiments.

Recall that $\theta=1/p$, so that~\eqref{eq:range-normalized-weight} gives $z=(1+\abs{1-2\theta})\sigma$.

\begin{proposition}[Admissible weights in the plane]
  \label{prop:planar-corrected-flux}
  Let $n=2$ and $N\ge1$. If $7/6\le p\le7$, $p\ne2$, then every pair $(p,\sigma)$ with
  \begin{align}
    \label{eq:planar-flux-weight}
    0<z\le1+\frac{\abs{1-2\theta}}{200}
  \end{align}
  is admissible. For $2<p\le7$ and $2/5\le z\le1+(1-2\theta)/200$, use the spherical comparison $4\theta(1-\theta)\mathcal D_{\mathrm{can}}(V)$ with radial coefficients
  \begin{align} \label{eq:planar-flux-coefficients}
    \mu_1=\frac12-\frac{1-2\theta}{3}+\frac{z-1}{4(1-\theta)}, \quad
    \mu_2=\frac{2\theta(1-2\theta)\sigma}{3}.
  \end{align}
\end{proposition}

\begin{proof}
  First suppose that $p>2$. Let $J_0(v_1,v_2)=(-v_2,v_1)$ denote counterclockwise rotation by $\pi/2$ in the spatial plane. On matrices, $J_0$ acts on each column separately. At $p=2$ the divergence and curl equations give $r\partial_r V=J_0\partial_\varphi V$. We measure the failure of this relation by $\delta=r\partial_r V-J_0\partial_\varphi V$. For a fixed direction $e=V/\abs V$ at a noncritical point, the equation determines $\delta$ from the projections of the radial and angular derivatives onto $e$. Indeed, the planar divergence and curl formulas and the compatibility equations~\eqref{eq:polarized-constitutive-pair} give
  \begin{align*}
    \delta_r&=-(1-2\theta)(e_r h+e_T j),&\delta_T&=(1-2\theta)(e_T h-e_r j),\\
    h&=e:(r\partial_r V)=r\partial_r\abs V,&j&=e:\partial_\varphi V=\partial_\varphi\abs V,
  \end{align*}
  where $e_T$ and $\delta_T$ denote the components along the unit tangent $J_0\omega$ at the radial direction $\omega$. The two quantities
  \begin{align*}
    x&=\abs{e_r}^2-\abs{e_T}^2,& y&=2e_r\cdot e_T
  \end{align*}
  satisfy $x^2+y^2\le1$. Indeed, since $\abs{e_r}^2+\abs{e_T}^2=1$, we have $1-x^2-y^2=4\bigl(\abs{e_r}^2\abs{e_T}^2-(e_r\cdot e_T)^2\bigr)\ge0$ by Cauchy--Schwarz. For $N=1$ the right-hand side vanishes. For systems the two target vectors can be linearly independent, so the interior of the disk matters as well. The two matrices $e,J_0e$ are orthonormal in the Frobenius inner product. With $g=J_0e:(r\partial_r V)$, the above identities give
  \begin{align*}
    \delta_e&\coloneqq e:\delta=-(1-2\theta)(xh+yj),&
    \delta_{J_0e}&\coloneqq J_0e:\delta=(1-2\theta)(yh-xj),\\
    g&=j+\delta_{J_0e}=j+(1-2\theta)(yh-xj),&
    \abs\delta^2&=(1-2\theta)^2(h^2+j^2).
  \end{align*}
  Here $\partial_\varphi V=-J_0(r\partial_r V-\delta)$ was used in the formula for $g$. By~\eqref{eq:geometric-radial-flux} in the plane, $r\Phi_r(V)=-V:J_0\partial_\varphi V=-\abs V(h-\delta_e)$. Also the stress correction in~\eqref{eq:geometric-radial-correction} is $\mu_2\bigl((1-2\theta)\sigma+(1+\sigma)x\bigr)\abs V^2$.

  Set $d=4\theta(1-\theta)$ and let $\perp$ denote orthogonal projection onto $\{e,J_0e\}^\perp$ in the Frobenius inner product. For any $N$, completing the square in~\eqref{eq:geometric-physical-coercivity} gives
  \begin{gather}
    \label{eq:planar-flux-square}
    \begin{aligned}
      &\mathcal E_p(V)+2\sigma r\Phi_r(V)+R_\mu(V)-d\mathcal D_{\mathrm{can}}(V)\\
      &\qquad=(2-d)\left|(r\partial_r V)_\perp-\frac{1-d}{2-d}\delta_\perp\right|^2+P(h,j,\abs V),
    \end{aligned}\\
    \begin{aligned}
      P(h,j,c)&\coloneqq (2-d)(h^2+g^2)-2(1-d)(h\delta_e+g\delta_{J_0e})\\
      &\quad-(1-2\theta)^2\left(d+\frac{(1-d)^2}{2-d}(1-x^2-y^2)\right)(h^2+j^2)\\
      &\quad-(2\sigma-d+2\mu_1)ch+(2\sigma-d)c\delta_e\\
      &\quad+\left(2\mu_1\sigma+\mu_2\bigl((1-2\theta)\sigma+(1+\sigma)x\bigr)\right)c^2.
    \end{aligned}\notag
  \end{gather}
  Indeed, $\abs{\delta_\perp}^2=(1-2\theta)^2(1-x^2-y^2)(h^2+j^2)$, and the complementary square comes from $\abs{r\partial_r V}^2+(1-d)\abs{r\partial_r V-\delta}^2-\abs\delta^2$. If $P$ is positive definite for every $(x,y)$ in the closed unit disk, it controls $h,j,\abs V$ uniformly on the disk. Since $\abs\delta^2=(1-2\theta)^2(h^2+j^2)$, the square in~\eqref{eq:planar-flux-square} then controls $(r\partial_r V)_\perp$. Together with the formulas for $g$ and $\partial_\varphi V=-J_0(r\partial_r V-\delta)$, this bounds $\abs V^2+\abs{r\partial_r V}^2+\abs{\partial_\varphi V}^2=\abs V^2+r^2\abs{\nabla V}^2$.

  To prove positivity for the coefficients~\eqref{eq:planar-flux-coefficients}, multiply the symmetric matrix of $P$ by the positive factor $24(1-\theta)^2(2-d)$. It suffices to bound its three leading principal minors from below. They are even in $y$, so we may put $y^2=(1-x^2)v$ with $0\le v\le1$. Writing $z=2/5+\bigl(3/5+(1-2\theta)/200\bigr)t$ with $0\le t\le1$ takes the remaining parameters to the box $1/7\le\theta\le1/2$, $-1\le x\le1$, $0\le t,v\le1$.

  Each minor is at least $(1-2\theta)/1000$ on this box. To see how the bound is verified, recall that on a box the Bernstein basis functions are nonnegative and sum to one. The value of a polynomial is therefore a weighted average of its Bernstein coefficients there. The supplementary program \texttt{verify\_single\_planar\_flux.py} uses $1-2\theta$ as its polynomial variable, subtracts $(1-2\theta)/1000$ from each minor and checks nonnegativity of the coefficients after rational midpoint subdivision. This gives strict positivity for $p>2$, allowing degeneration at $p=2$. Proposition~\ref{prop:geometric-pointwise-criterion} now gives admissibility down to $z=2/5$.

  For $0<z\le2/5$ we use the elementary criterion~\eqref{eq:geometric-elementary-absorption} with the universal constant $K=(1-2\theta)^2$. At $z=2/5$ the criterion simplifies to $(4-5\theta)^2>(1-2\theta)^2\bigl(25(1-\theta)^2+1\bigr)$ for $1/7\le\theta\le1/2$, which the same program verifies. This covers the remaining weights for $p>2$.

  For $p<2$ we use planar conjugacy. Each column of $A(\nabla u)$ is divergence-free, so its rotation by $J_0$ is curl-free. Locally we can therefore choose $\widetilde u$ with $\nabla\widetilde u=J_0A(\nabla u)$. Then $A_{p'}(\nabla\widetilde u)=J_0\nabla u$ is divergence-free, so $\widetilde u$ is $p'$-harmonic. Its energetic field is $J_0V$. The pointwise compatibility and distributional Hodge and stress identities for this field therefore hold on the whole domain by locality; a global conjugate is not needed for the annular estimate. The preceding argument for $p'$ applies with the same $\sigma$, since $z=(1+\abs{1-2\theta})\sigma$ is unchanged. The norms in the admissibility estimate are invariant under the constant quarter-turn. This proves~\eqref{eq:planar-flux-weight} on the claimed subquadratic range.
\end{proof}

Working on the whole disk $x^2+y^2\le1$ gives a common proof for scalar equations and systems. In the scalar case it yields the stated range without nonlinear angular straightening.

\subsection{Canonical scalar comparisons in higher dimensions}
\label{subsec:scalar-canonical-flux}

By Corollary~\ref{cor:geometric-spherical-comparison}, $d\lambda^{(n)}$ satisfies~\eqref{eq:geometric-flexible-spectral-test} for every $d>0$. For scalar solutions, substituting~\eqref{eq:geometric-canonical-ambient} into the left-hand side of~\eqref{eq:geometric-physical-coercivity} gives
\begin{equation}
  \label{eq:scalar-canonical-flux-density}
  \begin{aligned}
    &\mathcal E_p(V)+(n-2+2\sigma)r\Phi_r(V)+R_\mu(V)-d\mathcal D_{\mathrm{can}}(V)\\
    &\quad=d\abs{r\partial_rV}^2+(1-d)r^2\abs{\nabla V}^2-(1-2\theta)^2r^2\abs{\nabla\abs V}^2\\
    &\qquad+d\abs{\curl_TV_T}^2+\bigl(n-2+2\sigma-(n-1)d\bigr)r\Phi_r(V)\\
    &\qquad+2\mu_1(\sigma\abs V^2-V\cdot r\partial_rV)
    +\mu_2\bigl((n+2\sigma)\abs{V_r}^2-(1+2\theta\sigma)\abs V^2\bigr).
  \end{aligned}
\end{equation}
Write $r\Phi_r(V)$ as $-V\cdot r\partial_rV$ plus the error in the harmonic identity. The coefficient of $V\cdot r\partial_rV$ is then $-\bigl(n-2+2\sigma-(n-1)d+2\mu_1\bigr)$. Choosing $2\mu_1=(n-1)d-(n-2)$ makes this coefficient $-2\sigma$, as in the square in~\eqref{eq:geometric-harmonic-calibration}. The coefficient $\mu_2$ remains free to adjust the relative weights of $\abs{V_r}^2$ and $\abs{V_T}^2$.

\begin{lemma}[Scalar block reduction]
  \label{lem:scalar-flux-blocks}
  Assume $n\ge3$ and $N=1$. At a noncritical point let $e=V/\abs V$ and use a frame with $e=e_1$ and $\omega=t e_1+s_0e_2$, $t^2+s_0^2=1$. The matrix $r\nabla V$ has the form
  \begin{align*}
    r\nabla V=\begin{pmatrix}g&2\theta h&2\theta w^\mathsf T\\h&k&v^\mathsf T\\w&v&B\end{pmatrix},\qquad
    \trace B=-2(1-\theta)g-k,
  \end{align*}
  where derivative directions index rows, that is, $(\nabla V)_{ij}=\partial_i V_j$, and $B$ is a symmetric $(n-2)\times(n-2)$ matrix. The density~\eqref{eq:scalar-canonical-flux-density} splits into a quadratic form in $(g,h,k,\abs V)$, identical two-dimensional forms in $(w_i,v_i)$, and $(1-d)\abs{B^\circ}^2$. Here $B^\circ$ is the trace-free part of $B$.
\end{lemma}

\begin{proof}
  The block form follows from differentiating $V$ and from~\eqref{eq:geometric-scalar-jet-diagonal}; the first column is the gradient of the magnitude, multiplied by $r$. Directly from the compatibility relations and the Hodge flux formula,
  \begin{align*}
    r\nabla\abs V&=(g,h,w^\mathsf T)^\mathsf T,\\
    r\Phi_r(V)&=-2\abs V\bigl((1-\theta)tg+\theta s_0h\bigr),\\
    \abs{\curl_TV_T}^2&=(1-2\theta)^2s_0^2\abs w^2.
  \end{align*}
  Since $r\partial_rV=(r\nabla V)^\mathsf T\omega$, we have
  \begin{align*}
    r\partial_rV&=\begin{pmatrix}tg+s_0h\\2\theta th+s_0k\\2\theta tw+s_0v\end{pmatrix}.
  \end{align*}
  Write $\abs B^2=\abs{B^\circ}^2+\bigl(2(1-\theta)g+k\bigr)^2/(n-2)$ and substitute in~\eqref{eq:scalar-canonical-flux-density}. The stated splitting follows, including the trace-free term. The decomposition thus includes all entries in rows or columns $3,\ldots,n$. The essential block sizes are independent of $n$.
\end{proof}

\begin{proposition}[Simple coefficient choices in the scalar case]
  \label{prop:scalar-canonical-flux}
  Let $N=1$ and $p\ne2$. In both dimensions we use the spherical comparison $d\mathcal D_{\mathrm{can}}(V)$. In dimension three, for $3/2\le p\le3$, every $0<z\le1+\abs{1-2\theta}/25$ is admissible. Choose
  \begin{align}
    \label{eq:scalar-canonical-three-coefficients}
    d&=1-\frac{\abs{1-2\theta}}4,\qquad \mu_1=\frac12-\frac{\abs{1-2\theta}}4,\\
    \mu_2&=(1-2\theta)\left(\frac25-\frac{\abs{1-2\theta}}2+\frac{1-2\theta}{10}\right).\notag
  \end{align}
  These coefficients suffice in the stated $z$-range whenever $\sigma\ge1-\frac32\abs{1-2\theta}$. In dimension four, for $200/101\le p\le25/12$, every $0<z\le1+\abs{1-2\theta}/10000$ is admissible. For $\sigma\ge1-2\abs{1-2\theta}$ in this $z$-range, take $\mu_1=(1-3(1-d))/2$, with
  \begin{align*}
    p<2:\quad d&=1-\tfrac{41}{200}\abs{1-2\theta},&
    \mu_2&=(1-2\theta)\bigl(\tfrac{359}{1000}-\tfrac{17}{20}\abs{1-2\theta}\bigr),\\
    p>2:\quad d&=1-\tfrac{9}{40}\abs{1-2\theta},&
    \mu_2&=(1-2\theta)\bigl(\tfrac{43}{100}-\tfrac{17}{20}\abs{1-2\theta}\bigr).
  \end{align*}
\end{proposition}

\begin{proof}
  For each fixed $p$, the coefficients are independent of $\sigma$ and the density~\eqref{eq:scalar-canonical-flux-density} is affine in $\sigma$. For each fixed jet, the density at an intermediate weight is a convex combination of its values at the two endpoints. It therefore suffices to check those endpoints. Lemma~\ref{lem:scalar-flux-blocks} reduces the verification to leading principal minors of the $4\times4$ and $2\times2$ blocks. The trace-free term has positive coefficient $1-d$. After multiplying each matrix by $1+\abs{1-2\theta}>0$, the minors are even in $t,s_0$. Substituting $s_0^2=1-t^2$ gives polynomials in $\abs{1-2\theta}$ and $t^2$ on each side of $p=2$. The supplementary programs \texttt{verify\_n3.py} and \texttt{verify\_n4.py} remove the exact powers of $\abs{1-2\theta}$ from these minors and verify that the remaining polynomials are at least $(1-2\theta)^4/10^8$ by exact rational Bernstein coefficients. In dimension three the verification covers $0\le\abs{1-2\theta}\le1/3$. In dimension four the upper endpoint is $1/100$ for $p<2$ and $1/25$ for $p>2$. This gives strict coercivity for every $p\ne2$ in the stated intervals, including all angles. The same programs verify the elementary low-weight condition at $\sigma=1-\frac32\abs{1-2\theta}$ in dimension three and $\sigma=1-2\abs{1-2\theta}$ in dimension four, and hence at all smaller positive weights. Combining the two estimates proves the assertion.
\end{proof}

\subsection{An explicit flexible comparison in dimension three}
\label{subsec:geometric-explicit-certificate}

Consider the scalar equation in dimension three with $18/5\le p\le51/10$. For each such $p$ the elementary estimate covers $0<z\le3/10$. We shall choose a spherical comparison that works from $z=3/10$ up to $z=101/100$. The two estimates then cover every weight up to a value strictly above the regularity threshold $z=1$. Here we can keep the first five angular numerators constant and take the other two affine in $z$.

\begin{proposition}[A compact flexible comparison]
  \label{prop:geometric-five-current-band}
  Let $n=3$, $N=1$ and $18/5\le p\le51/10$. Every pair $(p,\sigma)$ with $0<z\le101/100$ is admissible. For $3/10\le z\le101/100$ use
  \begin{align}
    \label{eq:geometric-five-current-Q}
    L_*&=99-36z,\\
    \mu_1&=\frac{13z+3+\theta(34z-1)}{L_*},\qquad \mu_2=\frac{34z-1}{L_*},\notag\\
    L_*\lambda&=(200,66,40,27,129,-61-4z,30z-85).\notag
  \end{align}
\end{proposition}

\begin{proof}
  To check the spherical condition, we multiply the matrix in~\eqref{eq:geometric-flexible-spectral-test} by $L_*$, which is positive throughout the rectangle. The resulting determinant is
  \begin{align*}
    P(L)&=(200+40L)(66+27L)-129^2L=1080L^2-8601L+13200.
  \end{align*}
  Since $P(2)=318$, $P(6)=474$ and $P'(6)=4359$, Lemma~\ref{lem:geometric-finite-spherical-test} with $n=3$ gives~\eqref{eq:geometric-flexible-spectral-test}.

  For the pointwise inequality we multiply by $L_*$ and use the full scalar jet of Section~\ref{subsec:geometric-physical-jets}. The program \texttt{verify\_flux\_data.py} checks positive definiteness of the blocks of sizes four and two for all angles and throughout the parameter rectangle. It uses the matrix version of the Bernstein argument above. On each subbox the matrix is a weighted average of positive definite coefficient matrices.

  It remains to reach the lower end of the rectangle from the small weights. At $z=3/10$ we have $\sigma=3p/(20(p-1))$, so the elementary condition~\eqref{eq:geometric-elementary-absorption} becomes $(p^2+4)(1-\sigma)^2>(p-2)^2(2+\sigma^2)$. The same program verifies this polynomial inequality after clearing denominators for $18/5\le p\le51/10$. Lemma~\ref{lem:geometric-hodge-seed} thus covers $0<z\le3/10$, and the comparison just proved covers $3/10\le z\le101/100$.
\end{proof}

At $z=1$ the radial coefficients in this example are $\mu_2=11/21$ and $\mu_1=16/63+(11/21)\theta$. Throughout the rectangle the matrices in~\eqref{eq:geometric-flexible-spectral-test} are positive definite at both $L=2$ and $L=6$. Thus the spherical inequality is strict even for the nonzero fields that give equality in Corollary~\ref{cor:geometric-spherical-comparison}. Away from $p=2$ we can use this extra freedom in the choice of $\lambda$ to improve the pointwise estimate~\eqref{eq:geometric-physical-coercivity}.

\subsection{Certified connected intervals}
\label{subsec:geometric-fixed-certificates}

Each row of Table~\ref{tab:geometric-certified-weights} works as in Proposition~\ref{prop:geometric-five-current-band}. Fix $p$ in the indicated interval. The elementary estimate reaches the initial $z$ in the third column, and the spherical and pointwise inequalities cover the weights from there to the terminal $z_*$ in the fourth column. To specify the comparison on each rectangle, write
\begin{align}
  \label{eq:flux-certificate-data}
  \mu_1&=\frac{M_1+\theta M_2}{L_*},& \mu_2&=\frac{M_2}{L_*},\\
  \lambda_i&=\frac{\Lambda_i}{L_*},& &1\le i\le7.\notag
\end{align}
Here $\Lambda_1,\ldots,\Lambda_5$ are constant on each rectangle. The five entries of the endpoint rows are
\begin{align*}
  (L_*,M_1,M_2,\Lambda_6,\Lambda_7).
\end{align*}
The supplementary data specify these five entries by rational values at the endpoints. We interpolate linearly in $z$ and, where the endpoint values also depend on $p$, linearly in $p$ as well. Thus $L_*$ is a weighted average of its vertex values with nonnegative weights summing to one. Positivity at the vertices gives $L_*>0$ throughout the rectangle. A common positive scaling of all ten entries leaves the coefficients $\mu,\lambda$ unchanged.

\begin{table}[htbp]
  \centering
  \small
  \begin{tabular}{@{}c c c c@{}}
    \hline
    $n$ ($N=1$)& $p$ & initial $z$ & terminal $z_*$\\
    \hline
    3 & $[4/3,7/5]$ & $3/10$ & $1001/1000$\\
    3 & $[7/5,3/2]$ & $3/10$ & $101/100$\\
    3 & $[3,18/5]$ & $3/10$ & $101/100$\\
    3 & $[18/5,51/10]$ & $3/10$ & $101/100$\\
    3 & $[51/10,11/2]$ & $1/10$ & $101/100$\\
    3 & $[11/2,23/4]$ & $1/20$ & $1001/1000$\\
    4 & $[25/12,21/10]$ & $3/4$ & $10001/10000$\\
    4 & $[21/10,11/5]$ & $7/10$ & $10001/10000$\\
    4 & $[11/5,23/10]$ & $3/5$ & $10001/10000$\\
    4 & $[23/10,12/5]$ & $7/10$ & $10001/10000$\\
    \hline
  \end{tabular}
  \caption{Additional exact scalar certificates with constant numerators $\Lambda_1,\ldots,\Lambda_5$ for the first five spherical coefficients in the representation~\eqref{eq:flux-certificate-data}. The inequality in Lemma~\ref{lem:geometric-hodge-seed} covers all positive weights below the initial $z$ in each row. The compact example of Proposition~\ref{prop:geometric-five-current-band} is included for completeness.}
  \label{tab:geometric-certified-weights}
\end{table}

\begin{proof}[Proof of Theorem~\ref{thm:connected-current-weights}]
  The planar statement is Proposition~\ref{prop:planar-corrected-flux}. The intervals containing $p=2$ (with $p=2$ excluded from the strict jet estimate) are supplied by Proposition~\ref{prop:scalar-canonical-flux}. The other intervals are precisely the rectangles in Table~\ref{tab:geometric-certified-weights}. For clarity, we describe the exact verification of their data.

  To verify the spherical condition~\eqref{eq:geometric-flexible-spectral-test}, we apply Lemma~\ref{lem:geometric-finite-spherical-test} whenever possible. Otherwise, we check $P(L_j)\ge0$ at successive spherical eigenvalues up to and including the first $L_j$ with $P'(L_j)\ge0$. By convexity, $P$ is then nondecreasing on $[L_j,\infty)$.

  For the pointwise inequality we impose the scalar Hessian constraint~\eqref{eq:geometric-scalar-jet-diagonal}. We replace the normalized amplitude $1$ by a scalar variable, so that the density is a quadratic form in this variable and the $n(n+1)/2-1$ independent Hessian entries. This gives matrices of sizes six and ten in dimensions three and four, respectively. As in Lemma~\ref{lem:scalar-flux-blocks}, orthogonal invariance in the complement of the plane spanned by $e,\omega$ gives a four-dimensional block and copies of a two-dimensional block. In dimension four there is also a scalar coefficient on the two-dimensional space of trace-free complementary Hessians. The supplement constructs these blocks directly from the left-hand side of~\eqref{eq:geometric-physical-coercivity}.

  We clear the positive parameter denominators by multiplying by $pL_*$ and, when $p>2$, also by $p-1$. After the angular substitution~\eqref{eq:geometric-rational-angle} and multiplication by the positive angular denominator, the entries are polynomial in $(p,z,\xi)$. As in the preceding example, the program checks positive definiteness of the Bernstein coefficient matrices on a finite rational subdivision. Finally, it verifies the scalar inequality in Lemma~\ref{lem:geometric-hodge-seed} at the initial weight uniformly in $p$, again by exact Bernstein coefficients. This gives the full interval $0<z\le z_*$ for each $p$ in the row. All sign tests use integer or rational arithmetic.

  The $p$-intervals in the table meet the canonical intervals and one another at their endpoints. Hence the coverage is connected as asserted. At $p=2$ we use classical harmonic regularity, rather than a strict coercivity certificate at the resonant weight.
\end{proof}

\subsection{Quantitative profiles and the regularity thresholds}
\label{subsec:geometric-numerical-profiles}

By~\eqref{eq:range-normalized-weight}, we have $2\theta(1-\theta)\sigma=z\min\{\theta,1-\theta\}$. The preceding exact certificates therefore give the lower bound $\tau(n,N;\theta)\ge z_*\min\{\theta,1-\theta\}$ wherever they apply, by the continuation and homogeneity-transfer argument below. Elsewhere we retain the elementary profile~\eqref{eq:geometric-elementary-tau}. Figure~\ref{fig:geometric-numerical-tau-theta} includes $(n,N)=(2,2)$, as the planar certificate holds for every $N\ge1$. In addition to the certified intervals and the elementary lower bounds, the figure displays the numerical candidates described below. The two reference thresholds are $\min\{\theta,1-\theta\}$ for the gradient/stress and $2\theta(1-\theta)$ for the energetic gradient. A planar scalar solution $u$ gives a solution $U(x)=(u(x_1,x_2),0,\ldots,0)$ in any spatial dimension $n\ge2$ and target dimension $N\ge1$, with the same critical-point decay exponent. The planar scalar Iwaniec--Manfredi exponent therefore gives the upper bound
\begin{align}
  \label{eq:geometric-universal-planar-upper}
  \tau(n,N;\theta)&\le\frac{1+\sqrt{1+12\theta(1-\theta)}}6.
\end{align}
We do not seek to recover this sharp scalar planar curve with the present elementary radial corrections.

For fixed $p,\sigma,n,N$, choosing the coefficients amounts to a semidefinite feasibility problem with a continuous angular parameter.

\paragraph{\textbf{Numerical profiles.}} Both searches vary the radial coefficients $\mu\in\RR^2$ in~\eqref{eq:geometric-radial-correction}. The full search varies all seven spherical coefficients in~\eqref{eq:geometric-flexible-comparison}, while the restricted search fixes $\lambda_6=\lambda_7=0$. At each sampled $\theta$ and trial weight, a linear program proposes coefficients and a coercivity bound $\kappa$. The reported pointwise margin is the smallest eigenvalue found on the angular grids and may lie below $\kappa$. At an angle where the smallest eigenvalue of a block $M$ is too small, a corresponding unit eigenvector $v$ gives the linear constraint $v^\mathsf{T}Mv\ge\kappa$ for the next step.

For the spherical test, the determinant is quadratic in $L$. Since $\lambda_3,\lambda_4>0$, we test the spherical matrix at the first eigenvalue and at the eigenvalues on either side of the vertex when it lies in the spectral range. We also sample weights between the elementary starting value and the trial weight. The interval bounds proved above require positivity for every angle and every intermediate weight. In the plane the profiles for $p<2$ follow by conjugacy as in Proposition~\ref{prop:planar-corrected-flux}.

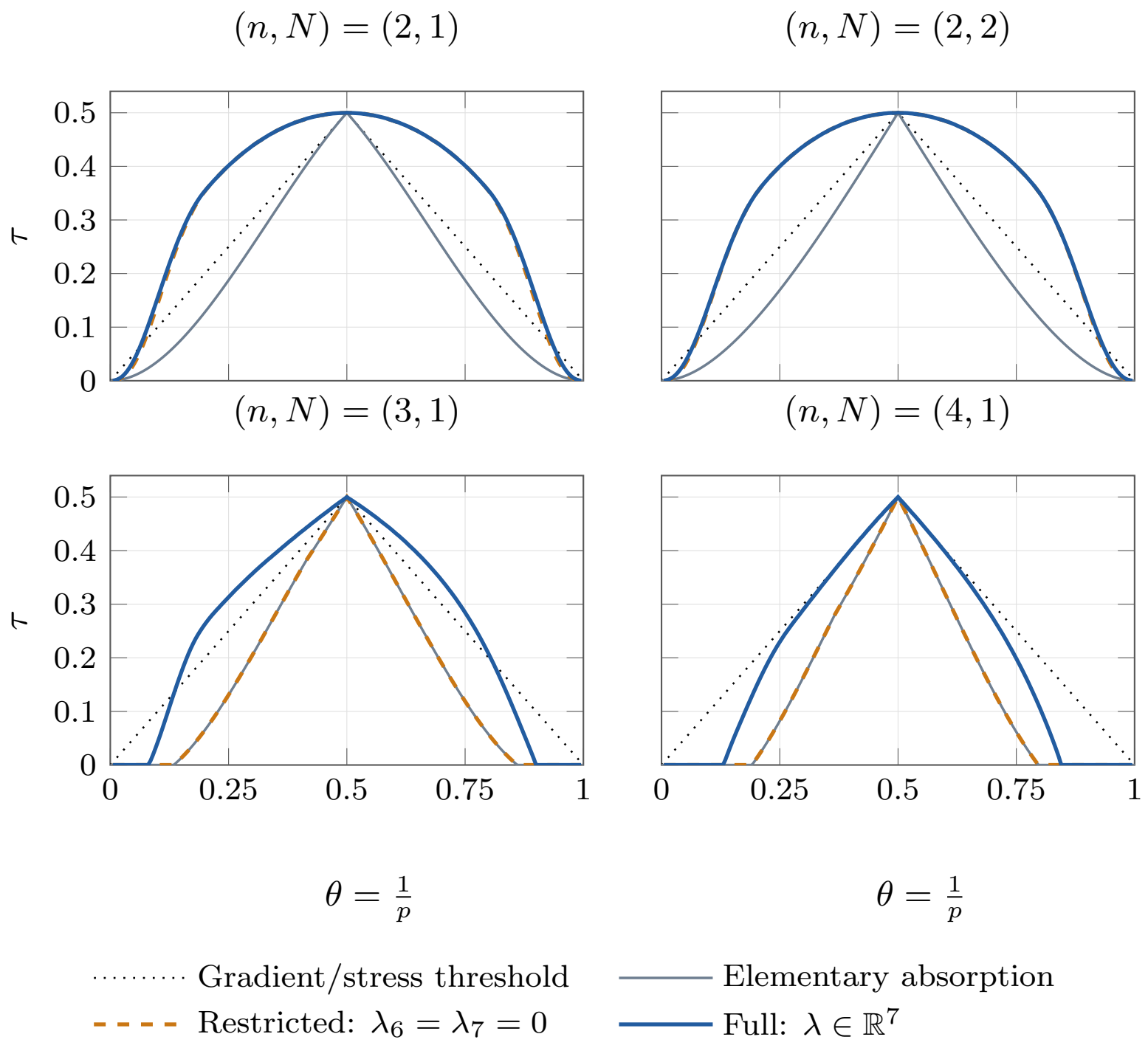
\begin{figure}[htbp]
  \centering
  \begin{tikzpicture}
    \HidePlotKeys
    \begin{groupplot}[
      tau/profile axis,
      group style={group name=tau-compare,group size=2 by 2,horizontal sep=.7cm,vertical sep=.85cm,
        xlabels at=edge bottom,xticklabels at=edge bottom,
        ylabels at=edge left,yticklabels at=edge left},
    ]
      \nextgroupplot[title={$(n,N)=(2,1)$},legend to name=tau-comparison-legend]
        \addplot[tau/C1,domain=0:1,samples=201]{min(x,1-x)};
        \addlegendentry{Gradient/stress threshold}
        \addplot[tau/elementary,domain=0:1,samples=401]{tauel(x,Kscalar(x,2),2)};
        \addlegendentry{Elementary absorption}
        \addplot[tau/restricted] table[col sep=comma,x=theta,y=tau_restricted]{csv/tau_flux_compare_n2_N1.csv};
        \addlegendentry{Restricted: $\lambda_6=\lambda_7=0$}
        \addplot[tau/full] table[col sep=comma,x=theta,y=tau_full]{csv/tau_flux_compare_n2_N1.csv};
        \addlegendentry{Full: $\lambda\in\RR^7$}
      \nextgroupplot[title={$(n,N)=(2,2)$}]
        \addplot[tau/C1,domain=0:1,samples=201]{min(x,1-x)};
        \addplot[tau/elementary,domain=0:1,samples=401]{tauel(x,Kuniv(x),2)};
        \addplot[tau/restricted] table[col sep=comma,x=theta,y=tau_restricted]{csv/tau_flux_compare_n2_N2.csv};
        \addplot[tau/full] table[col sep=comma,x=theta,y=tau_full]{csv/tau_flux_compare_n2_N2.csv};
      \nextgroupplot[title={$(n,N)=(3,1)$}]
        \addplot[tau/C1,domain=0:1,samples=201]{min(x,1-x)};
        \addplot[tau/elementary,domain=0:1,samples=401]{tauel(x,Kscalar(x,3),3)};
        \addplot[tau/restricted] table[col sep=comma,x=theta,y=tau_restricted]{csv/tau_flux_compare_n3_N1.csv};
        \addplot[tau/full] table[col sep=comma,x=theta,y=tau_full]{csv/tau_flux_compare_n3_N1.csv};
      \nextgroupplot[title={$(n,N)=(4,1)$}]
        \addplot[tau/C1,domain=0:1,samples=201]{min(x,1-x)};
        \addplot[tau/elementary,domain=0:1,samples=401]{tauel(x,Kscalar(x,4),4)};
        \addplot[tau/restricted] table[col sep=comma,x=theta,y=tau_restricted]{csv/tau_flux_compare_n4_N1.csv};
        \addplot[tau/full] table[col sep=comma,x=theta,y=tau_full]{csv/tau_flux_compare_n4_N1.csv};
    \end{groupplot}
  \end{tikzpicture}
  \par\smallskip
  \pgfplotslegendfromname{tau-comparison-legend}
  \caption{Comparison of the restricted and full spherical families, with the two radial coefficients in~\eqref{eq:geometric-radial-correction} free in both searches. The restricted choice $\lambda_6=\lambda_7=0$ has seven total coefficients, while the full family has nine (the Ricci correction vanishes identically in dimension two). The two numerical profiles are evaluated at the same sampled values of $\theta$. Each curve takes the elementary value wherever its own search finds no improvement. These profiles are exploratory, not certified bounds or optimality results.}
  \label{fig:angular-corrections}
\end{figure}

\paragraph{\textbf{Influence of the angular corrections.}} In the two planar plots of Figure~\ref{fig:angular-corrections}, setting $\lambda_6=\lambda_7=0$ makes little difference to the numerical profiles. In dimensions three and four the search reaches substantially larger weights when these coefficients are free. By Lemma~\ref{lem:geometric-vanishing-spherical-integrals}, the corresponding terms integrate to zero on the sphere, so varying their coefficients preserves the spherical inequality. Their contribution is to the pointwise estimate, where they change the quadratic form on jets satisfying the equation. In dimension two the Ricci correction vanishes identically.

\paragraph{\textbf{Reproducibility.}}
The Python scripts and rational data used in the exact
verifications of this section are included as ancillary
files on the arXiv page of this paper. All certificates,
including those for every row of
Table~\ref{tab:geometric-certified-weights}, can be
verified by running \texttt{python3 replay\_all.py}
from the \texttt{anc} directory. Detailed instructions
are provided in \texttt{README.txt}.

The numerical search implemented in
\texttt{scan\_flux.py} produces the exploratory profiles
in Figures~\ref{fig:main-results}
and~\ref{fig:angular-corrections} and plays no role
in the proofs. The shooting data in
Figure~\ref{fig:3d4d} concern the homogeneity of scalar
examples.


\section{Regularity of nonlinear gradients}
\label{sec:regularity}

We now pass from the weighted Caccioppoli estimates of Section~\ref{sec:Morrey} to quantitative regularity estimates. The argument has two steps. First we remove the weighted-integrability assumption at critical points by increasing the weight in finitely many steps. Then we transfer the resulting decay to estimates on arbitrary interior balls. Only the energetic gradient $V=V(\nabla u)$ is used in the weighted estimates. The final change of homogeneity is independent of how the weighted Caccioppoli estimate is obtained.

Throughout this section, $u\in W^{1,p}_{\loc}(\Omega;\RRN)$ is $p$-harmonic, $V=V(\nabla u)$, and $\mathcal C(u)=\{x\in\Omega:\nabla u(x)=0\}$. All constants are independent of the solution and the balls, unless indicated otherwise.

\subsection{Classical local estimates}
\label{sec:background}

We recall the quantitative local estimates that will be used below.

\begin{proposition}[Classical local estimates]
  \label{prop:background}
  There is $\alpha_0=\alpha_0(n,N,p)\in(0,1)$ such that for every $q>0$ and $B_{2R}\Subset\Omega$,
  \begin{align}
    \label{eq:background-estimate}
    \norm{\nabla u}_{L^\infty(B_R)}+R^{\alpha_0}[\nabla u]_{C^{0,\alpha_0}(B_R)}
    &\le C\left(\fint_{B_{2R}}\abs{\nabla u}^q\,dx\right)^{1/q}.
  \end{align}
  Moreover, $V\in W^{1,2}_{\loc}(\Omega;\RRnN)$ and $u$ is smooth on $\Omega\setminus\mathcal C(u)$. If $B_{2r}(y)\Subset\Omega$ and $0<\Lambda/2\le\abs{\nabla u}\le2\Lambda$ on $B_{2r}(y)$, then
  \begin{align}
    \label{eq:nondegenerate-estimate}
    r\norm{\nabla^2u}_{L^\infty(B_r(y))}+r^2\norm{\nabla^3u}_{L^\infty(B_r(y))}&\le C\Lambda.
  \end{align}
\end{proposition}

The case $q=p$ of~\eqref{eq:background-estimate} and the assertion $V\in W^{1,2}_{\loc}$ follow from~\cite{DieningEttwein2008,DieningStroffoliniVerde2009}. For $q\ge p$ use H\"older's inequality; for $0<q<p$, interpolate the local supremum estimate on nested balls (see~\cite[Lemma~6.1]{Giusti2003}) and then apply the H\"older estimate on an intermediate ball. The estimates in~\eqref{eq:nondegenerate-estimate} follow by scaling to $r=\Lambda=1$. The differentiated system has uniformly elliptic H\"older continuous coefficients by~\eqref{eq:background-estimate}; the interior Schauder estimate, followed by differentiation and a further interior estimate, gives the two displayed bounds. In particular, with $\nu>0$,
\begin{align}
  \label{eq:nondegenerate-Z-estimates}
  r\norm{\nabla Z_\nu(\nabla u)}_{L^\infty(B_r(y))}+r^2\norm{\nabla^2[Z_\nu(\nabla u)]}_{L^\infty(B_r(y))}&\le C(\nu)\Lambda^\nu.
\end{align}

At a critical point the size and oscillation of a nonlinear gradient are comparable. We state the result for $Z_s(\nabla u)$ with arbitrary $s>0$, since it is useful for the estimates in terms of oscillation.

\begin{lemma}[Size and oscillation at critical points]
  \label{lem:critical-oscillation-Zs}
  Let $s>0$, $x_0\in\mathcal C(u)$ and $B_{2R}=B_{2R}(x_0)\Subset\Omega$. Then
  \begin{align*}
    \fint_{B_{2R}}\abs{Z_s(\nabla u)}^2\,dx&\le C\fint_{B_{2R}}\abs{Z_s(\nabla u)-\mean{Z_s(\nabla u)}_{B_{2R}}}^2\,dx.
  \end{align*}
\end{lemma}
\begin{proof}
  By scaling in $x$ and $u$, assume that $R=1$ and the left-hand side is one. By~\eqref{eq:background-estimate} with $q=2s$ and $\nabla u(x_0)=0$, there is $\rho\in(0,1)$ depending only on the parameters such that $\abs{Z_s(\nabla u)}\le1/4$ on $B_\rho(x_0)$. If the norm of the mean on $B_2$ is at most $1/2$, the variance is at least $3/4$. Otherwise the distance from the mean is at least $1/4$ throughout $B_\rho$, so the variance is at least $16^{-1}(\rho/2)^n$. Both estimates give the assertion.
\end{proof}

\subsection{Increasing the weight at critical points}
\label{sec:initial-integrability}
\label{sec:weight-continuation}

For balls centered at a critical point $x_0$, write $r=\abs{x-x_0}$ and $\zeta_t=r^{2-n-2t}$. The H\"older estimate~\eqref{eq:background-estimate} implies $\abs V\le C r^{p\alpha_0/2}$ locally about $x_0$. Consequently,
\begin{align}
  \label{eq:weighted-seed}
  \int_{B_R(x_0)}\frac{\zeta_t}{r^2}\abs V^2\,dx<\infty
  \qquad\text{if }0<t<p\alpha_0/2.
\end{align}
This is the only initial weighted integrability we need.

\begin{lemma}[Stability of admissibility]
  \label{lem:admissibility-open}
  If $(p,t)$ is admissible with constant $C_t$ in~\eqref{eq:admissible-weighted-cacc}, then $(p,t+h)$ is admissible with constant $4C_t$ whenever $t+h>0$ and $2C_t h^2\le 1/2$.
\end{lemma}
\begin{proof}
  Apply~\eqref{eq:admissible-weighted-cacc} at $t$ to $r^{-h}\eta$ with a radial cutoff $\eta$ supported away from $x_0$. Since $\zeta_{t+h}=r^{-2h}\zeta_t$ and $\abs{\nabla(r^{-h}\eta)}^2\le 2r^{-2h}(\abs{\nabla\eta}^2+h^2r^{-2}\eta^2)$, we obtain
  \begin{align*}
    \int\zeta_{t+h}\eta^2\left(\abs{\nabla V}^2+\frac{\abs V^2}{r^2}\right)\,dx
    &\le2C_t\int\zeta_{t+h}\abs{\nabla\eta}^2\abs V^2\,dx\\
    &\quad+2C_t h^2\int\frac{\zeta_{t+h}}{r^2}\eta^2\abs V^2\,dx.
  \end{align*}
  The last term is absorbed into the left-hand side.
\end{proof}

\begin{proposition}[Weighted estimates at critical points]
  \label{thm:weighted-bootstrap}
  Suppose that $(p,t)$ is admissible for every $0<t\le\sigma$. Then there is $\varepsilon>0$ such that, for every $0<t\le\sigma+\varepsilon$, every $x_0\in\mathcal C(u)$, every $B_{2R}=B_{2R}(x_0)\Subset\Omega$ and every $0<\rho\le R$,
  \begin{align}
    \label{eq:C}
    \int_{B_R}\zeta_t\left(\abs{\nabla V}^2+\frac{\abs V^2}{r^2}\right)\,dx&\le C R^{-2t}\fint_{B_{2R}}\abs{V-\mean{V}_{B_{2R}}}^2\,dx,\\
    \label{eq:critical-average-Zs}
    \fint_{B_\rho}\abs V^2\,dx&\le C\left(\frac\rho R\right)^{2t}\fint_{B_{2R}}\abs{V-\mean{V}_{B_{2R}}}^2\,dx,\\
    \label{eq:critical-sup-Zs}
    \sup_{B_\rho}\abs V&\le C\left(\frac\rho R\right)^t\left(\fint_{B_{2R}}\abs{V-\mean{V}_{B_{2R}}}^2\,dx\right)^{1/2}.
  \end{align}
  The constants depend only on $n,N,p,t$ and the admissibility constants; they may be chosen locally uniformly along the positive weight interval.
\end{proposition}

\begin{proof}
  By Lemma~\ref{lem:admissibility-open}, all weights up to $\sigma+\varepsilon$ are admissible for some $\varepsilon>0$. Furthermore, on each compact subinterval of the positive admissible weights their Caccioppoli constants can be bounded uniformly: cover the interval by finitely many of the open intervals supplied by the lemma.

  To increase the weight, suppose that $M_t(R)<\infty$, where $M_t(\rho)=\int_{B_\rho}\zeta_t r^{-2}\abs V^2\,dx$. The integral is then also finite on $B_{2R}$, since the weight is bounded away from the center and $V$ is locally bounded. By Lemma~\ref{lem:critical-cutoff-removal}, the weighted Caccioppoli inequality can be used with a radial cutoff equal to one on $B_\rho$, supported in $B_{2\rho}$ and satisfying $\abs{\nabla\eta}\le C/\rho$. Dropping its derivative term, we obtain
  \begin{align*}
    M_t(\rho)&\le C\bigl(M_t(2\rho)-M_t(\rho)\bigr),\qquad 0<\rho\le R.
  \end{align*}
  Thus $M_t(\rho)\le\vartheta M_t(2\rho)$, where $\vartheta=C/(1+C)<1$. Iterating yields $M_t(2^{-j}R)\le\vartheta^j M_t(R)$. On the dyadic annuli $B_{2^{-j}R}\setminus B_{2^{-j-1}R}$ we have $r^{-2h}\le R^{-2h}2^{2h(j+1)}$. Hence
  \begin{align*}
    M_{t+h}(R)&\le 2^{2h}R^{-2h}M_t(R)\sum_{j=0}^\infty(2^{2h}\vartheta)^j<\infty
  \end{align*}
  whenever $2^{2h}\vartheta<1$. The increase $h>0$ can be chosen uniformly on compact intervals of admissible weights. Starting at a sufficiently small positive weight in~\eqref{eq:weighted-seed}, finitely many steps therefore give $M_t(R)<\infty$ at any desired weight $t\le\sigma+\varepsilon$. Only finiteness is needed in this iteration.

  Apply Lemma~\ref{lem:critical-cutoff-removal} once more at the desired weight, using a cutoff for $B_R\subset B_{2R}$. On its transition annulus, $\zeta_t\abs{\nabla\eta}^2\le C R^{-n-2t}$. This gives the first estimate with $\fint_{B_{2R}}\abs V^2$ on the right, and Lemma~\ref{lem:critical-oscillation-Zs} with $s=p/2$ gives~\eqref{eq:C}. Since $r^{-n-2t}\ge\rho^{-n-2t}$ on $B_\rho$, the mass term yields~\eqref{eq:critical-average-Zs}. For $\rho\le R/2$ the local supremum estimate~\eqref{eq:background-estimate} with $q=p$, applied on $B_{2\rho}$, gives~\eqref{eq:critical-sup-Zs}. For $R/2<\rho\le R$ use the same local estimate on $B_{2R}$ and Lemma~\ref{lem:critical-oscillation-Zs}.
\end{proof}

\subsection{From critical-point decay to regularity}
\label{sec:homogeneity-transfer}

Recall that $Z_s(P)=\abs P^{s-1}P$ for $s>0$, with $Z_s(0)=0$. Since $V=Z_{p/2}(\nabla u)$, the change of homogeneity is given by
\begin{align*}
  Z_s(\nabla u)&=Z_{2s/p}(V), & \abs{Z_s(\nabla u)}&=\abs V^{2s/p}.
\end{align*}
Thus a decay estimate of order $\sigma$ for $V$ at critical points yields one of order $2s\sigma/p$ for $Z_s(\nabla u)$ at the same points. To transfer this information to regularity on arbitrary interior balls, we also need estimates where the gradient is nonzero but small. The following argument applies whenever a uniform critical-point decay estimate is available, independently of the nonlinear gradient used to prove it.

Suppose that, for some $\alpha>0$, every $p$-harmonic map $u$ satisfies
\begin{align}
  \label{eq:uniform-critical-growth}
  \sup_{B_\rho(x_0)}\abs{\nabla u}&\le C_*\left(\frac\rho R\right)^\alpha\left(\fint_{B_{2R}(x_0)}\abs{\nabla u}^p\,dx\right)^{1/p}
\end{align}
whenever $x_0\in\mathcal C(u)$, $B_{2R}(x_0)\Subset\Omega$ and $0<\rho\le R$, with a constant $C_*$ independent of $u$ and the balls. Proposition~\ref{thm:weighted-bootstrap} establishes this hypothesis with $\alpha=2\sigma/p$ (and even a slightly larger exponent) along a complete admissible weight interval. More generally, a uniform decay estimate of order $\sigma$ at critical points for $Z_s(\nabla u)$, with its $L^2$ mean oscillation on the right-hand side, implies~\eqref{eq:uniform-critical-growth} with $\alpha=\sigma/s$: apply that estimate with $R/2$ in place of $R$, bound the oscillation by the size of $Z_s(\nabla u)$ on $B_R(x_0)$ using~\eqref{eq:background-estimate}, and take the $s$-th root. For $R/2<\rho\le R$ use~\eqref{eq:background-estimate} directly.

\begin{remark}[Uniform decay below the critical-point exponent]
  \label{rem:uniform-critical-decay}
  Fix $0<a<\alpha(n,N;p)$ and choose an admissible $b>a$. Every $p$-harmonic map $w$ on $B_1$ with $w(0)=0$, $\nabla w(0)=0$ and $\sup_{B_1}\abs{\nabla w}\le1$ satisfies $\sup_{B_r}\abs{\nabla w}<r^a$ at some $0<r<1/2$ by~\eqref{eq:critical-point-decay-intro}. By $C^1_{\loc}$ compactness and the strict inequality, finitely many radii suffice for all such maps. Iterating with $w(r\,\cdot)/r^{1+a}$ at these radii gives $\sup_{B_t}\abs{\nabla w}\le r_*^{-a}t^a$ for $0<t\le1$, where $r_*$ is the smallest of them. Scaling back and applying~\eqref{eq:background-estimate} gives~\eqref{eq:uniform-critical-growth} with exponent $a$.
\end{remark}

\begin{lemma}[Small gradient at the center]
  \label{lem:critical-transfer-step}
  Assume~\eqref{eq:uniform-critical-growth} and fix $0<a<\alpha$. There are $\rho\in(0,1/4)$ and $\epsilon\in(0,\rho^a)$ such that every $p$-harmonic map $u$ on $B_1$ with $\sup_{B_1}\abs{\nabla u}\le1$ satisfies
  \begin{align}
    \label{eq:small-gradient-improvement}
    \abs{\nabla u(0)}\le\epsilon\quad&\Longrightarrow\quad\sup_{B_\rho}\abs{\nabla u}\le\rho^a.
  \end{align}
\end{lemma}
\begin{proof}
  Choose $\rho$ so small that $C_*(3\rho)^\alpha<\rho^a/2$. If the conclusion failed for a sequence with $\epsilon\downarrow0$, subtract the values at zero and use~\eqref{eq:background-estimate} to extract a subsequence converging in $C^1$ on compact subsets of $B_1$ to a $p$-harmonic map. Its gradient vanishes at zero and has supremum at most one. Applying~\eqref{eq:uniform-critical-growth} with $R=1/3$ contradicts the failure of~\eqref{eq:small-gradient-improvement}. This is the small-gradient compactness argument of~\cite[proof of Lemma~4.1]{Teixeira2014}.
\end{proof}

The iteration and the rescaling near noncritical points below follow the strategy used for scalar equations by Ara\'ujo--Teixeira--Urbano~\cite[Theorem~6 and Section~5]{AraujoTeixeiraUrbano2017}; see also~\cite[Section~3]{AraujoTeixeiraUrbano2018}. We give the argument for the fields $Z_\nu(\nabla u)$ under the uniform critical-point hypothesis~\eqref{eq:uniform-critical-growth}, including the H\"older estimates for the derivative across the critical set.

\begin{theorem}[Regularity of nonlinear gradients]
  \label{thm:homogeneity-transfer}
  Assume~\eqref{eq:uniform-critical-growth}, let $\nu>0$ and $B_{2R}\Subset\Omega$. For every $0<\eta<\min\{\nu\alpha,1\}$,
  \begin{align}
    \label{eq:homogeneity-transfer}
    R^\eta[Z_\nu(\nabla u)]_{C^{0,\eta}(B_R)}&\le C\left(\fint_{B_{2R}}\abs{\nabla u}^p\,dx\right)^{\nu/p}.
  \end{align}
  If $\nu\alpha>1$, then, for every $0<\beta<\min\{\nu\alpha-1,1\}$, we have $Z_\nu(\nabla u)\in C^{1,\beta}_{\loc}(\Omega;\RRnN)$, its derivative vanishes on $\mathcal C(u)$, and
  \begin{align}
    \label{eq:absolute-derivative-estimate}
    R\norm{\nabla Z_\nu(\nabla u)}_{L^\infty(B_R)}+R^{1+\beta}[\nabla Z_\nu(\nabla u)]_{C^{0,\beta}(B_R)}&\le C\left(\fint_{B_{2R}}\abs{\nabla u}^p\,dx\right)^{\nu/p}.
  \end{align}
  Constants depend only on the displayed exponents, the equation parameters and $C_*$.
\end{theorem}

\begin{proof}
  We first consider a normalized solution on $B_1$ with $\sup_{B_1}\abs{\nabla u}\le1$. Fix $0<a<\alpha$ and use the constants from Lemma~\ref{lem:critical-transfer-step}. Put $g=\abs{\nabla u(0)}$ and $M(r)=\sup_{B_r}\abs{\nabla u}$. Applying the lemma to $u(r\,\cdot)/(rM(r))$ when $0<M(r)$ and $g\le\epsilon M(r)$, and using monotonicity of $M$ in the other case, gives
  \begin{align*}
    M(\rho r)\le\max\{\rho^a M(r),g/\epsilon\}.
  \end{align*}
  The case $M(r)=0$ is immediate. Iteration and comparison with consecutive powers of $\rho$ yield
  \begin{align}
    \label{eq:transfer-size-comparison}
    M(r)&\le C(r^a+g),\qquad 0<r\le1.
  \end{align}

  If $g>0$, set $r_0=g^{1/a}/4$. On $B_{2r_0}$ we have $M(2r_0)\le Cg$. By~\eqref{eq:background-estimate}, choosing a sufficiently small $\delta>0$ depending only on the parameters gives $g/2\le\abs{\nabla u}\le2g$ on $B_{4\delta g^{1/a}}$. Hence~\eqref{eq:nondegenerate-Z-estimates} yields
  \begin{align}
    \label{eq:transfer-derivative-decay}
    \abs{\nabla[Z_\nu(\nabla u)]}+g^{1/a}\abs{\nabla^2[Z_\nu(\nabla u)]}&\le Cg^{\nu-1/a}
    \quad\text{on }B_{2\delta g^{1/a}}.
  \end{align}
  The estimates are uniform for every normalized solution, so they apply with any interior point as center, after a translation and a fixed-radius rescaling. By~\eqref{eq:background-estimate} we may, when estimating two points in $B_R$, use the normalization $\sup_{B_{3R/2}}\abs{\nabla u}\le C(\fint_{B_{2R}}\abs{\nabla u}^p)^{1/p}$. It therefore suffices to prove the two-point estimates at unit scale with this supremum bounded by one.

  Write $U=Z_\nu(\nabla u)$, take $x,y\in B_1$, and put $r=\abs{x-y}$ and $g=\max\{\abs{\nabla u(x)},\abs{\nabla u(y)}\}$. Assume without loss that the maximum is attained at $x$. If $\nu a<1$, then for $r\ge\delta g^{1/a}$ we have $\abs{U(x)-U(y)}\le2g^\nu\le C r^{\nu a}$, including the case $g=0$. If $0<r<\delta g^{1/a}$, use~\eqref{eq:transfer-derivative-decay} along the segment from $x$ to $y$ to obtain $\abs{U(x)-U(y)}\le C r g^{\nu-1/a}\le C r^{\nu a}$. Taking $a=\eta/\nu$ proves~\eqref{eq:homogeneity-transfer}.

  If $\nu\alpha>1$, choose $a<\alpha$ with $\nu a>1$. At critical points,~\eqref{eq:transfer-size-comparison} proves differentiability of $U$, with derivative zero. The first estimate in~\eqref{eq:transfer-derivative-decay} proves continuity of the derivative across the critical set and its uniform boundedness. To obtain the H\"older estimate of the derivative, choose $a$ with $1+\beta<\nu a$. If $r\ge\delta g^{1/a}$, the derivative bound at the two points gives
  \begin{align*}
    \abs{\nabla U(x)-\nabla U(y)}&\le Cg^{\nu-1/a}\le Cr^\beta.
  \end{align*}
  Here $g\le1$, and derivatives at critical points are zero. If $0<r<\delta g^{1/a}$, the second derivative bound on the segment instead gives
  \begin{align*}
    \abs{\nabla U(x)-\nabla U(y)}&\le C r g^{\nu-2/a}\le C r^\beta g^{\nu-(1+\beta)/a}\le Cr^\beta.
  \end{align*}
  For separations larger than the fixed interior scale, use the already obtained supremum bounds. Scaling back proves~\eqref{eq:absolute-derivative-estimate}.
\end{proof}

In particular, when the critical-point decay comes from the weighted estimate for $V$ with weight $\sigma$, Theorem~\ref{thm:homogeneity-transfer} gives $Z_s(\nabla u)\in C^{1,\beta}_{\loc}$ for every $s>0$ with $2s\sigma/p>1$ and every $0<\beta<\min\{2s\sigma/p-1,1\}$. This is why the weighted estimates need only be proved for $V$, rather than separately for every $Z_s$.

\subsection{Estimates in terms of oscillation}

For applications to the inhomogeneous equation we need a Lipschitz estimate with the oscillation of the nonlinear gradient on the right-hand side. We use the following standard interior estimate: if $v$ solves a uniformly elliptic linear divergence-form system with H\"older continuous coefficients on $B_2$, then
\begin{align}
  \label{eq:linear-Lt-gradient}
  \norm{\nabla v}_{L^\infty(B_1)}&\le C\norm v_{L^q(B_2)},\qquad q>1.
\end{align}
The constant depends only on the ellipticity, the H\"older bound and the parameters. For $q=2$ this follows from~\cite[Theorem~1.1]{LiNirenberg2003}; for smaller $q$ use the local $L^q$--$L^2$ estimate from~\cite[Lemma~2.5]{DongXu2019} on smaller interior balls; larger $q$ follow by H\"older's inequality. Related estimates for the nonlinear gradients were obtained in~\cite[Lemma~2.16 and Proposition~2.17]{BalciDieningWeimar2020}.

\begin{proposition}[Lipschitz estimates in terms of oscillation]
  \label{prop:relative-derivative}
  Assume~\eqref{eq:uniform-critical-growth} with $\nu\alpha>1$, and let $q>1$. For every $B_{2R}\Subset\Omega$,
  \begin{align}
    \label{eq:natural-relative-derivative}
    R\norm{\nabla Z_\nu(\nabla u)}_{L^\infty(B_R)}&\le C\inf_{P\in\RRnN}\left(\fint_{B_{2R}}\abs{Z_\nu(\nabla u)-P}^q\,dx\right)^{1/q}.
  \end{align}
  In particular,
  \begin{align}
    \label{eq:relative-derivative}
    R\norm{\nabla Z_\nu(\nabla u)}_{L^\infty(B_R)}&\le C\left(\fint_{B_{2R}}\abs{Z_\nu(\nabla u)-\mean{Z_\nu(\nabla u)}_{B_{2R}}}^2\,dx\right)^{1/2}.
  \end{align}
\end{proposition}
\begin{proof}
  Set $U=Z_\nu(\nabla u)$ and fix $P\in\RRnN$. By~\eqref{eq:absolute-derivative-estimate} on smaller balls, followed by~\eqref{eq:background-estimate} with exponent $\nu q$, we have $R\norm{\nabla U}_{L^\infty(B_R)}\le C(\fint_{B_{2R}}\abs U^q\,dx)^{1/q}$. Thus the desired bound follows by the triangle inequality if $(\fint_{B_{2R}}\abs{U-P}^q\,dx)^{1/q}\ge\epsilon\abs P$, where $\epsilon>0$ is fixed below.

  In the remaining case $P\ne0$ and by scaling we may assume $R=1$ and $\abs P=1$. The $L^q$ bound for $U$ is at most $1+\epsilon$, so~\eqref{eq:background-estimate} gives a uniform H\"older bound for $\nabla u$ on $B_{7/4}$, and hence for $U$ there. By averaging on small balls and using the small $L^q$ distance to $P$, we can choose $\epsilon$ depending only on the parameters so that $\abs{U-P}\le1/2$ on $B_{3/2}$. The inverse map $Z_{1/\nu}$ is smooth on this ball of field values. Therefore $\abs{\nabla u-Z_{1/\nu}(P)}\le C\abs{U-P}$ there, and the gradient is bounded and bounded away from zero. The differentiated equation for each $\partial_j u-(Z_{1/\nu}(P))_j$, where the subscript $j$ denotes the $j$-th row identified with a vector in $\RR^N$, has uniformly elliptic H\"older continuous coefficients $DA(\nabla u)$. Estimate~\eqref{eq:linear-Lt-gradient} on interior balls gives $\norm{\nabla^2u}_{L^\infty(B_1)}\le C\norm{U-P}_{L^q(B_{3/2})}$. The chain rule gives the same estimate for $\nabla U$. Scaling back and taking the infimum over $P$ proves~\eqref{eq:natural-relative-derivative}; the case $q=2$ gives~\eqref{eq:relative-derivative}.
\end{proof}

\subsection{Regularity thresholds}

In terms of the admissible weights, define
\begin{align}
  \alpha_{\rm dc}(p,n,N)&:=\sup\bigg\{\frac{2\sigma}{p}:\ \sigma>0,\notag\\
  &\qquad (p,t)\text{ is admissible for all }0<t\le\sigma\bigg\},\notag\\
  \label{eq:admissible-curve}
  \tau_{\rm dc}(p,n,N)&:=(1-\theta)\alpha_{\rm dc}(p,n,N).
\end{align}
The supremum of the empty set is taken to be zero. These quantities give lower bounds for the optimal critical-point exponents from the introduction. Any other uniform critical-point decay theorem can be used directly in~\eqref{eq:uniform-critical-growth}; it need not come from an admissible weight.

\begin{theorem}[Regularity thresholds]
  \label{thm:thresholds}
  For every $\nu>0$ and $0<\eta<\min\{\nu\alpha_{\rm dc},1\}$, we have $Z_\nu(\nabla u)\in C^{0,\eta}_{\loc}$, with the estimate~\eqref{eq:homogeneity-transfer}. Furthermore,
  \begin{align}
    \label{eq:C1-general-threshold}
    \tau_{\rm dc}>\frac{1-\theta}{\nu}\ &\Longrightarrow\ Z_\nu(\nabla u)\in C^1_{\loc}.
  \end{align}
  Under this strict inequality, we have in fact $Z_\nu(\nabla u)\in C^{1,\beta}_{\loc}$ for every $0<\beta<\min\{\nu\alpha_{\rm dc}-1,1\}$, its derivative vanishes on $\mathcal C(u)$, and the quantitative estimates~\eqref{eq:absolute-derivative-estimate} and~\eqref{eq:natural-relative-derivative} hold.
  In particular,
  \begin{align}
    \label{eq:C1-thresholds-final}
    \tau_{\rm dc}>1-\theta\ &\Longrightarrow\ \nabla u\in C^1_{\loc},\notag\\
    \tau_{\rm dc}>2\theta(1-\theta)\ &\Longrightarrow\ V(\nabla u)\in C^1_{\loc},\notag\\
    \tau_{\rm dc}>\theta\ &\Longrightarrow\ A(\nabla u)\in C^1_{\loc}.
  \end{align}
\end{theorem}
\begin{proof}
  By the definition of $\alpha_{\rm dc}$ and Proposition~\ref{thm:weighted-bootstrap}, every exponent $0<\alpha<\alpha_{\rm dc}$ satisfies~\eqref{eq:uniform-critical-growth}. For the H\"older estimate, choose $\eta/\nu<\alpha<\alpha_{\rm dc}$ and apply Theorem~\ref{thm:homogeneity-transfer}. Since $\tau_{\rm dc}=(1-\theta)\alpha_{\rm dc}$, the condition~\eqref{eq:C1-general-threshold} is equivalent to $\nu\alpha_{\rm dc}>1$. Given $0<\beta<\min\{\nu\alpha_{\rm dc}-1,1\}$, choose $(1+\beta)/\nu<\alpha<\alpha_{\rm dc}$ and apply Theorem~\ref{thm:homogeneity-transfer} and Proposition~\ref{prop:relative-derivative}. The three special cases in~\eqref{eq:C1-thresholds-final} correspond to $\nu=1,p/2,p-1$, respectively, using $\theta=1/p$.
\end{proof}

At $p=2$ all three fields coincide with the gradient of a harmonic map, and their regularity follows directly from harmonic estimates. There is no need to certify the resonant weight $\sigma=1$ in the punctured Caccioppoli estimate.

\begin{corollary}[The $C^1$ threshold]
  \label{cor:connected-current-ranges}
  Suppose that one of the conditions in~\eqref{eq:flux-certified-ranges} holds. Then
  \begin{align*}
    Z_{\max\{1,p-1\}}(\nabla u)&\in C^1_{\loc}(\Omega;\RRnN).
  \end{align*}
  In fact, for every fixed $p$ in these ranges the field belongs locally to $C^{1,\beta}$ for some $\beta>0$, and the absolute and relative derivative estimates~\eqref{eq:absolute-derivative-estimate} and~\eqref{eq:natural-relative-derivative} hold. For $p\ne2$, the derivative vanishes on $\mathcal C(u)$.
\end{corollary}
\begin{proof}
  For $p\ne2$, Theorem~\ref{thm:connected-current-weights} supplies a complete admissible weight interval with $2\max\{1,p-1\}\sigma/p>1$. Apply Theorem~\ref{thm:thresholds} with $\nu=\max\{1,p-1\}$. The harmonic case is classical.
\end{proof}


\section{Regularity consequences and the \texorpdfstring{$C^{p'}$}{C-p-prime}-conjecture}
\label{sec:applications}

The homogeneous regularity consequences are contained in Theorem~\ref{thm:thresholds} and Corollary~\ref{cor:connected-current-ranges}. We now apply their quantitative estimates to the inhomogeneous equation.

\subsection{Application to the \texorpdfstring{$C^{p'}$}{C-p-prime}-conjecture}
\label{sec:pprime-application}

For $p>2$, a uniform interior $C^{1,\alpha}$ estimate for $p$-harmonic
maps with $\alpha>1/(p-1)$ implies that solutions with bounded
right-hand side have locally $1/(p-1)$-H\"older continuous gradients.
Ara\'ujo--Teixeira--Urbano proved this implication in the scalar
case~\cite[Theorem~2]{AraujoTeixeiraUrbano2018}. For systems the same
argument uses local $C^1$ compactness and an interior $W^{2,q}$ estimate
on balls where the gradient is bounded away from zero.

\begin{proposition}[Homogeneous regularity implies the $C^{p'}$ estimate]
	\label{thm:pprime-application}
	Let $n\ge2$, $N\ge1$, $p>2$ and let $\Omega\subset\RRn$ be open.
	Let $u\in W^{1,p}_{\loc}(\Omega;\RRN)$.
	Suppose that there are $\alpha\in(1/(p-1),1)$ and $C_{\rm hom}>0$
	such that every $p$-harmonic map $w:B\to\RRN$ on every
	ball $B\subset\RRn$ satisfies
	\begin{align}
		R^\alpha[\nabla w]_{C^{0,\alpha}(B_R)}
		\le C_{\rm hom}
		\left(\fint_{B_{2R}}\abs{\nabla w}^p\,dx\right)^{1/p},
		\label{eq:pprime-homogeneous-input}
	\end{align}
	for all balls $B_{2R}\Subset B$, with the same constant $C_{\rm hom}$.
	If $u$ is a weak solution of
	\begin{align}
		-\divergence A(\nabla u)=f,
		\qquad f\in L^\infty_{\loc}(\Omega;\RRN),
		\label{eq:inhomogeneous-p-Laplace}
	\end{align}
	then $u\in C^{1,1/(p-1)}_{\loc}(\Omega;\RRN)$. For every ball
	$B_{2R}\Subset\Omega$,
	\begin{align}
		R\norm{\nabla u}_{L^\infty(B_R)}
		+R^{p'}[\nabla u]_{C^{0,1/(p-1)}(B_R)}
		&\le C\inf_{c\in\RRN}
		\left(\fint_{B_{2R}}\abs{u-c}^p\,dx\right)^{1/p}
		\notag\\
		&\quad+C R^{p'}\norm f_{L^\infty(B_{2R})}^{1/(p-1)}.
		\label{eq:pprime-estimate}
	\end{align}
	The constant depends only on $n,N,p,\alpha$ and $C_{\rm hom}$.
\end{proposition}

\begin{proof}
  We follow~\cite[Theorem~2 and Section~3]{AraujoTeixeiraUrbano2018}
  with exponent $1/(p-1)$ and no additional restriction on the solutions.
  The homogeneous affine approximation required there follows from
  \eqref{eq:pprime-homogeneous-input} and the Caccioppoli inequality.
  For systems, the uniform local $C^1$ compactness used in their
  corrector lemma follows from~\cite[Theorem~1.1 and Lemma~8.5]{KuusiMingione2018}
  for bounded right-hand sides. In the noncritical step
  of~\cite[Section~5]{AraujoTeixeiraUrbano2017}, we use the interior
  $W^{2,q}$ estimates obtained by localizing~\cite[Theorem~2.6]{DongKim2009}:
  where the normalized gradient stays bounded and bounded away from zero,
  $DA(\nabla u)$ is uniformly elliptic and H\"older continuous.
  By Sobolev embedding, these $W^{2,q}$ estimates give every H\"older
  exponent below one for the gradient. Since $p>2$, we may choose one
  greater than $1/(p-1)$. The iteration is otherwise unchanged.
  Applying the resulting estimate to $u-c$, taking the infimum over
  $c\in\RRN$, and rescaling proves~\eqref{eq:pprime-estimate}.
\end{proof}

The proposition does not include $p=2$: solutions of the Poisson equation
with a bounded right-hand side need not have a Lipschitz gradient in general.

\begin{theorem}[Scalar equations with bounded right-hand side]
	\label{cor:n3-pprime}
	Let $\Omega\subset\RRn$ be open and let
	$u\in W^{1,p}_{\loc}(\Omega)$ be a weak solution of
	$-\divergence A(\nabla u)=f$ in $\Omega$, with
	$f\in L^\infty_{\loc}(\Omega)$.
	Then $u\in C^{1,1/(p-1)}_{\loc}(\Omega)$ and
	\eqref{eq:pprime-estimate} holds on every ball
	$B_{2R}\Subset\Omega$ in the following ranges:
	\begin{align*}
		n=2:&\quad 2<p<\infty, &
		n=3:&\quad 2<p\le23/4, &
		n=4:&\quad 2<p\le12/5.
	\end{align*}
	In each case, the constant depends only on $n$ and $p$.
\end{theorem}

The planar case was proved by Ara\'ujo--Teixeira--Urbano
in~\cite[Theorem~1]{AraujoTeixeiraUrbano2017}; applying their estimate
to $u(x_0+2R\,\cdot)-c$ and taking the infimum over $c\in\RR$
gives the normalization in~\eqref{eq:pprime-estimate}.
The following proof uses the bounds on admissible weights in dimensions three and four.

\begin{proof}
  For the scalar planar case use the cited theorem of Ara\'ujo--Teixeira--Urbano. For dimensions three and four, Theorem~\ref{thm:connected-current-weights} gives $\alpha_{\rm dc}>1/(p-1)$. Choose $1/(p-1)<\alpha<\min\{\alpha_{\rm dc},1\}$. Theorem~\ref{thm:thresholds}, with $\nu=1$ and $\eta=\alpha$, gives the homogeneous gradient estimate~\eqref{eq:pprime-homogeneous-input} with constants depending only on $n,p$. Proposition~\ref{thm:pprime-application} now gives the assertion.
\end{proof}

\begin{theorem}[Planar systems with bounded right-hand side]
	\label{cor:planar-system-pprime}
	Let $2<p\le7$, $N\ge2$, and let $\Omega\subset\RR^2$ be open.
	Let $u\in W^{1,p}_{\loc}(\Omega;\RR^N)$ be a weak solution of
	$-\divergence A(\nabla u)=f$ in $\Omega$, with
	$f\in L^\infty_{\loc}(\Omega;\RR^N)$. Then
	$u\in C^{1,1/(p-1)}_{\loc}(\Omega;\RR^N)$ and
	\eqref{eq:pprime-estimate} holds on every $B_{2R}\Subset\Omega$,
	with a constant depending only on $p,N$.
\end{theorem}

\begin{proof}
  The planar bound of Proposition~\ref{prop:planar-corrected-flux} gives $\alpha_{\rm dc}>1/(p-1)$ for every target dimension $N$. Choose $1/(p-1)<\alpha<\min\{\alpha_{\rm dc},1\}$. Theorem~\ref{thm:thresholds} with $\nu=1$ and $\eta=\alpha$ gives~\eqref{eq:pprime-homogeneous-input}; the conclusion follows from Proposition~\ref{thm:pprime-application}.
\end{proof}

\subsection{Fractional regularity of the stress}
\label{sec:fractional-regularity}

We use the linear decay of the stress oscillations in the comparison argument of Balci, Diening and Weimar~\cite{BalciDieningWeimar2020}. The comparison and function-space arguments in that paper apply also in higher dimensions and to systems; see Remarks~3.2 and~4.2 therein. Our homogeneous estimates allow the full range of differentiability orders $0<s<1$ in the cases considered below. We formulate the quantitative estimate on concentric balls $B_1\subset B_2$; corresponding estimates on arbitrary balls follow by translation and rescaling.

\begin{corollary}[Fractional regularity of the stress]
  \label{cor:fractional-stress}
  Let $n\geq2$, $N\geq1$, and $p\geq2$. Assume that either $p=2$ or $(n,N,p)$ satisfies one of the conditions in~\eqref{eq:flux-certified-ranges}. Let $u\in W^{1,p}(B_2;\RRN)$ be a weak solution of
  \begin{align*}
    -\Delta_p u=\divergence F
    \qquad\text{in }B_2,
    \qquad F\in L^{p'}(B_2;\RRnN).
  \end{align*}
  Let $0<s<1$ and $0<q,\ell\leq\infty$ satisfy
  \begin{align}
    s-\frac nq>-\frac n{p'}.
    \label{eq:fractional-integrability-range}
  \end{align}
  If $F\in B^s_{q,\ell}(B_2;\RRnN)$, then $A(\nabla u)\in B^s_{q,\ell}(B_1;\RRnN)$, and, with $X=B^s_{q,\ell}$,
  \begin{align}
    \abs{A(\nabla u)}_{X(B_1)}
    &\leq C\abs{F}_{X(B_2)}
    +C\left(\fint_{B_2}\abs{A(\nabla u)-\mean{A(\nabla u)}_{B_2}}^{p'}\,dx\right)^{1/p'}.
    \label{eq:fractional-stress-estimate}
  \end{align}
  If, in addition, $q<\infty$ and
  \begin{align}
    s-\frac n\ell>-\frac n{p'},
    \label{eq:fractional-fine-index-range}
  \end{align}
  the same assertion holds with $B^s_{q,\ell}$ replaced by $F^s_{q,\ell}$. Here $1/\infty=0$, $\abs{\cdot}_{X(B_i)}$ denotes the standard fractional seminorm, and $C$ depends only on $n,N,p,s,q,\ell$.
\end{corollary}

\begin{proof}
  In the stated ranges with $p>2$, our homogeneous estimates and Proposition~\ref{prop:relative-derivative}, applied to the field $Z_{p-1}(\nabla w)=A(\nabla w)$ with integrability exponent $p'$, give linear decay of the stress oscillations. More precisely, if $w$ is $p$-harmonic on a ball $B$ and $H=A(\nabla w)$, then
  \begin{align*}
    \left(\fint_{\rho B}\abs{H-\mean{H}_{\rho B}}^{p'}\,dx\right)^{1/p'}
    &\leq C\rho\left(\fint_B\abs{H-\mean{H}_B}^{p'}\,dx\right)^{1/p'}
    \qquad\text{for }0<\rho\leq\frac12.
  \end{align*}
  The case $p=2$ follows from classical harmonic estimates. For any fixed $\beta\in(s,1)$, choosing $\rho$ sufficiently small absorbs $C\rho$ into $\rho^\beta$. We can therefore apply the comparison argument of~\cite[Theorem~3.1 and Remark~3.2]{BalciDieningWeimar2020}, followed by the function-space argument of~\cite[Theorem~4.1 and Remark~4.2]{BalciDieningWeimar2020}. The oscillation characterizations used there give exactly the restrictions~\eqref{eq:fractional-integrability-range} and~\eqref{eq:fractional-fine-index-range}, with the spatial dimension replaced by~$n$.
\end{proof}

\printbibliography
\end{document}